\documentclass[a4paper]{article}

\usepackage[left=2.7cm,right=2.7cm,top=3.2cm,bottom=3.2cm]{geometry}

\usepackage{amsmath,amsthm,amssymb}

\IfFileExists{dsfont.sty}{\usepackage{dsfont}}{\newcommand{\mathds}{\mathbb}}
\IfFileExists{extarrows.sty}{\usepackage{extarrows}}{}
\usepackage{enumitem}
\usepackage{authblk}
\usepackage{mathtools}
\usepackage{comment}

\usepackage[numbers,square,sort&compress]{natbib}

\usepackage[utf8]{inputenc}
\usepackage[colorlinks=true,urlcolor=blue,
citecolor=blue,linkcolor=blue,linktocpage,pdfpagelabels,
bookmarksnumbered,bookmarksopen]{hyperref}

\let\svthefootnote\thefootnote
\newcommand\freefootnote[1]{%
  \let\thefootnote\relax%
  \footnotetext{\noindent #1}%
  \let\thefootnote\svthefootnote%
}

\usepackage{graphicx}
\graphicspath{{fig/}}

\numberwithin{equation}{section}
\mathtoolsset{showonlyrefs,showmanualtags}
\IfFileExists{algorithm.sty}{\usepackage{algorithm}}{}
\IfFileExists{algpseudocode.sty}{\usepackage{algpseudocode}}{}

\usepackage{mathrsfs}

\IfFileExists{lipsum.sty}{\usepackage{lipsum}}{}
\IfFileExists{xfrac.sty}{\usepackage{xfrac}}{}

\usepackage[mathlines,pagewise]{lineno}

\theoremstyle{plain}
\newtheorem{theorem}{Theorem}[section]
\newtheorem{lemma}[theorem]{Lemma}

\newtheorem{proposition}[theorem]{Proposition}
\newtheorem{remark}{Remark}[section]

\title{Stability of Extremal Measures for Polyharmonic Brezis--Merle Inequalities}

\author[1]{Jo\~ao Marcos do \'O}
\author[2]{Federica Sani}
\author[3]{Victor Rafael Silva}

\affil[1]{\small{Federal University of Para\'{\i}ba, Brazil\\
  \texttt{jmbo@mat.ufpb.br}}}
\affil[2]{Universit\`{a} di Modena e Reggio Emilia, Italy\\
  \texttt{federica.sani@unimore.it}}
\affil[3]{Federal University of Para\'{\i}ba, Brazil\\
  \texttt{victor.rafael@academico.ufpb.br
}}

\date{}

\begin{document}

\maketitle


\begin{abstract}
We establish quantitative stability for the sharp
polyharmonic Brezis--Merle inequality on smooth bounded
Euclidean domains in conformal dimensions, in the class
of nonnegative Radon probability measures.
For fixed subcritical exponents and nonnegative Green
functions, we show that the Brezis--Merle deficit
controls a power of the Wasserstein distance to the
set of extremal Dirac measures.
Without any sign assumption on the Green function,
we obtain a near-critical stability estimate with respect
to Dirac measures concentrated at global maximizers of
the Robin function.
Since these Dirac measures need not be extremal for
a fixed subcritical exponent, the estimate includes
an additive correction that vanishes linearly as the
exponent approaches its critical value.
On the unit ball, both stability estimates hold with
the optimal exponent two. Moreover, the normalized
near-critical estimate holds uniformly without any
additive correction.
\end{abstract}

    \medskip

\freefootnote{\textbf{Keywords:} Brezis--Merle inequality, polyharmonic operator,
extremal measures, quantitative stability, Wasserstein distance, Green functions,
Robin functions.}

\freefootnote{\textbf{2020 Mathematics Subject Classification: }
35A23, 35B33, 35J40, 35J08, 31B30.}

    \tableofcontents

\section{Introduction}\label{introduction}
Brezis and Merle \cite[Theorem 1]{BM} established exponential
integrability for solutions of the planar Dirichlet
problem with $L^1$ data.
More recently, a fully sharp polyharmonic version
under homogeneous Dirichlet boundary conditions
was established in \cite{doOSaniSilvaSharpBM}
on arbitrary smooth bounded domains in
$\mathds{R}^{2m}$.
That work determines both the sharp range of exponents
and the optimal bound for each domain, and studies
the associated extremal problem.
Although the supremum is not attained by any $L^1$
datum, enlarging the admissible class to nonnegative
Radon probability measures preserves its value and
ensures the existence of maximizers. The extremal measures are 
also completely characterized.

Building on these results, the present paper establishes
quantitative stability estimates for the extremal measures,
in the spirit of Bianchi and Egnell's stability theorem
for the sharp Sobolev inequality \cite{BianchiEgnell}.
The distance to the extremal family is measured using
the Wasserstein metric.
Before stating the main results, we recall the
corresponding extremal problem and the properties
needed for the stability analysis.

\subsection{The sharp Brezis--Merle inequality and the extremal problem}
\label{sharp extremal problem subsection}

 Let $\Omega \subseteq\mathds{R}^{2m}$ ($m\geq1$) be a smooth bounded domain. In \cite{doOSaniSilvaSharpBM}, the fully sharp form of the Brezis--Merle inequality was established for the polyharmonic Dirichlet problem
 \begin{equation}
\tag{$P_{\Omega}$}
\label{POMEGA}
\begin{cases}
(-\Delta)^m u=f(x)
    & \text{in }\Omega,\\
\partial_\nu^j u=0
    & \text{on }\partial\Omega,
      \qquad j=0,\ldots,m-1,
\end{cases}
\end{equation}
where $f \in L^1(\Omega)$ and $\nu$ denotes the outer unit normal to $\partial \Omega.$ Since the datum $f$ is only assumed to be integrable,
solutions of \eqref{POMEGA} are understood in the following very weak
sense. More precisely, a function $u\in L^1(\Omega)$ is called a very weak solution of
\eqref{POMEGA} if
\begin{equation}
\label{very weak solution2}
\int_\Omega u(-\Delta)^m\varphi\,\mathrm{d}x
=
\int_\Omega f\varphi\,\mathrm{d}x
\qquad
\text{for every }
\varphi\in C_{\mathrm{cl}}^{2m}(\overline{\Omega}),
\end{equation}
where the Dirichlet test class associated with \eqref{POMEGA} is
defined by
\begin{equation}
\label{test space}
C_{\mathrm{cl}}^{2m}(\overline{\Omega})
:=
\left\{
\varphi\in C^{2m}(\overline{\Omega}) :
\partial_\nu^j\varphi=0
\text{ on }\partial\Omega,\quad
j=0,\ldots,m-1
\right\}.
\end{equation}

It follows from \cite[Lemma~2.2]{doOSaniSilvaSharpBM} that, for every
$f\in L^1(\Omega)$, problem \eqref{POMEGA} admits a unique very weak
solution $u_f\in L^1(\Omega)$, represented by
\begin{equation*}
    u_f(x)=(G_{\Omega}\star f)(x)\coloneqq \int_{\Omega} G_{\Omega}(x,y)f(y)\,\mathrm{d}y\quad \text{ for a.e. }x \in \Omega,
\end{equation*}
where $G_{\Omega}$ is the Green function of $(-\Delta)^{m}$ in $\Omega$ under homogeneous Dirichlet boundary conditions.

With this solution framework in place, a natural question is to
determine the optimal exponential-integrability estimate for $u_f$ in
terms of the $L^1$-norm of the datum. The fully sharp answer obtained
in \cite{doOSaniSilvaSharpBM} is the following.

\begin{theorem}\label{main sharp BM}
Let $\Omega\subset\mathds{R}^{2m}$ ($m \geq 1$) be a smooth bounded
domain. If $f\in L^1(\Omega)\setminus\{0\}$ and $u$ is a  very weak solution of
\eqref{POMEGA}, then
\begin{equation}\label{sharp BM}
\int_{\Omega}
\exp\left(
\frac{\alpha|u(x)|}{\lVert f\rVert_{L^1(\Omega)}}
\right)\,\mathrm{d}x
\leq
\max_{y\in\Omega}
\int_{\Omega}
e^{\alpha|G_{\Omega}(x,y)|}\,\mathrm{d}x,
\end{equation}
for all $\alpha\in(0,\Lambda_m)$, where
\begin{equation}\label{Lambda m def}    \Lambda_m:=
    2^{2m}\pi^m m!.
\end{equation}

The range of the exponent $\alpha\in(0,\Lambda_m)$ is sharp: if
$\alpha\geq\Lambda_m$, then, for every $C>0$, there exists
$f\in L^1(\Omega)\setminus\{0\}$ such that the corresponding very weak
solution $u$ satisfies
\[
\int_{\Omega}
\exp\left(
\frac{\alpha|u(x)|}{\lVert f\rVert_{L^1(\Omega)}}
\right)\,\mathrm{d}x
>
C.
\]
Moreover, for each fixed $\alpha\in(0,\Lambda_m)$, the constant on the right-hand side
of \eqref{sharp BM} is optimal: the constant $\max_{y\in\Omega}
\int_{\Omega}
e^{\alpha|G_{\Omega}(x,y)|}\,\mathrm{d}x$ is well defined and is the smallest constant, independent of $f$, for
which \eqref{sharp BM} holds for every nonzero datum
$f\in L^1(\Omega)$.
\end{theorem}

For $0<\alpha<\Lambda_m$, define the one-pole profile
\begin{equation}\label{one pole profile}
J_{\Omega,\alpha}(y)
:=
\int_\Omega e^{\alpha|G_\Omega(x,y)|}\,\mathrm{d}x.
\end{equation}
By \cite[Proposition~5.3]{doOSaniSilvaSharpBM}, this function attains
its maximum in $\Omega$. We therefore set
\[
S_\Omega(\alpha)
:=
\max_{y\in\Omega}J_{\Omega,\alpha}(y).
\]

A natural question is whether equality in \eqref{sharp BM} can be
attained by some nonzero $L^1$-datum. By homogeneity, this amounts to
studying the normalized extremal value
\begin{equation}\label{L1 extremal value}
S_{\Omega,L^1}(\alpha)
:=
\sup_{\substack{f\in L^1(\Omega)\\
\|f\|_{L^1(\Omega)}=1}}
\int_\Omega
e^{\alpha|(G_\Omega\star f)(x)|}\,\mathrm{d}x,
\qquad
0<\alpha<\Lambda_m.
\end{equation}
It was proved in \cite[Proposition~4.1]{doOSaniSilvaSharpBM} that $S_{\Omega,L^1}(\alpha)=S_\Omega(\alpha)$, but that the supremum in \eqref{L1 extremal value} is not attained by
any function in $L^1(\Omega)$. Thus, although the optimal value is
known, the original $L^1$ formulation has no extremal functions.

The fact that the supremum is not attained in $L^1(\Omega)$
suggests enlarging the admissible class to allow for
concentration at a point.
If $\delta_y$ denotes the Dirac measure concentrated
at $y$, then
\[
G_\Omega(x,y)=(G_\Omega\star\delta_y)(x):
=
\int_\Omega G_\Omega(x,z)\,\mathrm d\delta_y(z)
\qquad\text{for a.e. }x\in\Omega.
\]
In addition, when $\lVert f\rVert_{L^1(\Omega)}=1$, the measure
$|f(y)|\,\mathrm{d}y$ is a nonnegative probability measure, and the
estimate underlying \eqref{sharp BM} is
\[
|(G_\Omega\star f)(x)|
\leq
\int_\Omega
|G_\Omega(x,y)|\,|f(y)|\,\mathrm{d}y.
\]
These observations lead naturally to the space of nonnegative probability Radon measures, that is,
\[
\mathcal P(\Omega)
:=
\left\{
\mu\in\mathcal M^+(\Omega):
\mu(\Omega)=1
\right\},
\]
where $\mathcal{M}^{+}(\Omega)$ denotes the set of nonnegative Radon measures on $\Omega.$ 

\begin{remark}
We work with $\mathcal P(\Omega)$ to preserve the
normalization of the extremal problem for nonnegative
integrable data. Indeed, identifying $f\geq0$ with
the measure $\mathrm d\mu=f\,\mathrm dx$, the condition
$\mu(\Omega)=1$ is exactly $\|f\|_{L^1(\Omega)}=1$. Allowing probability measures on $\overline\Omega$
would permit $\mu(\Omega)<1$, even though
$\mu(\overline\Omega)=1$. Since the test functions
in \eqref{test space} vanish on $\partial\Omega$,
we would have
\[
\int_{\overline\Omega}\varphi\,\mathrm d\mu
=
\int_\Omega\varphi\,\mathrm d\mu
\]
for every such test function. Thus, the very weak
formulation would only involve the restriction of
$\mu$ to $\Omega$, which need not be a probability
measure.
\end{remark}

For $\mu\in\mathcal P(\Omega)$, set
\[
(G_\Omega\star\mu)(x)
:=
\int_\Omega G_\Omega(x,y)\,\mathrm{d}\mu(y)\qquad\text{for a.e. }x\in\Omega.
\]
The corresponding measure-valued extremal problem is

\begin{equation}\label{SP def}
S_{\Omega,\mathcal P}(\alpha)
:=
\sup_{\mu\in\mathcal{P}(\Omega)}
\int_\Omega
e^{\alpha|(G_\Omega\star\mu)(x)|}\,\mathrm{d}x.
\end{equation}
It follows from \cite[Proposition~4.3]{doOSaniSilvaSharpBM} that

\begin{equation*}
    S_{\Omega,\mathcal{P}}(\alpha)=S_{\Omega,L^1}(\alpha)=S_{\Omega}(\alpha),\quad 0<\alpha<\Lambda_m.
\end{equation*}
Thus, passing to probability measures does not change the optimal
value. Unlike the $L^1$ problem, however, the measure-valued problem
admits extremals. To describe them, define
\[
K_{\Omega,\alpha}
:=
\left\{
y\in\Omega:
J_{\Omega,\alpha}(y)=S_\Omega(\alpha)
\right\}.
\]
With this notation, the characterization established in
\cite[Theorem~1.2]{doOSaniSilvaSharpBM} can be stated as follows.

\begin{theorem}\label{extremal characterization}
Let $\alpha\in(0,\Lambda_m)$. The supremum
$S_{\Omega,\mathcal P}(\alpha)$ is attained precisely by the
Dirac measures $\delta_y$ with $y\in K_{\Omega,\alpha}$.
\end{theorem}
\subsection{Quantitative stability and main results}
\label{stability main results subsection}

Having recalled the extremal problem associated with the sharp
Brezis--Merle inequality, we now formulate its quantitative stability
counterpart and state the main results of this paper. From this point
on, all extremal and stability questions will be considered in
$\mathcal P(\Omega)$. In view of the identity $S_{\Omega,\mathcal P}(\alpha)
=
S_{\Omega,L^1}(\alpha)
=
S_\Omega(\alpha)$ for $\alpha \in (0,\Lambda_m),$ we henceforth use the simpler notation $S_\Omega(\alpha)$ for the
optimal value of the measure-valued problem.

For $\mu\in\mathcal P(\Omega)$ and $\alpha\in(0,\Lambda_m)$, we define
the Brezis--Merle deficit by
\begin{equation}
\label{BM deficit}
\mathcal D_{\Omega,\alpha}(\mu)
:=
S_\Omega(\alpha)
-
\int_\Omega
e^{\alpha|(G_\Omega\star\mu)(x)|}\,\mathrm{d}x.
\end{equation}
The extremal characterization recalled in the previous subsection implies that $\mathcal D_{\Omega,\alpha}(\mu)\geq0$,
with equality if and only if $\mu=\delta_a$ for some $a \in K_{\Omega,\alpha}.$

The stability problem asks whether this qualitative characterization
admits a quantitative counterpart: does a small Brezis--Merle deficit
force $\mu$ to be close to the family of extremal measures? A classical
precedent for this question arises from the sharp Sobolev inequality.
In their study of Sobolev inequalities with remainder terms, Brezis and
Lieb \cite{BrezisLieb} asked whether the Sobolev deficit could be
controlled from below in terms of a natural distance to the family of
optimizers. This question was answered in the case $p=2$ by Bianchi and
Egnell \cite{BianchiEgnell}, who proved that the Sobolev deficit controls
the square of the distance to the manifold of extremal functions. More
recently, Figalli and Zhang \cite{FigalliZhang} established the sharp
quantitative stability estimate for the Sobolev inequality throughout
the full range $1<p<n$.

Recent contributions to the stability of exponential
inequalities include the work of Chen, Lu, and Tang \cite{ChenLuTang2023}  
on log-Sobolev and Moser--Onofri inequalities, Carlen \cite{Carlen2025} on logarithmic HLS stability (with Onofri stability entering the duality argument), and Andrade et al.\
\cite{AndradeEtAl2026} on the Trudinger--Moser inequality.
The present paper establishes quantitative stability
estimates for the fully sharp Brezis--Merle inequality
in the space of probability measures, building on the
extremal characterization recalled above.

Our first main result concerns
a fixed subcritical exponent under the assumption that the Green
function is nonnegative.

\begin{theorem}
\label{stability fixed alpha}
Assume that $G_{\Omega}(x,y) \geq 0$ for every $x$, $y \in \Omega$ with $x\neq y$ and fix $\alpha\in(0,\Lambda_m)$. Then there exist constants
$C_{\alpha,\Omega}>0$ and $p_{\alpha,\Omega}\geq2$ such that
\begin{equation}
\label{intro fixed stability estimate}
\mathcal D_{\Omega,\alpha}(\mu)
\geq
C_{\alpha,\Omega}
\inf_{a\in K_{\Omega,\alpha}}
\int_\Omega
|y-a|^{p_{\alpha,\Omega}}\,\mathrm{d}\mu(y)
\end{equation}
for every $\mu\in\mathcal P(\Omega)$. Moreover, every power $q>0$ for which an estimate of the form
\eqref{intro fixed stability estimate} holds for all
$\mu\in\mathcal P(\Omega)$ with a positive constant independent
of $\mu$ satisfies $q\geq2$.
\end{theorem}

In \hyperref[stability fixed alpha]
{Theorem~\ref{stability fixed alpha}},
the exponent $\alpha$ is fixed and stability is measured
relative to the corresponding extremal family
$\{\delta_a:a\in K_{\Omega,\alpha}\}$.
Both the stability constant and the power of the distance
may depend on $\alpha$.

When $m=1$, the sign assumption in
\hyperref[stability fixed alpha]{Theorem \ref{stability fixed alpha}} holds on every
smooth bounded planar domain.
For $m\geq2$, Boggio's formula gives
$G_B(x,y)>0$ for distinct $x,y$ in a ball
$B\subset\mathds R^{2m}$; see
\cite[Lemma~2.27]{Gazzola}.
In the biharmonic case $m=2$, positivity also holds
on smooth domains in $\mathds R^4$ obtained by
sufficiently small $C^{4,\gamma}$ perturbations of
a ball, with $0<\gamma<1$; see
\cite[Definition~6.1 and Theorem~6.29]{Gazzola}. 

We now turn to the regime $\alpha\uparrow\Lambda_m$,
where we obtain an estimate with constants and a power
independent of $\alpha$, without imposing any sign
condition on $G_\Omega$. In this regime, we bound a power of the Wasserstein
distance to the set of Dirac measures supported at
global maximizers of the Robin function in terms of
the rescaled deficit
$(\Lambda_m-\alpha)\mathcal D_{\Omega,\alpha}$
and a vanishing additive correction.
These maximizers govern the near-critical concentration
of extremal measures. The role of the Robin function in concentration
phenomena has a classical precedent in Flucher's
analysis of the planar Trudinger--Moser inequality
\cite[Section~4.2 and Theorem~13]{Flucher}.

Let $R_\Omega$ denote the Robin function associated
with $G_\Omega$, and set
\[
K_{R,\Omega}
:=
\left\{
y\in\Omega:
R_\Omega(y)=\max_{z\in\Omega}R_\Omega(z)
\right\}.
\]

\begin{theorem}
\label{cor:quantitative-near-critical-stability}
There exist $\alpha_0\in(0,\Lambda_m)$,
$C_\Omega>0$, $A_\Omega>0$, and $p_{R,\Omega}\geq2$ such that
\begin{equation}
\label{intro near critical stability estimate}
(\Lambda_m-\alpha)(\mathcal D_{\Omega,\alpha}(\mu)
+
A_\Omega)
\geq
C_\Omega
\inf_{a\in K_{R,\Omega}}
\int_\Omega
|y-a|^{p_{R,\Omega}}\,\mathrm{d}\mu(y)
\end{equation}
for every $\mu\in\mathcal P(\Omega)$ and every
$\alpha\in(\alpha_0,\Lambda_m)$. Moreover, every power $q>0$ for which an estimate of the form
\eqref{intro near critical stability estimate} holds for all
$\mu\in\mathcal P(\Omega)$ and all $\alpha$ sufficiently close
to $\Lambda_m$ from below, with constants independent of
$\alpha$ and $\mu$, satisfies $q\geq2$.
\end{theorem}

For each fixed $\alpha\in(0,\Lambda_m)$, the extremal
measures are precisely the Dirac measures $\delta_a$
with $a\in K_{\Omega,\alpha}$, by
\hyperref[extremal characterization]
{Theorem~\ref{extremal characterization}}.
In contrast,
\hyperref[cor:quantitative-near-critical-stability]
{Theorem~\ref*{cor:quantitative-near-critical-stability}}
provides a stability estimate with respect to the set
$\{\delta_a:a\in K_{R,\Omega}\}$.
The critical concentration result in
\cite[Theorem~1.5]{doOSaniSilvaSharpBM} shows that every
limit of maximizers of $J_{\Omega,\alpha}$ as
$\alpha\uparrow\Lambda_m$ belongs to $K_{R,\Omega}$.
This limiting statement does not assert that
$K_{\Omega,\alpha}=K_{R,\Omega}$ for a fixed
subcritical exponent.

The role of the additive correction is already visible
for an extremal measure $\delta_a$, with
$a\in K_{\Omega,\alpha}$.
Since $\mathcal D_{\Omega,\alpha}(\delta_a)=0$,
\eqref{intro near critical stability estimate} gives $C_\Omega
\operatorname{dist}(a,K_{R,\Omega})^{p_{R,\Omega}}
\leq A_\Omega(\Lambda_m-\alpha)$. Thus, the correction accommodates a possible difference
between the maximizers of $J_{\Omega,\alpha}$ and
the maxima of the Robin function.
The consequences for removing this correction are
discussed in
\hyperref[limitations and open questions]
{Section~\ref{limitations and open questions}}.

\begin{remark}
For $p\geq1$, the $p$-Wasserstein distance is defined by
\[
W_p(\mu,\nu)^p
:=
\inf\left\{
\int_{\Omega\times\Omega}|y-z|^p\,\mathrm{d}\pi(y,z):
\pi(\,\cdot\,\times\Omega)=\mu,\ 
\pi(\Omega\times\,\cdot\,)=\nu
\right\};
\]
see \cite[Definition~6.1, p.~93]{VillaniOT}. If $\nu=\delta_a$,
the only admissible measure is $\pi=\mu\times\delta_a$, and hence
\[
W_p(\mu,\delta_a)^p
=
\int_\Omega |y-a|^p\,\mathrm{d}\mu(y).
\]
Consequently, the right-hand sides of
\hyperref[stability fixed alpha]{Theorem \ref{stability fixed alpha}} and
\hyperref[cor:quantitative-near-critical-stability]{Theorem \ref{cor:quantitative-near-critical-stability}} are exactly
\[
C_{\alpha,\Omega}
\inf_{a\in K_{\Omega,\alpha}}
W_{p_{\alpha,\Omega}}(\mu,\delta_a)^{p_{\alpha,\Omega}}
\quad\text{and}\quad
C_\Omega
\inf_{a\in K_{R,\Omega}}
W_{p_{R,\Omega}}(\mu,\delta_a)^{p_{R,\Omega}},
\]
respectively.
\end{remark}

\subsection{Main ideas of the proofs}

The Brezis--Merle deficit $\mathcal{D}_{\Omega,\alpha}(\mu)$ is defined by \eqref{BM deficit}, and we use  the decomposition
\begin{equation}\label{BM deficit decomposition}
\mathcal D_{\Omega,\alpha}(\mu)
=
\mathcal A_{\Omega,\alpha}(\mu)
+
\mathcal B_{\Omega,\alpha}(\mu),
\end{equation}
where
$$
\mathcal A_{\Omega,\alpha}(\mu)
:=
\int_\Omega
\bigl(S_\Omega(\alpha)-J_{\Omega,\alpha}(y)\bigr)
\,\mathrm{d}\mu(y) \quad \text{ and } \quad
\mathcal B_{\Omega,\alpha}(\mu)
:=
\int_\Omega J_{\Omega,\alpha}(y)\,\mathrm{d}\mu(y)
-
\int_\Omega e^{\alpha|(G_\Omega\star\mu)(x)|}\,\mathrm{d}x.
$$

The term $\mathcal A_{\Omega,\alpha}(\mu)$ is nonnegative
since $J_{\Omega,\alpha}(y)\leq S_\Omega(\alpha)$ for
every $y\in\Omega$. It measures how much the average
of $J_{\Omega,\alpha}$ with respect to $\mu$ falls
below its maximum.
The term $\mathcal B_{\Omega,\alpha}(\mu)$ is the Jensen
deficit for the convex function $t\mapsto e^{\alpha|t|}$
and is therefore nonnegative. Once $\mu$ is concentrated
near $K_{\Omega,\alpha}$, this term penalizes its
distribution among distinct points, thereby favoring
concentration at a single point.

For fixed $\alpha\in(0,\Lambda_m)$ and $G_\Omega\geq0$,
we use this decomposition to control a power of the
Wasserstein distance from $\mu$ to the set of extremal
measures $\{\delta_a:a\in K_{\Omega,\alpha}\}$ in terms
of the deficit $\mathcal D_{\Omega,\alpha}(\mu)$.

As $\alpha\uparrow\Lambda_m$, we obtain a stability
estimate without any sign assumption on $G_\Omega$.
Here, the quantity
$(\Lambda_m-\alpha)
[\mathcal D_{\Omega,\alpha}(\mu)+A_\Omega]$
bounds from below a power of the Wasserstein distance
from $\mu$ to the Dirac measures concentrated at global
maxima of the Robin function,
$\{\delta_a:a\in K_{R,\Omega}\}$.
The constants and the power in this estimate
are independent of $\alpha$.

We first treat the fixed-exponent case.
The estimate for $\mathcal A_{\Omega,\alpha}$ rests
on \L{}ojasiewicz's inequality:

\begin{theorem}[\L{}ojasiewicz inequality -- {\cite[inequality~(17.1)]{Lojasiewicz}}]\label{Lojasiewicz}
    Let $U \subseteq \mathds{R}^{n}$ be open and $f: U \to \mathds{R}$ be real analytic. Suppose that
    \begin{equation*}
        Z(f):=\{x \in U: f(x)=0\}\neq \varnothing.
    \end{equation*}

Then, for every compact set $L \subseteq U$, there exist constants $c,q>0$ such that
\begin{equation*}
    |f(x)|\geq c\,\operatorname{dist}(x, Z(f))^{q}\quad \forall\, x \in L.
\end{equation*}
\end{theorem}

The main difficulty in applying it here is proving that
$J_{\Omega,\alpha}$ is real analytic. The criteria and derivative
estimates needed for this proof are developed in
\hyperref[real analytic theory]{Section~\ref{real analytic theory}}.
The analyticity of $J_{\Omega,\alpha}$ is then established in
\hyperref[Jalpha is analytic]{Theorem~\ref{Jalpha is analytic}}.
Applying the inequality to
$S_\Omega(\alpha)-J_{\Omega,\alpha}$ then gives
\begin{equation}\label{analytic deficit estimate}
S_\Omega(\alpha)-J_{\Omega,\alpha}(y)
\geq
c_{\alpha,\Omega}
\operatorname{dist}(y,K_{\Omega,\alpha})^{q_{\alpha,\Omega}},
\qquad y\in\Omega,
\end{equation}
as stated in
\hyperref[analytic deficit]{Lemma~\ref{analytic deficit}}.

The Jensen deficit provides the second estimate. For every $p\geq2$,
\hyperref[Jensendeficit]{Lemma~\ref{Jensendeficit}} gives constants
$c_{\alpha,\Omega,p},C_{\alpha,\Omega,p}>0$ such that
\[
\mathcal B_{\Omega,\alpha}(\mu)
+
C_{\alpha,\Omega,p}
\int_\Omega
\operatorname{dist}(y,K_{\Omega,\alpha})^p
\,\mathrm{d}\mu(y)
\geq
c_{\alpha,\Omega,p}
\inf_{a\in K_{\Omega,\alpha}}
\int_\Omega |y-a|^p\,\mathrm{d}\mu(y).
\]
Choosing $p=q_{\alpha,\Omega}\geq2$, as justified in the proof of
\hyperref[stability fixed alpha]
{Theorem~\ref{stability fixed alpha}}, the preceding estimate \eqref{analytic deficit estimate} controls the integral on the
left through $\mathcal A_{\Omega,\alpha}(\mu)$. Since
$\mathcal D_{\Omega,\alpha}
=\mathcal A_{\Omega,\alpha}+\mathcal B_{\Omega,\alpha}$,
\hyperref[stability fixed alpha]{Theorem \ref{stability fixed alpha}} follows.

On the unit ball $B:=B_1\subset\mathds R^{2m}$,
Boggio's Green function is positive and
$K_{B,\alpha}=\{0\}$. Its explicit formula gives the quadratic
bound
$S_B(\alpha)-J_{B,\alpha}(y)\geq c_{\alpha,m}|y|^2$.
Thus $\mathcal A_{B,\alpha}$ already gives the desired estimate
with exponent $2$. This gives the following result, proved in \hyperref[fixed alpha unit ball]{Subsection \ref{fixed alpha unit ball}}.

\begin{theorem}\label{fixed alpha stability ball}
Let \(B=B_1\subset\mathds R^{2m}\), and let \(0<\alpha<\Lambda_m\). Then there exists \(C_{\alpha,m}>0\) such that, for every \(\mu\in \mathcal{P}(B)\),
\[
S_B(\alpha)
-
\int_B e^{\alpha (G_B\star\mu)(x)}\,\mathrm{d}x
\geq
C_{\alpha,m}\int_B |y|^2\,\mathrm{d}\mu(y).
\]
Moreover, the exponent $2$ is optimal.
\end{theorem}

We next consider $\alpha\uparrow\Lambda_m$, without
any sign assumption on $G_\Omega$.
Our starting point is the uniform approximation
established in
\hyperref[lem:quantitative-profile-estimate]
{Proposition~\ref{lem:quantitative-profile-estimate}}:
\[
\varepsilon_0(\alpha)
:=
\sup_{y\in\Omega}
\left|
(\Lambda_m-\alpha)J_{\Omega,\alpha}(y)
-
2^{2m}\pi^{2m}e^{\Lambda_mR_\Omega(y)}
\right|
\leq C(\Lambda_m-\alpha)
\]
for every $\alpha\in(\alpha_1,\Lambda_m)$,
where $\alpha_1\in(0,\Lambda_m)$ and $C>0$
depend only on $\Omega$.
The proof combines the local Green-function expansion
in
\hyperref[boundaryscaledexpansion]
{Lemma~\ref{boundaryscaledexpansion}}
with the global estimate
\eqref{review global Green estimate}.

We then study the nonnegative function $y\mapsto
e^{\Lambda_m\max_\Omega R_\Omega}
-
e^{\Lambda_mR_\Omega(y)}$, whose zero set is $K_{R,\Omega}$.
Its real analyticity follows from
\eqref{review Robin function} and
\hyperref[regular part is real analytic]
{Lemma~\ref{regular part is real analytic}}.
Applying
\hyperref[Lojasiewicz]
{\L{}ojasiewicz's inequality
(Theorem~\ref{Lojasiewicz})},
we obtain the estimate of
\hyperref[Robin stability]
{Proposition~\ref{Robin stability}}:
\[
e^{\Lambda_m\max_\Omega R_\Omega}
-
e^{\Lambda_mR_\Omega(y)}
\geq
c_\Omega
\operatorname{dist}(y,K_{R,\Omega})^{p_{R,\Omega}},
\qquad y\in\Omega,
\]
with $c_\Omega>0$ and $p_{R,\Omega}\geq2$.

Combining these two estimates,
\hyperref[def of eta]
{Lemma~\ref{def of eta}}
gives the pointwise bound
\eqref{near critical stability 1}.
Integrating that bound against $\mu$ and using
$\mu(\Omega)=1$, we obtain
\begin{equation}
\label{near critical mathcal A estimate}
(\Lambda_m-\alpha)\mathcal A_{\Omega,\alpha}(\mu)
+A_\Omega(\Lambda_m-\alpha)
\geq
c_1\int_\Omega
\operatorname{dist}(y,K_{R,\Omega})^{p_{R,\Omega}}
\,\mathrm d\mu(y),
\end{equation}
where $A_\Omega=2C$ and
$c_1=2^{2m}\pi^{2m}c_\Omega$.

For the Jensen deficit, the comparison of Green
functions corresponding to distinct points in
\hyperref[two poles analysis]
{Proposition~\ref{two poles analysis}}
leads to the estimate
\[
\int_{\Omega\times\Omega}
|y-z|^{p_{R,\Omega}}
\,\mathrm d(\mu\times\mu)(y,z)
\leq
C_2\biggl[
(\Lambda_m-\alpha)\mathcal B_{\Omega,\alpha}(\mu)
+\int_\Omega
\operatorname{dist}(y,K_{R,\Omega})^{p_{R,\Omega}}
\,\mathrm d\mu(y)
\biggr],
\]
proved in
\hyperref[prop5.2 implication]
{Lemma~\ref{prop5.2 implication}}.
Here $C_2>0$ is independent of $\alpha$ and $\mu$
for $\alpha$ sufficiently close to $\Lambda_m$.
Together with
\hyperref[wasserstein elementary]
{Lemma~\ref{wasserstein elementary}},
this gives
\[
\inf_{a\in K_{R,\Omega}}
\int_\Omega |y-a|^{p_{R,\Omega}}\,\mathrm d\mu(y)
\leq
2^{p_{R,\Omega}-1}(C_2+1)
\biggl[
(\Lambda_m-\alpha)\mathcal B_{\Omega,\alpha}(\mu)
+\int_\Omega
\operatorname{dist}(y,K_{R,\Omega})^{p_{R,\Omega}}
\,\mathrm d\mu(y)
\biggr].
\]
Restricting both estimates to a common interval
of subcritical exponents, we combine this inequality
with \eqref{near critical mathcal A estimate}
and use the decomposition
\eqref{BM deficit decomposition} to prove
\hyperref[cor:quantitative-near-critical-stability]
{Theorem~\ref{cor:quantitative-near-critical-stability}}.
The resulting constants and exponent are independent
of $\alpha$ and $\mu$.

The same argument yields a stability estimate
with the additive correction $2\varepsilon_0(\alpha)$.
This estimate, together with the optimality of
the linear order of this particular correction,
is established in
\hyperref[near critical stability]
{Remark~\ref*{near critical stability}}.

On the unit ball $B$, we have
$K_{B,\alpha}=K_{R,B}=\{0\}$. The explicit Green function
gives the direct bound
\[
(\Lambda_m-\alpha)
\bigl(S_B(\alpha)-J_{B,\alpha}(y)\bigr)
\geq \gamma_m|y|^2,
\qquad y\in B,
\]
uniformly for $\alpha$ sufficiently close to $\Lambda_m$;
see \hyperref[near critical stability ball lemma]
{Lemma~\ref{near critical stability ball lemma}}.
Since $\mathcal B_{B,\alpha}(\mu)\geq0$, it follows that the
following ball-version stability estimate holds:
\begin{theorem}\label{near critical stability ball}
Let $B=B_1\subset\mathds{R}^{2m}$. There exist
$\alpha_{0}\in(0,\Lambda_m)$ and $C_m>0$ such that, for every
$\alpha\in(\alpha_{0},\Lambda_m)$ and every
$\mu\in\mathcal{P}(B)$,
\[
(\Lambda_m-\alpha)
\left[
S_B(\alpha)
-
\int_B
e^{\alpha(G_B\star\mu)(x)}\,\mathrm{d}x
\right]
\geq
C_m\int_B|y|^2\,\mathrm{d}\mu(y).
\]
Moreover, the exponent $2$ is optimal.
\end{theorem}
This gives exponent $2$ and no error term in the near-critical
stability result on the ball. The direct bound for
$J_{B,\alpha}$ makes the approximation by the Robin-function
profile unnecessary in this case.

\begin{remark}
The optimality of the exponent $2$ in
\hyperref[fixed alpha stability ball]
{Theorem~\ref*{fixed alpha stability ball}} and
\hyperref[near critical stability ball]
{Theorem~\ref*{near critical stability ball}}
means that the term $W_2(\mu,\delta_0)^2$
cannot be replaced by $W_2(\mu,\delta_0)^q$
with $0<q<2$, even with a different positive
stability constant.
We do not determine the largest admissible values
of the stability constants $C_{\alpha,m}$ and $C_m$.
\end{remark}

\begin{remark}
When $m=1$, the positivity of the Dirichlet Green function makes
the fixed-parameter result applicable on every smooth bounded
planar domain, for every $\alpha\in(0,4\pi)$. It quantifies the
distance from $\mu$ to the extremal measures
$\{\delta_a:a\in K_{\Omega,\alpha}\}$. The near-critical result instead provides a stability
estimate with respect to the set
$\{\delta_a:a\in K_{R,\Omega}\}$, which need not
coincide with the set of extremal measures for a fixed
$\alpha\in(0,4\pi)$.
The additive correction of order $4\pi-\alpha$
allows for this possible difference, while vanishing
as $\alpha\uparrow4\pi$. To the best of our knowledge,
stability estimates of these forms are new even for the classical
Dirichlet Laplacian.
\end{remark}

\subsection{Outline of the paper and notation}

The paper is organized as follows. \hyperref[review section]{Section \ref{review section}}
collects the results from \cite{doOSaniSilvaSharpBM} needed in
the stability analysis, including properties of the Green function,
the one-pole profile $J_{\Omega,\alpha}$, and the Robin function $R_{\Omega}$. \hyperref[real analytic theory]{Section~\ref{real analytic theory}}
establishes real-analyticity criteria and derivative estimates used
in the subsequent proofs. \hyperref[fixed stability section]{Section \ref{fixed stability section}} proves
the fixed-parameter stability estimate stated in \hyperref[stability fixed alpha]{Theorem \ref{stability fixed alpha}} and treats the unit ball separately. \hyperref[near critical section]{Section \ref{near critical section}}
proves the near-critical stability estimate stated in \hyperref[cor:quantitative-near-critical-stability]{Theorem \ref{cor:quantitative-near-critical-stability}} and establishes
the corresponding estimate on the unit ball. Finally, \hyperref[limitations and open questions]{Section \ref{limitations and open questions}}
discusses the limitations of the present approach and related open questions.

Throughout the paper, we use the following notation.
Unless otherwise stated, $m\geq1$ is an integer and
$\Omega\subset\mathds{R}^{2m}$ is a smooth bounded domain.
In particular, dependence on $\Omega$ implicitly includes
dependence on $m$.
We denote by $D_\Omega>0$ the diameter of $\Omega$, namely
\begin{equation} \label{eq:notation:diameter}
    D_{\Omega}:=\mathrm{diam}(\Omega)= \sup \left\{|x-y| \: : \: x,y \in \Omega \right\},
\end{equation}
and by $d(z)>0$ the distance of a point $z \in \Omega$ from the boundary $\partial \Omega$, namely
\[
    d(z):=\operatorname{dist}(z,\partial\Omega)= \inf \left\{ |z-y| \: : \: y \in \partial \Omega \right\}.
\]
We denote by $B(x,r)$ the open ball centered at $x$
with radius $r>0$. For balls centered at the origin,
we write $B_r:=B(0,r)$, and we set $B:=B_1$.
\section{Preliminaries for the stability analysis}
\label{review section}

This section collects the properties of the Green function,
the one-pole profile $J_{\Omega,\alpha}$ and the Robin function
$R_\Omega$ used in
\hyperref[fixed stability section]
{Section~\ref{fixed stability section}}
and
\hyperref[near critical section]
{Section~\ref{near critical section}}.
We recall the relevant results from
\cite{doOSaniSilvaSharpBM} and establish further
properties of the Green function. Throughout this work, we set
\begin{equation}\label{review critical constants}
c_m:=\frac{1}{2^{2m-1}\pi^m(m-1)!}.
\end{equation}
It follows from \eqref{Lambda m def} that
$c_m\Lambda_m=2m$.
\subsection{Identities and estimates for the Dirichlet Green function}

The Green function $G_\Omega$ admits the decomposition
\begin{equation}\label{review Green decomposition}
G_\Omega(x,y)
=
c_m\log\frac{D_{\Omega}}{|x-y|}
-H_{\Omega,x}(y),
\qquad x,y\in\Omega,\quad x\neq y,
\end{equation}
where, for each fixed $x\in\Omega$, $H_{\Omega,x}$
denotes the corresponding regular part.
The existence and uniqueness of the Dirichlet Green
function follow from classical elliptic theory;
see \cite[Theorem~3.3, p.~965]{ExistenceGreen}.
For each fixed $x\in\Omega$, the function
$H_{\Omega,x}$ is smooth and polyharmonic in $\Omega$. Since the Green function is symmetric, that is, $G_{\Omega}(x,y)=G_{\Omega}(y,x)$ for every $x,y \in \Omega,$ we see that $H_{\Omega,x}(y)=H_{\Omega,y}(x)$ for every $(x,y)\in \Omega \times \Omega \subseteq \mathds{R}^{4m}$ and it makes sense to define $H_\Omega:\Omega \times \Omega \to \mathds{R}$ by 
\begin{equation*}
    H_\Omega(x,y)\coloneqq H_{\Omega,x}(y)=H_{\Omega,y}(x)\quad \forall\, (x,y) \in \Omega \times \Omega.
\end{equation*}
We still call $H_{\Omega}$ the regular part of $G_{\Omega}.$ Its symmetry follows from
\eqref{review Green decomposition} and the symmetry
of $G_\Omega$.

The following proposition records the properties of the
Dirichlet Green function needed in the stability analysis.

\begin{proposition}[Green-function identities and estimates]
\label{review Green estimates}
There exists $C=C(\Omega)>0$ such that the following assertions
hold.

\begin{enumerate}[label=\textup{(\roman*)}]
\item For every $\varphi\in C_{\mathrm{cl}}^{2m}(\overline\Omega)$
and $y\in\Omega$,
\begin{equation}\label{review Green identity}
\varphi(y)
=
\int_\Omega
G_\Omega(x,y)(-\Delta)^m\varphi(x)\,\mathrm dx.
\end{equation}

\item The following pointwise estimate holds:
\begin{equation}\label{review global Green estimate}
|G_\Omega(x,y)|
\leq
C\log\left(
1+\frac{\min\{d(x),d(y)\}}{|x-y|}
\right),
\qquad x,y\in\Omega,\quad x\neq y.
\end{equation}

\item Uniformly with respect to $y\in\Omega$,
\begin{equation}\label{review Green away from pole}
|G_\Omega(x,y)|\leq C
\qquad
\text{for }x\in
\Omega\setminus B\left(y,\frac{d(y)}4\right).
\end{equation}

\item Define $W_y(x):=
G_\Omega(x,y)-G_{B(y,d(y)/2)}(x,y)$ for $x \in B(y,d(y)/2).$ 
Then $W_y$ is polyharmonic in $B(y,d(y)/2)$ and
\begin{equation}\label{review Green ball comparison}
\|W_y\|_{L^\infty(B(y,d(y)/4))}
\leq C
\qquad\text{for every }y\in\Omega.
\end{equation}

\item
For every compact set $K\subset\subset\Omega$, there exist
constants $h_0>0$, $\theta\in(0,1)$, $\rho>0$ and $d_0>0$
with the following properties.
For $y,z\in K$, the inequality $G_\Omega(x,y)\geq |G_\Omega(x,z)|+d_0$ holds for
$x\in B(y,\theta|y-z|)\setminus\{y\}$
when $0<|y-z|<h_0$, and for
$x\in B(y,\rho)\setminus\{y\}$
when $|y-z|\geq h_0$.
\end{enumerate}
\end{proposition}
\begin{proof}
Assertion \textup{(i)} is
\cite[Lemma~2.1]{doOSaniSilvaSharpBM}. Assertion \textup{(ii)} is the estimate of Mayboroda and Maz'ya
\cite[Theorem~3.1, formula~(3.6)]{Mazya}, applied with
$n=2m$ and $i=j=0.$ 
Assertion \textup{(iii)} is contained in
\cite[Lemma~2.4]{doOSaniSilvaSharpBM}. The bound in \textup{(iv)} is established in
\cite[proof of Lemma~2.4, in the argument for (2.19)]
{doOSaniSilvaSharpBM}, where $W_y$ is introduced and its
uniform $L^\infty$ estimate is proved. We state it separately
because it is used in
\hyperref[boundaryscaledexpansion]
{Lemma~\ref{boundaryscaledexpansion}}. We prove assertion \textup{(v)} below.

For $x\in B(x_0,R)\setminus\{x_0\}$, Boggio's formula gives
\begin{equation}\label{review centered Boggio formula}
G_{B(x_0,R)}(x,x_0)
=c_m\log\frac{R}{|x-x_0|}+
c_m\sum_{k=1}^{m-1}
\frac{(-1)^k}{2k}\binom{m-1}{k}
\left[
1-\left(\frac{|x-x_0|}{R}\right)^{2k}
\right].
\end{equation}
The sum is understood to be empty when $m=1$;
see \cite[(2.12)]{doOSaniSilvaSharpBM}.

The assertion is immediate if $K=\varnothing$.
Assume that $K\neq\varnothing$ and set $\delta:=\operatorname{dist}(K,\partial\Omega)>0$ and $C_m:=c_m\sum_{k=1}^{m-1}
\frac{1}{2k}\binom{m-1}{k}$ where $C_m=0$ when $m=1.$ For $w\in K$ and $0<|x-w|<d(w)/4$,
\eqref{review Green ball comparison} and
\eqref{review centered Boggio formula} give
\[
\left|
G_\Omega(x,w)
-c_m\log\frac{d(w)/2}{|x-w|}
\right|
\leq C+C_m.
\]
Since $\delta\leq d(w)\leq D_\Omega$, it follows that
\[
\left|
G_\Omega(x,w)
-c_m\log\frac{D_\Omega}{|x-w|}
\right|
\leq
C+C_m+c_m\log\frac{2D_\Omega}{\delta}.
\]

For $|x-w|\geq d(w)/4$, we have
$\delta/4\leq |x-w|\leq D_\Omega$.
Thus, \eqref{review Green away from pole} yields
\[
\left|
G_\Omega(x,w)
-c_m\log\frac{D_\Omega}{|x-w|}
\right|
\leq
C+c_m\log\frac{4D_\Omega}{\delta}.
\]
Setting $M_K:=C+C_m+c_m\log\frac{4D_\Omega}{\delta}>0,$ we therefore obtain, for every $x\in\Omega$ and $w\in K$
with $x\neq w$,
\begin{equation}\label{green stability lemma 1}
G_\Omega(x,w)
\geq
c_m\log\frac{D_\Omega}{|x-w|}-M_K,
\end{equation}
and
\begin{equation}\label{green stability lemma 2}
|G_\Omega(x,w)|
\leq
c_m\log\frac{D_\Omega}{|x-w|}+M_K.
\end{equation}

Choose $\theta\in(0,1/2)$ such that $c_m\log\frac{1-\theta}{\theta}>2M_K,$ and set
\[
d_0:=
\frac12\left(
c_m\log\frac{1-\theta}{\theta}-2M_K
\right)>0,
\qquad
h_0:=\frac{\delta}{2},
\qquad
\rho:=\theta h_0.
\]

Let $y,z\in K$ be distinct and take $x\in
B\bigl(y,\theta\min\{|y-z|,h_0\}\bigr)
\setminus\{y\}.$ Then $|x-y|<\theta h_0<\delta\leq d(y)$,
so $x\in\Omega$.
Moreover, $|x-y|<\theta|y-z|$, and hence $|x-z|
\geq |y-z|-|x-y|
>
(1-\theta)|y-z|.$ Consequently,
\begin{equation}\label{green stability lemma 3}
\frac{|x-z|}{|x-y|}
>
\frac{1-\theta}{\theta}.
\end{equation}

Combining
\eqref{green stability lemma 1},
\eqref{green stability lemma 2}
and \eqref{green stability lemma 3}, we obtain
\begin{equation*}
G_\Omega(x,y)-|G_\Omega(x,z)|
\geq
c_m\log\frac{|x-z|}{|x-y|}-2M_K
>
c_m\log\frac{1-\theta}{\theta}-2M_K
=2d_0>d_0.
\end{equation*}
The radius of the ball is $\theta|y-z|$
when $0<|y-z|<h_0$, and $\rho$
when $|y-z|\geq h_0$.
This completes the proof of assertion \textup{(v)}.
\end{proof}

We now prove that the regular part $H_\Omega$ is jointly
real analytic on $\Omega\times\Omega$.

\begin{lemma}\label{regular part is real analytic}
Let $\Omega\subseteq\mathds R^{2m}$ be a smooth bounded
domain. Then the regular part $H_\Omega$ belongs to
$L^1_{\mathrm{loc}}(\Omega\times\Omega)$ and is real
analytic on $\Omega\times\Omega$.
\end{lemma}
\begin{proof} The logarithmic term in
\eqref{review Green decomposition} is locally
integrable on $\Omega\times\Omega$.
By \eqref{review global Green estimate}, the same
holds for $G_\Omega$. The Green decomposition
therefore gives
$H_\Omega\in L^1_{\mathrm{loc}}(\Omega\times\Omega)$.

Now, let $\varphi \in C_0^{\infty}(\Omega \times \Omega)$ and for each $x \in \Omega$ fixed, define $\varphi_x(y)\coloneqq \varphi(x,y).$ We have $\varphi_x \in C_0^{\infty}(\Omega)$ for each $x \in \Omega.$ By the construction of the regular part of $G_{\Omega},$ we know that
\begin{equation*}
    \int_{\Omega} H_{\Omega,x}(y)(-\Delta_y)^{m}\varphi_x(y)\,\mathrm{d}y=0.
\end{equation*}
Next, since $H_\Omega \in L^{1}_{\mathrm{loc}}(\Omega \times \Omega)$ and $\varphi \in C_0^{\infty}(\Omega \times \Omega)$, we can apply Fubini's theorem, obtaining
\begin{equation*}
    \int_{\Omega \times \Omega} H_\Omega(x,y)(-\Delta_y)^{m}\varphi(x,y)\,\mathrm{d}x\,\mathrm{d}y=\int_{\Omega}\left[\int_{\Omega} H_{\Omega,x}(y)(-\Delta_y)^{m}\varphi_x(y)\,\mathrm{d}y\right]\mathrm{d}x=0.
\end{equation*}
The above relation shows that  $(-\Delta_y)^{m}H_\Omega=0$ in the sense of distributions on $\Omega \times \Omega.$ By the symmetry of $H_\Omega$, for each fixed
$y\in\Omega$, the function
$x\mapsto H_\Omega(x,y)=H_{\Omega,y}(x)$
is polyharmonic. The same argument therefore gives $(-\Delta_x)^{m}H_\Omega=0$ in the sense of distributions in $\Omega\times\Omega.$ To obtain an elliptic equation on $\Omega\times\Omega$,
consider the operator $\mathcal L:=(-\Delta_x)^m+(-\Delta_y)^m.$ Its principal symbol satisfies $|\xi|^{2m}+|\eta|^{2m}>0$ for every $(\xi,\eta)\in
\mathds R^{2m}\times\mathds R^{2m}
\setminus\{(0,0)\}.$ Thus, $\mathcal L$ is elliptic on $\Omega\times\Omega$. Since $\mathcal LH_\Omega=0$ in $\Omega \times \Omega$ in the sense of distributions, elliptic regularity
gives $H_\Omega\in C^\infty(\Omega\times\Omega)$;
see \cite[Corollary~6.34]{FollandPDE}.
Since the coefficients of $\mathcal L$ are constant
and the right-hand side is zero, analytic elliptic
regularity implies that $H_\Omega$ is real analytic
on $\Omega\times\Omega$; see
\cite[p.~215, discussion following Corollary~6.34]
{FollandPDE}.
\end{proof}

\subsection{Continuity and bounds for the one-pole profile $J_{\Omega,\alpha}$}

We use the notation $J_{\Omega,\alpha}$, $S_\Omega(\alpha)$, and
$K_{\Omega,\alpha}$ from the Introduction. For later use, we also set
\begin{equation}\label{review measure functional}
\mathcal F_{\Omega,\alpha}(\mu)
:=
\int_\Omega
e^{\alpha|(G_\Omega\star\mu)(x)|}\,\mathrm dx,
\qquad \mu\in\mathcal P(\Omega).
\end{equation}

The following proposition records properties of $J_{\Omega,\alpha}$
needed in the stability analysis, and combines \cite[Theorem~3.1, Lemmas~5.1--5.2 and Proposition~5.3]
{doOSaniSilvaSharpBM}.

\begin{proposition}
\label{review profile properties}
Let $0<\alpha<\Lambda_m$. Then $J_{\Omega,\alpha}$ is continuous
in $\Omega$, and
\begin{equation}\label{review profile boundary limit}
J_{\Omega,\alpha}(y)\longrightarrow|\Omega|
\qquad\text{as }d(y)\longrightarrow0.
\end{equation}
Moreover, $S_\Omega(\alpha)>|\Omega|$, so the maximizing set
$K_{\Omega,\alpha}$ is a nonempty compact subset of $\Omega$.
There is also a constant $C=C(\Omega)>0$ such that
\begin{equation}\label{review global profile estimate}
J_{\Omega,\alpha}(y)
\leq
C+C\frac{d(y)^{2m}}{\Lambda_m-\alpha}
\qquad
\text{for every }y\in\Omega,\quad
0<\alpha<\Lambda_m.
\end{equation}
\end{proposition}

\subsection{The Green function and the one-pole profile on the unit ball}

Let $B:=B_1\subset\mathds R^{2m}$. Boggio's formula
\cite{Boggioclassical} (see also
\cite[(2.9)]{doOSaniSilvaSharpBM}) implies that
$G_B(x,y)>0$ for all $x,y\in B$ with $x\neq y$. For $x,y\in B$, $x\neq y$, define
\[
[XY]^2:=1-2\langle x,y\rangle+|x|^2|y|^2,
\qquad
\rho_y(x):=\frac{|x-y|}{[XY]},
\]
and, for $0<t<1$,
\begin{equation}\label{review Boggio profile}
\Psi(t)
:=
c_m\left[
\log\frac1t
+\sum_{k=1}^{m-1}
\frac{(-1)^k}{2k}\binom{m-1}{k}(1-t^{2k})
\right].
\end{equation}
Then
\begin{equation}\label{review Boggio radial representation}
G_B(x,y)=\Psi(\rho_y(x)),
\qquad
\Psi'(t)=-\frac{c_m}{t}(1-t^2)^{m-1}<0.
\end{equation}

For fixed $\alpha\in(0,\Lambda_m)$, the function
$\mathscr H_\alpha(t):=e^{\alpha\Psi(t)}$ is a strictly decreasing
bijection from $(0,1)$ onto $(1,+\infty)$. For $\tau>1$, set
$t_{\alpha,\tau}:=\mathscr H_\alpha^{-1}(\tau)$. Given $y\in B$ and
$t\in(0,1)$, define $E_{y,t}:=\{x\in B:\rho_y(x)<t\}.$ Since $G_B(x,y)=\Psi(\rho_y(x))$, we have $\{x\in B:e^{\alpha G_B(x,y)}>\tau\}
=
E_{y,t_{\alpha,\tau}}$ for every $\tau>1.$ The sets $E_{y,t}$ are Euclidean balls:
\begin{equation}\label{review ball level set}
E_{y,t}
=
B\left(
\frac{1-t^2}{1-t^2|y|^2}y,
\frac{t(1-|y|^2)}{1-t^2|y|^2}
\right).
\end{equation}
Consequently,
\begin{equation}\label{review ball level measure}
|E_{y,t}|
=
|B|\left(
\frac{t(1-|y|^2)}{1-t^2|y|^2}
\right)^{2m}.
\end{equation}
Applying the layer-cake representation
\cite[Theorem~1.13]{Lieb} to
$e^{\alpha G_B(\cdot,y)}-1$ gives
\begin{equation}\label{review ball layer cake}
J_{B,\alpha}(y)
=
|B|+\int_1^\infty|E_{y,t_{\alpha,\tau}}|\,\mathrm{d}\tau.
\end{equation}
In particular, $J_{B,\alpha}$ is radial and strictly decreasing
as a function of $|y|$. Hence
\begin{equation}\label{review ball maximum set}
K_{B,\alpha}=\{0\},
\qquad
S_B(\alpha)=J_{B,\alpha}(0).
\end{equation}
The formulas for $E_{y,t}$ and the conclusions concerning
$J_{B,\alpha}$ are established in
\cite[proof of Theorem~1.3]{doOSaniSilvaSharpBM}.

\subsection{The Robin function and the near-critical behavior of $J_{\Omega,\alpha}$}

The Robin function associated with $G_\Omega$ is
\begin{equation}\label{review Robin function}
R_\Omega(y)
:=
\lim_{x\to y}
\left[
G_\Omega(x,y)-c_m\log\frac1{|x-y|}
\right]
=
c_m\log D_{\Omega}-H_\Omega(y,y).
\end{equation}

The following lemma gives a two-sided boundary estimate for
$R_\Omega$ and a uniform expansion of $G_\Omega$ near the pole, which in particular upgrades \cite[Lemma~7.1]{doOSaniSilvaSharpBM} from compact sets to the whole $\Omega.$

\begin{lemma}
\label{boundaryscaledexpansion}
There exist constants $C>0$ and $\kappa\in(0,1/8)$, depending only on $\Omega$, such that $\bigl|R_\Omega(y)-c_m\log d(y)\bigr|\leq C$ for every $y \in \Omega.$ Moreover,
\[
\left|
G_\Omega(x,y)-c_m\log\frac{1}{|x-y|}-R_\Omega(y)
\right|
\leq C\frac{|x-y|}{d(y)},
\quad
y\in\Omega,\quad
0<|x-y|<\frac{d(y)}{8}.
\]
In particular $G_\Omega(x,y)>0$ when $y \in \Omega$ and $0<|x-y|\leq\kappa d(y).$
\end{lemma}

\begin{proof}
Throughout the proof, $C>0$ denotes a constant depending
only on $\Omega$, which may change from line to line.
Fix $y\in\Omega$ and let $W_y$ be the function introduced in
\hyperref[review Green estimates]
{Proposition~\ref{review Green estimates}\textup{(iv)}}.
By \eqref{review Green ball comparison}, $\|W_y\|_{L^\infty(B(y,d(y)/4))}\leq C$ with a constant independent of $y$.

For $x\in B(y,d(y)/2)\setminus\{y\}$,
\eqref{review centered Boggio formula}, applied with
$x_0=y$ and $R=d(y)/2$, gives
\[
 \begin{aligned}
 G_{B(y,d(y)/2)}(x,y)
 =
 c_m\log\frac{d(y)}{2|x-y|}
 +
 c_m\sum_{k=1}^{m-1}
 \frac{(-1)^k}{2k}\binom{m-1}{k}
 \left[
 1-\left(\frac{2|x-y|}{d(y)}\right)^{2k}
 \right],
 \end{aligned}
\]
where the sum is understood to be empty when $m=1$. Combining this identity with
\eqref{review Green decomposition}, we obtain

 \begin{equation}\label{boundaryscaled1}
 W_y(x)
 =
 c_m\log\frac{2D_{\Omega}}{d(y)}-H_{\Omega,y}(x)
 -
 c_m\sum_{k=1}^{m-1}
 \frac{(-1)^k}{2k}\binom{m-1}{k}
 \left[
 1-\left(\frac{2|x-y|}{d(y)}\right)^{2k}
 \right].
 \end{equation}

Both sides of \eqref{boundaryscaled1} are smooth in the whole ball $B(y,d(y)/2)$, so the identity also holds at $x=y$. Evaluating it at $x=y$, we find
\[
 W_y(y)
 =
 c_m\log\frac{2D_{\Omega}}{d(y)}
 -
 H_{\Omega,y}(y)
 -
 c_m\sum_{k=1}^{m-1}
 \frac{(-1)^k}{2k}\binom{m-1}{k}.
\]
Since $H_{\Omega,y}(y)=c_m\log D_{\Omega}-R_\Omega(y)$, it follows that
\[
 R_\Omega(y)-c_m\log d(y)
 =
 W_y(y)-c_m\log 2
 +
 c_m\sum_{k=1}^{m-1}
 \frac{(-1)^k}{2k}\binom{m-1}{k}.
\]
Therefore, the uniform estimate for $W_y$ yields
\[
 \bigl|R_\Omega(y)-c_m\log d(y)\bigr|\leq C\quad \forall\, y \in \Omega.
\]

We next estimate the variation of the regular part. Define the rescaled function
\[
 v_y(\xi):=
 W_y\left(y+\frac{d(y)}{4}\xi\right),
 \qquad \xi\in B_1.
\]
The function $v_y$ is polyharmonic in $B_1$, that is, $(-\Delta)^{m}v_y(\xi)=0$ for every $\xi \in B_1,$ and satisfies $\|v_y\|_{L^\infty(B_1)}\leq C.$ Fix $p=4m>2m$. By the local estimate in
\cite[Theorem~2.20]{Gazzola},
\[
\begin{aligned}
\|v_y\|_{W^{2m,p}(B_{1/2})}
\leq C\|v_y\|_{L^1(B_1)}
\leq C|B_1|\|v_y\|_{L^\infty(B_1)}
\leq C.
\end{aligned}
\]
Morrey's inequality then gives
\[
\|\nabla_\xi v_y\|_{L^\infty(B_{1/2})}
\leq
C\|v_y\|_{W^{2m,p}(B_{1/2})}
\leq C.
\]
These constants are independent of $y$, since the
estimates are applied on fixed balls and $p$ depends
only on $m$.
Since
\[
 \nabla_{\xi} v_y(\xi)
 =
 \frac{d(y)}{4}
 \nabla_x W_y\left(y+\frac{d(y)}{4}\xi\right),
\]
we conclude that
\[
\|\nabla_x W_y\|_{L^\infty(B(y,d(y)/8))}
=
\frac4{d(y)}
\|\nabla_\xi v_y\|_{L^\infty(B_{1/2})}
\leq \frac{C}{d(y)}.
\]
For $x\in B(y,d(y)/8)$, the segment joining $y$ to $x$
lies in the same ball. Hence,
\[
W_y(x)-W_y(y)
=
\int_0^1
\nabla_x W_y\bigl(y+t(x-y)\bigr)\cdot(x-y)
\,\mathrm{d}t.
\]
The preceding gradient estimate therefore gives
\begin{equation}\label{boundaryscaled2}
 |W_y(x)-W_y(y)|
 \leq
 C\frac{|x-y|}{d(y)}.
\end{equation}

Subtracting \eqref{boundaryscaled1} evaluated at $x=y$ from the same identity evaluated at $x$, we obtain
\begin{equation}\label{boundaryscaled3}
 H_{\Omega,y}(y)-H_{\Omega,y}(x)
 =
 W_y(x)-W_y(y)
 -
 c_m\sum_{k=1}^{m-1}
 \frac{(-1)^k}{2k}\binom{m-1}{k}
 \left(\frac{2|x-y|}{d(y)}\right)^{2k}.
 \end{equation}
If $x\in B(y,d(y)/8)$, then
$2|x-y|/d(y)<1/4$. Consequently, for every
$k=1,\ldots,m-1$,
\[
\left(\frac{2|x-y|}{d(y)}\right)^{2k}
\leq
\left(\frac{2|x-y|}{d(y)}\right)^2
=
4\left(\frac{|x-y|}{d(y)}\right)^2.
\]
Since the coefficients of the finite sum depend only
on $m$, the triangle inequality gives for every $x \in B(y, d(y)/8),$
\[
 \left|
 c_m\sum_{k=1}^{m-1}
 \frac{(-1)^k}{2k}\binom{m-1}{k}
 \left(\frac{2|x-y|}{d(y)}\right)^{2k}
 \right|
 \leq
 C\left(\frac{|x-y|}{d(y)}\right)^2
 \leq
 C\frac{|x-y|}{d(y)}.
\]
Combining this estimate with \eqref{boundaryscaled2}, we obtain
\begin{equation}\label{boundaryscaled4}
 |H_{\Omega,y}(y)-H_{\Omega,y}(x)|
 \leq
 C\frac{|x-y|}{d(y)}, \quad x\in B(y,d(y)/8).
\end{equation}

Finally, \eqref{review Green decomposition} and
\eqref{review Robin function} give
\[
 G_\Omega(x,y)
 =
 c_m\log\frac{D_{\Omega}}{|x-y|}-H_{\Omega,y}(x)
 =
 c_m\log\frac{1}{|x-y|}
 +
 R_\Omega(y)
 +
 H_{\Omega,y}(y)-H_{\Omega,y}(x).
\]
It follows that
\[
 \left|
 G_\Omega(x,y)-c_m\log\frac{1}{|x-y|}-R_\Omega(y)
 \right|
 \leq
 C\frac{|x-y|}{d(y)}, \quad x\in B(y,d(y)/8)\setminus\{y\}.
\]

It remains to prove the positivity assertion. If $0<|x-y|\leq\kappa d(y)$, where $\kappa\in(0,1/8)$, then from the first assertion of this lemma and \eqref{boundaryscaled4}
\[
 \begin{aligned}
 G_\Omega(x,y)
 &=
 c_m\log\frac{d(y)}{|x-y|}
 +
 \bigl[R_\Omega(y)-c_m\log d(y)\bigr]
 +
 H_{\Omega,y}(y)-H_{\Omega,y}(x)\geq
 c_m\log\frac{1}{\kappa}-C-C\kappa.
 \end{aligned}
\]
Since
\(
 c_m\log\frac{1}{\kappa}-C-C\kappa\rightarrow+\infty\)
as  \(\kappa\rightarrow0^+
\),
we may choose $\kappa\in(0,1/8)$ sufficiently small, independently of $y$, such that $c_m\log\frac{1}{\kappa}-C-C\kappa>0.$ For this choice of $\kappa$, we have
\(
 G_\Omega(x,y)>0
\)
whenever $0<|x-y|\leq\kappa d(y)$.
\end{proof}

The function $R_\Omega$ is continuous in $\Omega$ and, by
\hyperref[boundaryscaledexpansion]
{Lemma~\ref{boundaryscaledexpansion}}, satisfies
\begin{equation}\label{review Robin boundary estimate}
R_\Omega(y)\leq C+c_m\log d(y)
\qquad\forall\,y\in\Omega.
\end{equation}
Consequently, $R_\Omega(y)\to-\infty$ as $d(y)\to0$, the maximum of
$R_\Omega$ is attained, and
\begin{equation}\label{review Robin maximum set}
K_{R,\Omega}
:=
\left\{y\in\Omega:R_\Omega(y)=\max_{z\in\Omega}R_\Omega(z)\right\}
\end{equation}
is a nonempty compact subset of $\Omega$.

The Robin function also determines the leading term of
the one-pole profile $J_{\Omega,\alpha}$ as $\alpha\uparrow\Lambda_m$.
More precisely, for every compact set
$K\subset\subset\Omega$,

\begin{equation}\label{review critical profile asymptotic}
\lim_{\alpha\uparrow\Lambda_m}
\sup_{y\in K}
\left|
(\Lambda_m-\alpha)J_{\Omega,\alpha}(y)
-2^{2m}\pi^{2m}e^{\Lambda_mR_\Omega(y)}
\right|
=0.
\end{equation}
The continuity of $R_\Omega$ follows from \eqref{review Robin function} and \hyperref[regular part is real analytic]{Lemma \ref{regular part is real analytic}}, while the asymptotic relation
\eqref{review critical profile asymptotic} is recalled
from \cite[Lemma~7.2]
{doOSaniSilvaSharpBM}.

For the unit ball, Boggio's formula yields the following
explicit expression for the Robin function.

\begin{proposition}
\label{prop:robin-function-ball}
Let $B:=B_1\subseteq\mathds{R}^{2m}$.
The Robin function associated with the Green function
$G_B$ is given by
\[
 R_B(y)
 =
 c_m\log(1-|y|^2)
 +
 c_m\sum_{k=1}^{m-1}
 \frac{(-1)^k}{2k}\binom{m-1}{k},
 \qquad y\in B,
\]
where the sum is understood to be empty when $m=1$. In particular, $R_B$ is radial and strictly decreasing with respect to the radial variable. Consequently,
\[
 \max_{y\in B}R_B(y)=R_B(0)
 =
 c_m\sum_{k=1}^{m-1}
 \frac{(-1)^k}{2k}\binom{m-1}{k},
\]
and $K_{R,B}=\{0\}$.
\end{proposition}

\begin{proof}
By \eqref{review Boggio profile} and
\eqref{review Boggio radial representation},
for $x,y\in B$ with $x\neq y$, we have
\[
 G_B(x,y)
 =
 c_m\log\frac{[XY]}{|x-y|}
 +
 c_m\sum_{k=1}^{m-1}
 \frac{(-1)^k}{2k}\binom{m-1}{k}
 \left[
 1-\left(\frac{|x-y|}{[XY]}\right)^{2k}
 \right],
\]
where
\(
 [XY]^2=1-2\langle x,y\rangle+|x|^2|y|^2
\). Since $D_B=2$, \eqref{review Green decomposition} gives
\[
 G_B(x,y)
 =
 c_m\log\frac{2}{|x-y|}-H_B(x,y).
\]
Comparing the two expressions, we obtain
\[
 H_{B}(x,y)
 =
 c_m\log\frac{2}{[XY]}
-
 c_m\sum_{k=1}^{m-1}
 \frac{(-1)^k}{2k}\binom{m-1}{k}
 \left[
 1-\left(\frac{|x-y|}{[XY]}\right)^{2k}
 \right].
\]
For each fixed $y\in B$, the expression on the right-hand
side admits a continuous extension to $x=y$. Moreover,
\(
 [YY]^2
 =
 1-2|y|^2+|y|^4
 =
 (1-|y|^2)^2\). Since $|y|<1$, it follows that
\(
 [YY]=1-|y|^2\). Evaluating the preceding expression for $H_{B}(\cdot,y)$ at $x=y$, we obtain
\[
 H_{B}(y,y)
 =
 c_m\log\frac{2}{1-|y|^2}
 -
 c_m\sum_{k=1}^{m-1}
 \frac{(-1)^k}{2k}\binom{m-1}{k}.
\]
By \eqref{review Robin function},
\(
 R_B(y)=c_m\log 2-H_{B}(y,y)
\), and therefore
\[
 R_B(y)
 =
 c_m\log(1-|y|^2)
 +
 c_m\sum_{k=1}^{m-1}
 \frac{(-1)^k}{2k}\binom{m-1}{k}.
\]

Thus, $R_B(y)$ depends only on $|y|$. Defining
\[
 \mathcal{R}_B(r)
 :=
 c_m\log(1-r^2)
 +
 c_m\sum_{k=1}^{m-1}
 \frac{(-1)^k}{2k}\binom{m-1}{k},
 \qquad r\in[0,1),
\]
we have
\(
 R_B(y)=\mathcal{R}_B(|y|)
\). Furthermore, $\mathcal{R}_B'(r)
 =
 -\frac{2c_mr}{1-r^2}<0$ for every $r \in (0,1).$ Hence $\mathcal{R}_B$ is strictly decreasing in $[0,1)$, and its unique maximum is attained at $r=0$. Consequently, $K_{R,B}=\{0\}.$
\end{proof}
\section{Real-analyticity criteria and derivative estimates}
\label{real analytic theory}

This section establishes general results on real analyticity
that will be used to prove that $J_{\Omega,\alpha}$ is real analytic
for fixed $\alpha\in(0,\Lambda_m)$ under the assumption
$G_\Omega\geq0$.

Let $U\subseteq\mathds R^n$ be open. A function $f:U\to\mathds R$
is real analytic if, in a neighborhood of each point $y_0\in U$,
it agrees with a convergent power series centered at $y_0$.
For a multi-index $\gamma=(\gamma_1,\ldots,\gamma_n)$, write
$|\gamma|=\gamma_1+\cdots+\gamma_n$ and
$\gamma!=\gamma_1!\cdots\gamma_n!$.
We use the following equivalent criterion, 
obtained from \cite[Proposition~2.2.10]{Krantz}
by a finite covering argument: a function
$f\in C^\infty(U)$ is real analytic if and only if, for every
compact set $K\subset\subset U$, there exist $C_K,A_K>0,$ independent of the multi-index
$\gamma$, such that
\[
\sup_{y\in K}|\partial^\gamma f(y)|
\leq C_K A_K^{|\gamma|}\gamma!
\qquad\text{for every multi-index }\gamma.
\]
For a family of functions, we call these factorial estimates
locally uniform when the same constants $C_K$ and $A_K$ apply
to every member of the family.

Our first lemma gives factorial derivative estimates for
polyharmonic functions on compact subsets of their domain.

\begin{lemma}\label{polyharmonic analytic} 
Let $V\subseteq\mathds R^n$ be open, let $K\subset\subset V$ be compact,
and let $u\in C^{2m}(V)\cap L^\infty(V)$ satisfy
$(-\Delta)^m u=0$ in $V$.
Then there exists a constant $A=A(n,m,K,V)>0$ such that
\begin{equation*}
    \sup_{K}|\partial^{\gamma}u|\leq  A^{|\gamma|}\gamma!\lVert u\rVert_{L^{\infty}(V)}
\end{equation*}
for every multi-index $\gamma \in \mathds{N}^{n}.$
\end{lemma}
\begin{proof} By interior elliptic regularity, $u\in C^\infty(V)$.
The case $|\gamma|=0$ is immediate, so suppose that
$|\gamma|\geq1$.
Choose $R>0$, depending only on $K$ and $V$, such that
$\overline{B(x,R)}\subset V$ for every $x\in K$.
Fix $x\in K$ and set $\delta:=R/(2|\gamma|)$. Now, consider the finite sequence of radii $R_j \coloneqq R-\delta j$ for $j=0,1,\dots, |\gamma|.$ Thus $R_0=R$, $R_{|\gamma|}=R/2$ and we have a finite sequence of compactly contained balls
\begin{equation*}
    B(x,R_{|\gamma|})\subset\subset B(x,R_{|\gamma|-1})\subset\subset \dots \subset\subset B(x,R_{0})\subset\subset V,
\end{equation*}
where $R_j-R_{j+1}=\delta$ for every $j=0,1,\dots,|\gamma|-1.$

Next, for each $j$ observe that $ z \in B(x,R_{j+1})$ implies $B(z,R_j-R_{j+1})\subseteq B(x,R_j).$ Thus, by the local $L^p$ estimate (see page 44 of \cite{Gazzola}) and Morrey's inequality, after scaling, we have for any smooth function $v$ that is polyharmonic in $V$ that
\begin{equation*}
   |\nabla v(z)|\leq \sup_{B(z,(R_j-R_{j+1})/2)} |\nabla v|\leq \frac{C}{R_j-R_{j+1}}\sup_{B(z,R_j-R_{j+1})} |v|,
\end{equation*}
which implies
\begin{equation}\label{fatorial estimate 1}
    \sup_{B(x,R_{j+1})}|\nabla v|\leq \frac{C}{\delta}\sup_{B(x,R_j)}|v|,
\end{equation}
where $C=C(n,m)>0$ is independent of $j$, $z$, $\delta$, and $v$. Now, for each $j=0,1,\dots, |\gamma|$ define $M_j \coloneqq \max_{|\beta|=j}\sup_{B(x,R_j)}|\partial^{\beta} u|.$ In particular $M_0=\sup_{B(x,R)}|u|\leq \lVert u\rVert_{L^{\infty}(V)}$. We observe that $\partial^{\beta} u$ is also polyharmonic in $V.$ Indeed, $u \in C^{\infty}(V)$ and $(-\Delta)^{m}(\partial^{\beta} u)=\partial^{\beta}((-\Delta)^{m} u)=0$ in $V.$ Now, we apply \eqref{fatorial estimate 1} to $v =\partial^{\beta} u$ and obtain for each $j=0,1,\dots,|\gamma|-1$
\begin{equation*}
    \sup_{B(x,R_{j+1})}|\nabla \partial^{\beta}u|\leq \frac{C}{\delta} \sup_{B(x,R_j)} |\partial^{\beta} u|.
\end{equation*}
Every derivative of order $j+1$ is a component of
$\nabla\partial^\beta u$ for some $|\beta|=j$.
Taking the maximum over these multi-indices therefore gives $M_{j+1}\leq \frac{C}{\delta}M_j$ for $j=0,1,\dots, |\gamma|-1.$ We now iterate the above formula and conclude that
\begin{equation*}
    M_{|\gamma|}\leq \left(\frac{2C |\gamma|}{R}\right)^{|\gamma|}M_0\leq \left(\frac{2C |\gamma|}{R}\right)^{|\gamma|}\lVert u\rVert_{L^{\infty}(V)}.
\end{equation*}
In particular, it implies 
\begin{equation}\label{fatorial estimate 3}
    |\partial^{\gamma}u(x)|\leq \left(\frac{2C |\gamma|}{R}\right)^{|\gamma|}\lVert u\rVert_{L^{\infty}(V)}\quad \forall\, x \in K.
\end{equation}
Finally, using
$|\gamma|^{|\gamma|}\leq e^{|\gamma|}|\gamma|!$
and $|\gamma|!\leq n^{|\gamma|}\gamma!$
in \eqref{fatorial estimate 3}, and taking the supremum
over $x\in K$, we obtain
\[
\sup_K|\partial^\gamma u|
\leq
\left(\frac{2Cen}{R}\right)^{|\gamma|}
\gamma!\|u\|_{L^\infty(V)}.
\]
The conclusion follows with $A:=2Cen/R$, which depends
only on $n,m,K,V$.
\end{proof}

The one-pole profile $J_{\Omega,\alpha}$ is defined by an integral in which the pole
is a parameter. To deduce analyticity after integration, the
factorial constants must be independent of the integration
variable, while the derivatives must admit an integrable
majorant. The next lemma states this criterion.

\begin{lemma}\label{analyticity integrability} Let $(X,\mu)$ be a measure space and $U \subseteq \mathds{R}^{n}$ be an open set. Assume that $s\mapsto F(s,y)$ is measurable for every $y\in U$
and that, for almost every $s\in X$, the map
$y\mapsto F(s,y)$ belongs to $C^\infty(U)$. Suppose moreover that, for every compact $K \subset \subset U$, there exist constants $C_K,A_K>0$ and a nonnegative function $w_K\in L^1(X,\mu)$ such that
\begin{equation}\label{factorial estimate for integrability}
    |\partial_y^{\gamma} F(s,y)|\leq C_KA_K^{|\gamma|}\gamma!w_K(s),
\end{equation}
for almost every $s\in X$, every $y\in K$, and every
multi-index $\gamma\in\mathds N^n$. Then the function
$$\mathcal{F}(y) \coloneqq \int_{X} F(s,y)\,\mathrm{d}\mu(s) $$
is real analytic in $U$.
\end{lemma}
\begin{proof}
The estimate with $\gamma=0$ implies that
$F(\cdot,y)\in L^1(X,\mu)$ for every $y\in U$.
Let $K\subset\subset U$ be compact and choose a compact
$K_1\subset\subset U$ with $K\subset\operatorname{int}(K_1)$.
The estimates on $K_1$ provide integrable majorants for
the derivatives and their difference quotients.
Repeated application of the dominated convergence theorem
therefore shows that $\mathcal F\in C^\infty(U)$ and that
\[
\partial_y^\gamma\mathcal F(y)
=
\int_X\partial_y^\gamma F(s,y)\,\mathrm d\mu(s).
\]
Thus, for every $y\in K$,
\[
|\partial_y^\gamma\mathcal F(y)|
\leq
C_K A_K^{|\gamma|}\gamma!\,
\|w_K\|_{L^1(X,\mu)}.
\]
The result follows from
\cite[Proposition~2.2.10]{Krantz}.
\end{proof}

In the application to $J_{\Omega,\alpha}$, the integrand contains
products and exponentials of functions for which uniform
factorial estimates are available. The following lemma shows
that these estimates are preserved by both operations.

\begin{lemma}\label{stability under exp and product} Let $U\subseteq \mathds{R}^{N}$ be an open set and $\{u_p\}_{p \in P}\subseteq C^{\infty}(U)$ be a family of functions that satisfies a locally uniform factorial estimate, that is, for every compact set $K \subset\subset U$, there exist constants $C_K,A_K>0$ such that,
\begin{equation*}
    \lVert \partial^{\gamma}u_p\rVert_{L^{\infty}(K)}\leq C_KA_K^{|\gamma|}\gamma!\quad \forall\, p \in P,\forall\,\gamma \in \mathds{N}^{N}.
\end{equation*}
Then,
\begin{itemize}
    \item For every fixed $\alpha\in\mathds R$,
the family $\{e^{-\alpha u_p}\}_{p\in P}$
satisfies the locally uniform factorial estimate.
    \item If $\{v_p\}_{p \in P}\subseteq C^{\infty}(U)$ is another family satisfying the locally uniform factorial estimate, we have that $\{u_p v_p\}_{p \in P}$ also satisfies this property.
\end{itemize}     
\end{lemma}
\begin{proof}Let $K \subset\subset U$ be a compact set and choose another compact set $K_1$ such that $K \subset \subset \mathrm{int}(K_1)$ and $K_1 \subset \subset U.$ Applying the hypothesis on the compact set $K_1,$ we can find constants $C,A>0$, independent of $p \in P,$ such that
\begin{equation}\label{exterior tech lemma 1}
    \lVert \partial^{\gamma} u_p\rVert_{L^{\infty}(K_1)}\leq C A^{|\gamma|}\gamma!\quad \forall\,p \in P,\forall\, \gamma \in \mathds{N}^{N}.
\end{equation}
Choose $r>0$ such that $rA<1$ and define for each $p \in P,$
\begin{equation*}
    \lVert u_p \rVert_{r,K_1}\coloneqq \sum_{\gamma \in \mathds{N}^{N}}\frac{r^{|\gamma|}}{\gamma!}\lVert \partial^{\gamma} u_p\rVert_{L^{\infty}(K_1)}.
\end{equation*}
From \eqref{exterior tech lemma 1}, we obtain
\begin{equation*}
\lVert u_p\rVert_{r,K_1}
\leq C\sum_{\gamma\in\mathds N^N}(rA)^{|\gamma|}
=C\left(\sum_{j=0}^{\infty}(rA)^j\right)^N
=\frac{C}{(1-rA)^N}.
\end{equation*}
Thus, setting $M:=\frac{C}{(1-rA)^N},$ we have $\lVert u_p\rVert_{r,K_1}\leq M$ for every
$p\in P$.

We claim that, for $u,v\in C^\infty(U)$ satisfying
$\lVert u\rVert_{r,K_1}<\infty$ and
$\lVert v\rVert_{r,K_1}<\infty$, we have
\begin{equation}\label{exterior tech lemma 2}
\lVert uv\rVert_{r,K_1}
\leq
\lVert u\rVert_{r,K_1}\lVert v\rVert_{r,K_1}.
\end{equation}
Indeed, by the Leibniz formula $\partial^{\gamma}(uv)=\sum_{\delta \leq \gamma}\binom{\gamma}{\delta}(\partial^{\delta}u)(\partial^{\gamma-\delta}v).$ Thus,
\begin{align*}
    \frac{r^{|\gamma|}}{\gamma!}\lVert \partial^{\gamma} (uv)\rVert_{L^{\infty}(K_1)}&\leq \sum_{\delta \leq \gamma} \frac{r^{|\gamma|}}{\gamma!}\binom{\gamma}{\delta}\lVert \partial^{\delta} u\rVert_{L^{\infty}(K_1)}\lVert\partial^{\gamma-\delta}v \rVert_{L^{\infty}(K_1)}\\
    &=\sum_{\delta \leq \gamma} \left(\frac{r^{|\delta|}}{\delta!}\lVert \partial^{\delta} u\rVert_{L^{\infty}(K_1)}\right)\left(\frac{r^{|\gamma-\delta|}}{(\gamma-\delta)!}\lVert \partial^{\gamma-\delta}v \rVert_{L^{\infty}(K_1)}\right),
\end{align*}
and summing over all multi-indices $\gamma \in \mathds{N}^{N},$ we obtain \eqref{exterior tech lemma 2}.

Choose an open set $W$ such that
$K\subset W$ and
$\overline W\subset\operatorname{int}(K_1)$. Let $\alpha \in \mathds{R}$ be fixed and define for each natural number $n \geq 0$ the function
\begin{equation*}
    f_{n,p}(y)\coloneqq \frac{(-\alpha)^{n}}{n!}u_p(y)^{n}.
\end{equation*}
In this way $ F_p(y)\coloneqq \sum_{n=0}^{\infty}f_{n,p}(y)=e^{-\alpha u_p(y)}$ for every $y \in U.$ By \eqref{exterior tech lemma 2}, we also have
\begin{align*}
    \sum_{n=0}^{\infty} \lVert f_{n,p}\rVert_{r,K_1}=\sum_{n=0}^{\infty} \frac{|\alpha|^{n}}{n!}\lVert  u_p^{n}\rVert_{r,K_1} \leq \sum_{n=0}^{\infty} \frac{|\alpha|^{n}}{n!}\lVert  u_p\rVert_{r,K_1}^{n}\leq \sum_{n=0}^{\infty} \frac{|\alpha|^{n}}{n!}M^n=e^{|\alpha|M}.
\end{align*}
In particular, for every multi-index
$\gamma\in\mathds N^N$, $\sum_{n=0}^{\infty}
\lVert\partial^\gamma f_{n,p}\rVert_{L^\infty(K_1)}
<\infty.$ Since $W\subset\operatorname{int}(K_1)$ and the
summands are smooth, the series of derivatives
converge uniformly in $W$. We may therefore
differentiate term by term and obtain
\[
\partial^\gamma F_p(y)
=
\partial^\gamma(e^{-\alpha u_p(y)})
=
\sum_{n=0}^{\infty}\partial^\gamma f_{n,p}(y),
\qquad y\in W,
\]
and since $K \subseteq W\subseteq K_1$ we have
\begin{align*}
    \frac{r^{|\gamma|}}{\gamma!}\lVert \partial^{\gamma} (e^{-\alpha u_p}) \rVert_{L^{\infty}(K)}&\leq \sum_{n=0}^{\infty} \frac{r^{|\gamma|}}{\gamma!}\lVert \partial^{\gamma} f_{n,p}\rVert_{L^{\infty}(K_1)}
    \leq \sum_{n=0}^{\infty} \lVert f_{n,p}\rVert_{r,K_1}
    \leq e^{|\alpha|M}.
\end{align*}
Consequently, $\lVert \partial^{\gamma} (e^{-\alpha u_p}) \rVert_{L^{\infty}(K)}\leq r^{-|\gamma|}\gamma!e^{|\alpha| M}.$ This proves the first item, since $r$ and $M$ are independent of $p$.

For the second item, choose $r>0$ such that
$rA_u<1$ and $rA_v<1$, where $A_u$ and $A_v$
are the constants in the factorial estimates
on $K$ for the two families. These estimates
give constants $M_u,M_v>0$, independent of $p$,
such that $\lVert u_p\rVert_{r,K}\leq M_u$ and $\lVert v_p\rVert_{r,K}\leq M_v.$ Applying \eqref{exterior tech lemma 2} with
$K$ in place of $K_1$, we obtain
\begin{align*}
\lVert\partial^\gamma(u_pv_p)\rVert_{L^\infty(K)}
\leq r^{-|\gamma|}\gamma!\,
\lVert u_pv_p\rVert_{r,K}
\leq M_uM_v\,r^{-|\gamma|}\gamma!,
\end{align*}
which proves the second item.
\end{proof}

We also need estimates that are uniform in an auxiliary
parameter without calculating each derivative separately.
The final lemma supplies them when the dependence on both
the parameter and the variable is real analytic and the
parameter ranges over a compact set.

\begin{lemma}\label{factorial uniformity in product of compacts}
Let $W\subseteq\mathds R^q$ and
$U\subseteq\mathds R^N$ be open sets, and assume
that $F$ is real analytic on $W\times U$.
For every pair of compact sets $P\subset\subset W$ and
$K\subset\subset U$, there exist constants
$C_{P,K},A_{P,K}>0$ such that
\[
|\partial_y^\gamma F(p,y)|
\leq C_{P,K}A_{P,K}^{|\gamma|}\gamma!
\]
for every $p\in P$, $y\in K$, and
$\gamma\in\mathds N^N$.
\end{lemma}

\begin{proof}
Since $P\times K\subset\subset W\times U$, the
analyticity criterion for compact sets recalled
at the beginning of this section gives constants
$C_{P,K},A_{P,K}>0$ such that
\[
\sup_{(p,y)\in P\times K}
\left|\partial_{(p,y)}^\sigma F(p,y)\right|
\leq C_{P,K}A_{P,K}^{|\sigma|}\sigma!
\]
for every $\sigma\in\mathds N^{q+N}$.

Given $\gamma\in\mathds N^N$, take $\sigma=(0,\gamma)$,
where $0$ denotes the zero multi-index in
$\mathds N^q$. Then
$\partial_{(p,y)}^\sigma F=\partial_y^\gamma F$,
$|\sigma|=|\gamma|$, and $\sigma!=\gamma!$,
which gives the desired estimate.
\end{proof}

\section{Stability for a fixed subcritical exponent}
\label{fixed stability section}

Fix $\alpha\in(0,\Lambda_m)$, with $\Lambda_m$ as in
\eqref{Lambda m def}. We establish
\hyperref[stability fixed alpha]
{Theorem~\ref{stability fixed alpha}}.
The assumption $G_{\Omega}(x,y) \geq 0$ for every $x,y \in \Omega$ with $x \neq y,$ allows us to omit the absolute values
in the definitions of $J_{\Omega,\alpha}$ and
$\mathcal F_{\Omega,\alpha}$, given in
\eqref{one pole profile} and
\eqref{review measure functional}, respectively.

The proof follows the decomposition
\eqref{BM deficit decomposition} of the Brezis--Merle
deficit into $\mathcal A_{\Omega,\alpha}$ and
$\mathcal B_{\Omega,\alpha}$.
We first establish the real analyticity of
$J_{\Omega,\alpha}$ and apply
\hyperref[Lojasiewicz]
{\L{}ojasiewicz inequality
(Theorem~\ref{Lojasiewicz})}
to $S_\Omega(\alpha)-J_{\Omega,\alpha}$.
The resulting lower bound for $\mathcal A_{\Omega,\alpha}$
is then combined with a quantitative estimate for
the Jensen deficit $\mathcal B_{\Omega,\alpha}$
to obtain the desired stability inequality.

Finally, we specialize this analysis to the unit ball,
where the unique extremal measure is $\delta_0$.
The explicit expression for the one-pole profile $J_{B,\alpha}$
yields a quadratic stability estimate with an
explicit positive constant, and we prove that
the exponent $2$ is optimal.

\subsection{Real analyticity of $J_{\Omega,\alpha}$}
The estimate for the term $\mathcal A_{\Omega,\alpha}$
in \eqref{BM deficit decomposition} relies on
\hyperref[Lojasiewicz]
{\L{}ojasiewicz inequality
(Theorem~\ref{Lojasiewicz})}
applied to $S_\Omega(\alpha)-J_{\Omega,\alpha}$,
whose zero set is $K_{\Omega,\alpha}$.
We therefore need to establish the real analyticity
of $J_{\Omega,\alpha}$.

Having proved the joint real analyticity of $H_\Omega$
in \hyperref[regular part is real analytic]
{Lemma~\ref{regular part is real analytic}},
we turn to the integral defining $J_{\Omega,\alpha}$.
The logarithmic term in
\eqref{review Green decomposition} contributes
the singular factor $|x-y|^{-\alpha c_m}$
to $e^{\alpha G_\Omega(x,y)}$.
To handle this singularity, the proof below treats
the integral near the pole separately from the
remaining contribution and applies the criteria
and derivative estimates developed in
\hyperref[real analytic theory]
{Section~\ref{real analytic theory}}.
This yields the following theorem.

\begin{theorem}\label{Jalpha is analytic}
Assume that $G_\Omega(x,y)\geq0$ for every
$x,y\in\Omega$ with $x\neq y$.
Then, for every $\alpha\in(0,\Lambda_m)$, the function
\[
J_{\Omega,\alpha}(y)
=
\int_\Omega e^{\alpha G_\Omega(x,y)}\,\mathrm{d}x
\]
is real analytic in $\Omega$.
\end{theorem}
\begin{proof} Fix $\alpha\in(0,\Lambda_m)$.
Throughout the proof, $C_K$ and $A_K$ denote positive
constants whose values may change from line to line. Using the Green function decomposition \eqref{review Green decomposition}, we write

\begin{equation*}
    J_{\Omega,\alpha}(y)=D_{\Omega}^{\alpha c_m}I(y), \quad \text{ where } \quad I(y)=I_{\Omega,\alpha}(y) \coloneq \int_{\Omega} |x-y|^{-\alpha c_m}e^{-\alpha H_{\Omega}(x,y)}\,\mathrm{d}x.
\end{equation*}
Our objective is to prove that $I$ is real analytic in $\Omega.$ To achieve this, let $y_0 \in \Omega$ be fixed, let $R>0$ be such that $B(y_0,2R)\subset\subset \Omega$ and split $I(y)$ as follows:
\[
    I(y)=\int_{B(y_0,2R)}|x-y|^{-\alpha c_m}e^{-\alpha H_\Omega(x,y)}\,\mathrm{d}x+\int_{\Omega\setminus B(y_0,2R)}|x-y|^{-\alpha c_m}e^{-\alpha H_\Omega(x,y)}\,\mathrm{d}x
    =I_{\mathrm{loc}}(y)+I_{\mathrm{ext}}(y).
\]
Our objective is to show that $I_{\mathrm{loc}}$ and $I_{\mathrm{ext}}$ are both real analytic in $B(y_0,R).$ Since the chosen point $y_0 \in \Omega$ is arbitrary, this is enough to conclude the result.

\textbf{Analysis of the interior integral.} Let $y \in B(y_0,R)$ be fixed and write any $x\in B(y_0,2R)\setminus\{y\}$ as
$x=y+r\theta$, with $\theta\in\mathds{S}^{2m-1}$
and $0<r<\rho(y,\theta)$, where $\rho(y,\theta)$ satisfies $y+\rho(y,\theta)\theta \in \partial B(y_0,2R),$ precisely,
\begin{equation}\label{analytic interior 1}
    \rho(y,\theta)=-\langle y-y_0,\theta\rangle+\sqrt{4R^2-|y-y_0|^2+\langle y-y_0,\theta\rangle^{2}}.
\end{equation}
We also remark that $R\leq\rho(y,\theta)\le 3R$. Indeed, since $y\in B(y_0,R)$, the triangle inequality gives
\[
2R
=
|y+\rho(y,\theta)\theta-y_0|
\leq |y-y_0|+\rho(y,\theta)
<R+\rho(y,\theta).
\]
Hence $\rho(y,\theta)>R$,
while the estimate $\rho(y,\theta)\leq 3R$ is a direct consequence of the Cauchy-Schwarz inequality.

The change-of-variables formula gives
\begin{equation*}
    I_{\mathrm{loc}}(y)=\int_{\mathds{S}^{2m-1}}\int_{0}^{\rho(y,\theta)}r^{2m-1-\alpha c_m}e^{-\alpha H_\Omega(y+r\theta,y)}\,\mathrm{d}r\,\mathrm{d}\theta.
\end{equation*}
With the further substitution $r=t\rho(y,\theta),$ for $0<t<1,$ we obtain
\begin{equation}\label{analytic interior 2}
    I_{\mathrm{loc}}(y)=\int_{\mathds{S}^{2m-1}}\int_{0}^{1} t^{2m-1-\alpha c_m}A(t,\theta,y)\,\mathrm{d}t\,\mathrm{d}\theta,
\end{equation}
where
\begin{equation*}
    A(t,\theta,y)\coloneqq \rho(y,\theta)^{2m-\alpha c_m}e^{-\alpha H_\Omega(y+t\rho(y,\theta)\theta,y)}.
\end{equation*}

Let $K\subset\subset B(y_0,R)$ be an arbitrary compact set. Now, denoting $\mathcal{A}\coloneqq \{\theta \in \mathds{R}^{2m}:1/2<|\theta|<3/2\}$ and defining $\tilde{\rho}: B(y_0,R)\times \mathcal{A}\to\mathds{R}$ by
\begin{equation*}
    \tilde{\rho}(y,\theta)=\frac{-\langle y-y_0,\theta \rangle+\sqrt{\langle y-y_0,\theta \rangle^{2}+|\theta|^2(4R^2-|y-y_0|^2)}}{|\theta|^2},
\end{equation*}
we see that $4R^2-|y-y_0|^{2}>3R^2$ and, as a consequence, $\tilde{\rho}$ is real analytic in $B(y_0,R) \times \mathcal{A}$ and $\tilde{\rho}(y,\theta)=\rho(y,\theta)$ in $B(y_0,R)\times \mathds{S}^{2m-1}.$ For $\theta\in\mathcal A$, set
$\widehat\theta:=\theta/|\theta|$.
Since $\theta=|\theta|\widehat\theta$, we can write

\begin{equation*}
\tilde{\rho}(y,\theta)
=
\frac{1}{|\theta|}
\left[
-\langle y-y_0,\widehat\theta\rangle
+
\sqrt{
\langle y-y_0,\widehat\theta\rangle^2
+4R^2-|y-y_0|^2
}
\right]
=
\frac{\rho(y,\widehat\theta)}{|\theta|}.
\end{equation*}

Using $R\leq\rho(y,\widehat\theta)\leq3R$ and
$1/2<|\theta|<3/2$, we obtain $\frac{2R}{3}
<
\frac{R}{|\theta|}
\leq
\tilde{\rho}(y,\theta)
\leq
\frac{3R}{|\theta|}
<
6R$ for every $(y,\theta)\in B(y_0,R)\times\mathcal A$. Consequently, the map $(y,\theta)\mapsto
\tilde{\rho}(y,\theta)^{2m-\alpha c_m}$ is real analytic on $B(y_0,R)\times\mathcal A$. Thus, by \hyperref[factorial uniformity in product of compacts]{Lemma \ref{factorial uniformity in product of compacts}}, there exist constants $A_K,C_K>0,$ such that
\begin{equation}\label{analytic interior 3}
    \sup_{y \in K}|\partial_y^{\gamma}\rho(y,\theta)^{2m-\alpha c_m}|\leq C_K A_K^{|\gamma|}\gamma!\quad \forall\, \gamma \in \mathds{N}^{2m},
\end{equation}
uniformly in $\theta \in \mathds{S}^{2m-1}.$

Centering the polar coordinates at $y$ places the
singularity $x=y$ at $r=0$ for every $y$.
The rescaling $r=t\rho(y,\theta)$ then fixes the
integration domain as $(0,1)\times\mathds S^{2m-1}$.
Thus, in \eqref{analytic interior 2}, the singular
weight $t^{2m-1-\alpha c_m}$ is independent of $y$,
and the dependence on $y$ is contained in
$A(t,\theta,y)$.

The estimate \eqref{analytic interior 3} already
controls the derivatives of the factor
$\rho(y,\theta)^{2m-\alpha c_m}$.
To treat the composition with $H_\Omega$ in the
exponential factor, define
$\Psi:[0,1]\times\mathds S^{2m-1}\times K
\to\mathds R^{2m}$ by 
$$
\Psi(t,\theta,y):=y+t\rho(y,\theta)\theta.$$
 For $0\leq t\leq1$, the point $\Psi(t,\theta,y)$
lies on the segment joining $y$ to
$y+\rho(y,\theta)\theta\in\partial B(y_0,2R)$.
Hence, $\Psi([0,1]\times\mathds S^{2m-1}\times K)
\subseteq\overline{B(y_0,2R)}
\subset\subset\Omega.$ We extend $\Psi$ by defining
\[
\tilde{\Psi}:
\mathds R\times\mathcal A\times B(y_0,R)
\longrightarrow\mathds R^{2m},
\qquad
\tilde{\Psi}(t,\theta,y)
:=
y+t\tilde{\rho}(y,\theta)\theta.
\]
Since $\tilde{\rho}$ is real analytic on
$B(y_0,R)\times\mathcal A$, the map
$\tilde{\Psi}$ is real analytic on its domain.
Moreover, $\tilde{\Psi}=\Psi$ on
$[0,1]\times\mathds S^{2m-1}\times K$. By continuity of $\tilde{\Psi}$ and compactness of
$[0,1]\times\mathds S^{2m-1}\times K$, there exist
open sets
$W\subseteq\mathds R\times\mathds R^{2m}$
and $V_K\subseteq\mathds R^{2m}$ such that $[0,1]\times\mathds S^{2m-1}
\subset\subset W
\subset\subset\mathds R\times\mathcal A$ and $K\subset\subset V_K\subset\subset B(y_0,R),$ and $\tilde{\Psi}(t,\theta,y)\in\Omega$ for every $(t,\theta,y)\in W\times V_K.$ In this way, the map $\tilde{\Psi}: W \times V_K \to \Omega$ is well defined and real analytic, and clearly the map $\mathcal{T}:W \times V_K \to \Omega \times \Omega,$ given by
\begin{equation*}
    \mathcal{T}(t,\theta,y)=(\tilde{\Psi}(t,\theta,y),y)=(y+t\tilde{\rho}(y,\theta)\theta,y),
\end{equation*}
is also real analytic. By \hyperref[regular part is real analytic]{Lemma \ref{regular part is real analytic}}, we know that $H_\Omega$ is real analytic in $\Omega \times \Omega,$ and by \cite[Proposition 2.2.8]{Krantz}, the composition $\mathcal{H}: W \times V_K \to \mathds{R}$ given by
\begin{equation*}
    \mathcal{H}(t,\theta,y)=H_\Omega(y+t\tilde{\rho}(y,\theta)\theta,y)
\end{equation*}
is also real analytic. Thus, by \hyperref[factorial uniformity in product of compacts]{Lemma \ref{factorial uniformity in product of compacts}}, there exist constants $A_K, C_K>0$ such that
\begin{equation}\label{analytic interior 4}
  \sup_{y \in K}|\partial_y^{\gamma}\left[H_\Omega(y+t\rho(y,\theta)\theta,y)\right]|= \sup_{y \in K}|\partial_{y}^{\gamma}\mathcal{H}(t,\theta,y)|\leq C_KA_K^{|\gamma|}\gamma!\quad \forall\, \gamma \in \mathds{N}^{2m}, 
\end{equation}
uniformly in $(t,\theta) \in [0,1]\times \mathds{S}^{2m-1}.$ Next, by \eqref{analytic interior 4} and \hyperref[stability under exp and product]{Lemma \ref{stability under exp and product}}, we can find constants $A_K,C_K>0$ such that
\begin{equation}\label{analytic interior 5}
    \sup_{y \in K}\left|\partial_{y}^{\gamma}\left[e^{-\alpha H_\Omega(y+t\rho(y,\theta)\theta,y)}\right]\right|\leq C_K A_{K}^{|\gamma|}\gamma!\quad \forall\, \gamma \in \mathds{N}^{2m}
\end{equation}
uniformly in $(t,\theta)\in [0,1]\times \mathds{S}^{2m-1}.$ Since \eqref{analytic interior 3} does not depend on the variable $t$, we also have this estimate holding uniformly in $[0,1]\times \mathds{S}^{2m-1}.$ Thus, using \eqref{analytic interior 3}, \eqref{analytic interior 5}, and \hyperref[stability under exp and product]{Lemma \ref{stability under exp and product}}, we conclude that there exist constants $A_K,C_K>0$ such that
\begin{equation}\label{analytic interior 6}
    \sup_{y \in K}|\partial_{y}^{\gamma}A(t,\theta,y)|\leq C_KA_K^{|\gamma|}\gamma!\quad \forall\,\gamma \in \mathds{N}^{2m},
\end{equation}
uniformly in $(t,\theta) \in [0,1]\times \mathds{S}^{2m-1}.$

Finally, define the space $Y\coloneq (0,1) \times \mathds{S}^{2m-1}$ with the measure $\mathrm{d}\mu(t,\theta) \coloneq t^{2m-1-\alpha c_m}\,\mathrm{d}t\,\mathrm{d}\theta.$ By \eqref{analytic interior 2}, we have
\[
I_{\mathrm{loc}}(y)
=
\int_Y A(t,\theta,y)\,\mathrm d\mu(t,\theta).
\]
The derivative estimate \eqref{analytic interior 6}
gives the bound required in
\eqref{factorial estimate for integrability}
with $w_K\equiv1$.

It remains to check that $w_K\in L^1(Y,\mu)$.
Since $c_m\Lambda_m=2m$ and $\alpha<\Lambda_m$,
we have $2m-\alpha c_m>0$, and therefore
\[
\int_Y |w_K|\,\mathrm d\mu
=
|\mathds S^{2m-1}|
\int_0^1 t^{2m-1-\alpha c_m}\,\mathrm dt
=
\frac{|\mathds S^{2m-1}|}{2m-\alpha c_m}
<
+\infty.
\] Thus, by \hyperref[analyticity integrability]{Lemma \ref{analyticity integrability}}, we conclude that $I_{\mathrm{loc}}$ is real analytic in $B(y_0,R).$

\textbf{Analysis of the exterior integral.}
Set $X:=\Omega\setminus B(y_0,2R)$.
Let $K\subset\subset B(y_0,R)$ be an arbitrary
compact set and choose an open set $V$ such that $K\subset\subset V\subset\subset B(y_0,R).$ Then $\eta:=\operatorname{dist}(V,X)>0$.
For $x\in X$ and $y\in V$, we have $|x-y|\geq\eta$.
Hence, \eqref{review global Green estimate} gives
\[
\|G_\Omega(x,\cdot)\|_{L^\infty(V)}
\leq C\log\left(1+\frac{D_\Omega}{\eta}\right)
\qquad\text{for every }x\in X.
\]

For each fixed $x\in X$, the function
$y\mapsto G_\Omega(x,y)$ is smooth and polyharmonic
in $V$, since $x\notin V$.
Applying
\hyperref[polyharmonic analytic]
{Lemma~\ref{polyharmonic analytic}}
on arbitrary compact subsets of $V$, we obtain
locally uniform factorial estimates for the family
$\{G_\Omega(x,\cdot)\}_{x\in X}$, with constants
independent of $x$.
By
\hyperref[stability under exp and product]
{Lemma~\ref{stability under exp and product}},
applied with parameter $-\alpha$, the family
$\{e^{\alpha G_\Omega(x,\cdot)}\}_{x\in X}$
satisfies the same type of estimates. The decomposition \eqref{review Green decomposition}
gives
\[
|x-y|^{-\alpha c_m}e^{-\alpha H_\Omega(x,y)}
=
D_\Omega^{-\alpha c_m}e^{\alpha G_\Omega(x,y)}.
\]
Since $D_\Omega^{-\alpha c_m}$ is constant,
there exist $C_K,A_K>0$ such that
\begin{equation}
\label{analytic exterior integral analysis 5}
\sup_{y\in K}
\left|
\partial_y^\gamma
\left[
|x-y|^{-\alpha c_m}e^{-\alpha H_\Omega(x,y)}
\right]
\right|
\leq C_K A_K^{|\gamma|}\gamma!
\end{equation}
for every $x\in X$ and every
$\gamma\in\mathds N^{2m}$.

Since $|X|<+\infty$, the function $w_K\equiv1$
belongs to $L^1(X)$.
As $K\subset\subset B(y_0,R)$ was arbitrary,
\eqref{analytic exterior integral analysis 5}
verifies the derivative bound required by
\hyperref[analyticity integrability]
{Lemma~\ref{analyticity integrability}}
for the integral defining $I_{\mathrm{ext}}$.
Hence $I_{\mathrm{ext}}$ is real analytic in $B(y_0,R)$.
\end{proof}

With
\hyperref[Jalpha is analytic]
{Theorem~\ref{Jalpha is analytic}},
we can apply
\hyperref[Lojasiewicz]{\L{}ojasiewicz inequality}
to $S_\Omega(\alpha)-J_{\Omega,\alpha}$.
The next subsection uses this inequality to estimate
$\mathcal A_{\Omega,\alpha}$ through
\hyperref[analytic deficit]
{Lemma~\ref{analytic deficit}}.
This estimate is then combined with the bound for
the Jensen deficit $\mathcal B_{\Omega,\alpha}$ in
\hyperref[Jensendeficit]
{Lemma~\ref{Jensendeficit}}
to prove the fixed-parameter stability result.

\subsection{Proof of the stability theorem}
We now prove
\hyperref[stability fixed alpha]
{Theorem~\ref{stability fixed alpha}}
using the decomposition \eqref{BM deficit decomposition}.
The proof combines estimates for
$\mathcal A_{\Omega,\alpha}$ and
$\mathcal B_{\Omega,\alpha}$.
We first record an elementary inequality for probability
measures that will also be used in
\hyperref[near critical section]
{Section~\ref{near critical section}}.

\begin{lemma}\label{wasserstein elementary}
Let $K\subseteq\Omega$ be nonempty and compact, and let
$p\geq1$. Then, for every $\mu\in\mathcal{P}(\Omega)$,
\[
\begin{aligned}
\inf_{a\in K}
\int_{\Omega}|y-a|^p\,\mathrm{d}\mu(y)
\leq
2^{p-1}
\bigg[
\int_{\Omega\times\Omega}
|y-z|^p\,\mathrm{d}(\mu\times\mu)(y,z)
+
\int_{\Omega}
\operatorname{dist}(z,K)^p\,\mathrm{d}\mu(z)
\bigg].
\end{aligned}
\]
\end{lemma}
\begin{proof}
Fix $z\in\Omega$. Since $K$ is nonempty and compact, there exists $a_z\in K$ such that $|z-a_z|=\operatorname{dist}(z,K).$ For every $y\in\Omega$, the triangle inequality gives
\[
|y-a_z|\leq |y-z|+|z-a_z|=|y-z|+\operatorname{dist}(z,K).
\]
Since $p\geq1$, using the elementary inequality $(s+t)^p\leq 2^{p-1}(s^p+t^p)$ for every $s,t \geq0,$ we obtain $|y-a_z|^p\leq 2^{p-1}\left(|y-z|^p+\operatorname{dist}(z,K)^p\right).$ Integrating in $y$ with respect to $\mu$ and using
$\mu(\Omega)=1$, we obtain
\begin{align*}
\inf_{a\in K}\int_\Omega |y-a|^p\,\mathrm{d}\mu(y)
\leq \int_\Omega |y-a_z|^p\,\mathrm{d}\mu(y)
\leq 2^{p-1}\left[\int_\Omega |y-z|^p\,\mathrm{d}\mu(y)
+\operatorname{dist}(z,K)^p\right].
\end{align*}
The preceding inequality holds for every $z\in\Omega$.
Since its left-hand side is independent of $z$ and
$\mu(\Omega)=1$, integrating in $z$ with respect to
$\mu$ and applying Tonelli's theorem gives
\begin{align*}
\inf_{a\in K}\int_\Omega |y-a|^p\,\mathrm{d}\mu(y)
&\leq 2^{p-1}\int_\Omega
\left[\int_\Omega |y-z|^p\,\mathrm{d}\mu(y)
+\operatorname{dist}(z,K)^p\right]\mathrm{d}\mu(z)\\
&=2^{p-1}\left[
\int_{\Omega\times\Omega}|y-z|^p\,\mathrm{d}(\mu\times\mu)(y,z)
+\int_\Omega\operatorname{dist}(z,K)^p\,\mathrm{d}\mu(z)
\right].
\end{align*}
This concludes the proof.
\end{proof}

We now turn to the study of  the Jensen deficit $\mathcal{B}_{\Omega,\alpha}$, which vanishes
for every Dirac measure, including those centered
outside $K_{\Omega,\alpha}$.
To control the distance to the extremal family
$\{\delta_a:a\in K_{\Omega,\alpha}\}$,
the following lemma combines this deficit with
an integral involving
$\operatorname{dist}(y,K_{\Omega,\alpha})^p$.

\begin{lemma}\label{Jensendeficit}
Assume that $G_\Omega(x,y)\geq0$ for every
$x,y\in\Omega$ with $x\neq y$.
Then, for every $\alpha\in(0,\Lambda_m)$ and $p\geq2$,
there exist constants $c_{\alpha,\Omega,p},C_{\alpha,\Omega,p}>0$
such that, for every $\mu\in\mathcal P(\Omega)$,
\[
\mathcal B_{\Omega,\alpha}(\mu)
+
C_{\alpha,\Omega,p}
\int_\Omega \operatorname{dist}(y,K_{\Omega,\alpha})^p\,\mathrm{d}\mu(y)
\geq
c_{\alpha,\Omega,p}
\inf_{a\in K_{\Omega,\alpha}}
\int_\Omega |y-a|^p\,\mathrm{d}\mu(y).
\]
\end{lemma}
\begin{proof} We first claim that, for every $s,t\geq 0,$ we have
\begin{equation}\label{Jensen deficit 1}
    e^{\alpha s}\geq e^{\alpha t}+\alpha e^{\alpha t}(s-t)+\frac{\alpha^2}{2}(s-t)^{2}.
\end{equation}
Indeed, let $h(r):=e^{\alpha r}$.
Taylor's formula with integral remainder gives
\[
h(s)-h(t)-h'(t)(s-t)
=
(s-t)^2
\int_0^1
(1-\tau)h''\bigl(t+\tau(s-t)\bigr)\,\mathrm{d}\tau.
\]
Since $s,t\geq0$, the argument $t+\tau(s-t)$ is
nonnegative for every $\tau\in[0,1]$.
Thus, \eqref{Jensen deficit 1} follows from $h'(r)=\alpha e^{\alpha r}$ and $h''(r)=\alpha^2e^{\alpha r}\geq\alpha^2$ for every $r \geq 0.$

Before applying \eqref{Jensen deficit 1}, we establish
the integrability needed below. By Tonelli's theorem,
\[
\begin{aligned}
\int_\Omega
\left(
\int_\Omega e^{\alpha G_\Omega(x,y)}\,\mathrm{d}\mu(y)
\right)\mathrm{d}x
=
\int_\Omega J_{\Omega,\alpha}(y)\,\mathrm{d}\mu(y)
\leq S_\Omega(\alpha)<+\infty.
\end{aligned}
\]
Since $G_\Omega\geq0$ and
$t^2\leq 2\alpha^{-2}e^{\alpha t}$ for $t\geq0$,
another application of Tonelli's theorem gives
\[
\begin{aligned}
\int_\Omega
\left(
\int_\Omega G_\Omega(x,y)^2\,\mathrm{d}\mu(y)
\right)\mathrm{d}x
=
\int_\Omega
\left(
\int_\Omega G_\Omega(x,y)^2\,\mathrm{d}x
\right)\mathrm{d}\mu(y)
\leq
\sup_{y\in\Omega}
\int_\Omega G_\Omega(x,y)^2\,\mathrm{d}x
\leq
\frac{2}{\alpha^2}S_\Omega(\alpha).
\end{aligned}
\]
Consequently, both inner integrals are finite for
almost every $x\in\Omega$.
For such $x$, define
\[
G_\mu(x):=
\int_\Omega G_\Omega(x,y)\,\mathrm{d}\mu(y).
\]
By Cauchy--Schwarz and $\mu(\Omega)=1$, we have $0\leq G_\mu(x)
\leq
\left(
\int_\Omega G_\Omega(x,y)^2\,\mathrm{d}\mu(y)
\right)^{1/2}
<+\infty.$ For such $x$, applying \eqref{Jensen deficit 1}
with $s=G_\Omega(x,y)$ and $t=G_\mu(x)$ gives,
for $\mu$-almost every $y\in\Omega$,
\begin{align*}
    e^{\alpha G_{\Omega}(x,y)}-e^{\alpha G_{\mu}(x)}\geq \alpha e^{\alpha G_{\mu}(x)}(G_{\Omega}(x,y)-G_{\mu}(x))+\frac{\alpha^2}{2}(G_{\Omega}(x,y)-G_{\mu}(x))^{2}.
\end{align*}
Integrating with respect to $\mu$ and using $\int_\Omega
\bigl(G_\Omega(x,y)-G_\mu(x)\bigr)\,\mathrm{d}\mu(y)=0,$ we obtain
\begin{equation}\label{Jensen deficit 2}
    \int_{\Omega} e^{\alpha G_{\Omega}(x,y)}\,\mathrm{d}\mu(y)-e^{\alpha G_{\mu}(x)}\geq\frac{\alpha^{2}}{2}\int_{\Omega}(G_{\Omega}(x,y)-G_{\mu}(x))^{2}\,\mathrm{d}\mu(y).
\end{equation}
Since $G_\Omega(x,\cdot)\in L^2(\mu)$ for such $x$,
expanding the square gives
\begin{align*}
    \int_{\Omega} (G_{\Omega}(x,y)-G_{\mu}(x))^{2}\,\mathrm{d}\mu(y)&=\int_{\Omega} G_{\Omega}(x,y)^{2}\,\mathrm{d}\mu(y)-2G_{\mu}(x)^{2}+G_{\mu}(x)^{2}\\
    &=\int_{\Omega} G_{\Omega}(x,y)^{2}\,\mathrm{d}\mu(y)-\int_{\Omega \times \Omega} G_{\Omega}(x,y)G_{\Omega}(x,z)\,\mathrm{d}(\mu \times \mu)(y,z)\\
    &=\frac{1}{2}\int_{\Omega \times \Omega} (G_{\Omega}(x,y)-G_{\Omega}(x,z))^{2}\,\mathrm{d}(\mu \times \mu) (y,z).
\end{align*}
Integrating \eqref{Jensen deficit 2} with respect to $x$
and applying Tonelli's theorem, we obtain
\begin{align*}
    \mathcal B_{\Omega,\alpha}(\mu)&\geq \frac{\alpha^2}{4}\int_{\Omega} \int_{\Omega \times \Omega} (G_{\Omega}(x,y)-G_{\Omega}(x,z))^{2}\,\mathrm{d}(\mu\times\mu)(y,z)\,\mathrm{d}x\\
    &=\frac{\alpha^{2}}{4}\int_{\Omega\times \Omega} \int_{\Omega} (G_{\Omega}(x,y)-G_{\Omega}(x,z))^{2}\,\mathrm{d}x\,\mathrm{d}(\mu \times \mu)(y,z)\\
    &= \frac{\alpha^{2}}{4}\int_{\Omega \times \Omega} W(y,z)\,\mathrm{d}(\mu \times \mu)(y,z),
\end{align*}
where $W(y,z)\coloneq \int_{\Omega} (G_{\Omega}(x,y)-G_{\Omega}(x,z))^{2}\,\mathrm{d}x.$

Since $K_{\Omega,\alpha}\subset\subset \Omega$ by
\hyperref[review profile properties]{Proposition~\ref{review profile properties}},
we can fix $r>0$ such that $\Omega_{r}\coloneq \{y \in \Omega:\operatorname{dist}(y,K_{\Omega,\alpha})<r\}\subset\subset \Omega$ and choose a function $\eta \in C_0^{\infty}(\Omega)$ that satisfies $\eta \equiv 1$ in $\Omega_{r}.$ For each $j=1,\dots,2m,$ define the functions $\varphi_j:\Omega \to \mathds{R}$ given by $\varphi_j(x)\coloneq \eta(x)x_j.$ Observe that each $\varphi_j \in C_{\mathrm{cl}}^{2m}(\overline{\Omega}).$ Thus, by \eqref{review Green identity}, we have for every $y,z \in \Omega_{r}$,
\begin{equation*}
    y_j-z_j=\int_{\Omega} (G_{\Omega}(x,y)-G_{\Omega}(x,z))(-\Delta)^{m}\varphi_j(x)\,\mathrm{d}x\quad \forall\, j=1,\dots,2m.
\end{equation*}
By Cauchy--Schwarz,
\[
|y_j-z_j|^2
\leq
W(y,z)
\lVert(-\Delta)^m\varphi_j\rVert_{L^2(\Omega)}^2
\qquad
\text{for }j=1,\ldots,2m.
\]
Summing over $j=1,\ldots,2m$, we obtain
\begin{equation}\label{Jensen deficit 3}
|y-z|^2
\leq M_{\alpha,\Omega}W(y,z)
\qquad
\text{for every }y,z\in\Omega_r,
\end{equation}
where $M_{\alpha,\Omega}:=
\sum_{j=1}^{2m}
\lVert(-\Delta)^m\varphi_j\rVert_{L^2(\Omega)}^2.$ For $y,z\in\Omega_r$, the bound
$|y-z|\leq D_{\Omega}$ and
\eqref{Jensen deficit 3} imply $|y-z|^p
\leq
D_{\Omega}^{p-2}
M_{\alpha,\Omega}W(y,z).$ Now, observe that if $y \not \in \Omega_{r}$ or $z \not \in \Omega_{r},$ then $\operatorname{dist}(y,K_{\Omega,\alpha})^{p}+\operatorname{dist}(z,K_{\Omega,\alpha})^{p}\geq r^{p}.$ In this way, if $y \not \in \Omega_{r}$ or $z \not \in \Omega_{r}$, we obtain $|y-z|^p\leq D_{\Omega}^{p}\leq \frac{D_{\Omega}^p}{r^{p}}(\operatorname{dist}(y,K_{\Omega,\alpha})^{p}+\operatorname{dist}(z,K_{\Omega,\alpha})^{p}).$ Combining these estimates, we obtain a constant
$C_{0,p}>0$, depending only on
$K_{\Omega,\alpha}$, $\Omega$, and $p$, such that
\begin{equation*}
    |y-z|^p\leq C_{0,p}[W(y,z)+\operatorname{dist}(y,K_{\Omega,\alpha})^{p}+\operatorname{dist}(z,K_{\Omega,\alpha})^{p}] \quad \forall\, y,z \in \Omega.
\end{equation*}
Integrating this inequality against $\mu\times\mu$
and using $\mu(\Omega)=1$, we obtain
\begin{equation}\label{Jensen deficit 4}
    \int_{\Omega \times \Omega} |y-z|^{p}\,\mathrm{d}(\mu \times \mu)(y,z)\leq C_{0,p}\left\{\int_{\Omega \times \Omega} W(y,z)\,\mathrm{d}(\mu\times \mu)(y,z)+2\int_{\Omega}\operatorname{dist}(y,K_{\Omega,\alpha})^{p}\,\mathrm{d}\mu(y)\right\}.
\end{equation}
Finally,
\hyperref[wasserstein elementary]
{Lemma~\ref{wasserstein elementary}},
applied with $K=K_{\Omega,\alpha}$, gives
\[
\begin{aligned}
\inf_{a\in K_{\Omega,\alpha}}
\int_\Omega |y-a|^p\,\mathrm d\mu(y)
\leq 2^{p-1}\bigg[
\int_{\Omega\times\Omega}|y-z|^p
\,\mathrm d(\mu\times\mu)(y,z)
+\int_\Omega
\operatorname{dist}(z,K_{\Omega,\alpha})^p
\,\mathrm d\mu(z)
\bigg].
\end{aligned}
\]
Combining this estimate with
\eqref{Jensen deficit 4} yields
\begin{align*}
    \inf_{a \in K_{\Omega,\alpha}} \int_{\Omega} |y-a|^{p}\,\mathrm{d}\mu(y)
    &\leq 2^{p-1}C_{0,p}\int_{\Omega \times \Omega} W(y,z)\,\mathrm{d}(\mu\times \mu)(y,z)\\
    &\quad+(2^{p}C_{0,p}+2^{p-1})\int_{\Omega} \operatorname{dist}(z,K_{\Omega,\alpha})^{p}\,\mathrm{d}\mu(z)\\
    &\leq \frac{2^{p+1} C_{0,p}}{\alpha^{2}}\mathcal B_{\Omega,\alpha}(\mu)
     +2^{p-1}(2C_{0,p}+1)\int_{\Omega} \operatorname{dist}(z,K_{\Omega,\alpha})^{p}\,\mathrm{d}\mu(z).
\end{align*}
The result follows by choosing $C_{\alpha,\Omega,p}=\frac{(2C_{0,p}+1)\alpha^2}{4 C_{0,p}}$ and $c_{\alpha,\Omega,p}=\frac{\alpha^{2}}{2^{p+1}C_{0,p}}$.
\end{proof}

\begin{remark}
\label{rem:jensen-without-sign}
The conclusion of \hyperref[Jensendeficit]{Lemma \ref{Jensendeficit}} remains valid
without any sign assumption on $G_\Omega$, provided the
absolute values are retained in the definitions of
$J_{\Omega,\alpha}$ and $\mathcal B_{\Omega,\alpha}$.
Indeed, the function
\[
\psi_\alpha(t)
:=
e^{\alpha|t|}-\frac{\alpha^2}{2}t^2
=
1+\alpha|t|
+\sum_{k=3}^{\infty}\frac{\alpha^k|t|^k}{k!}
\]
is convex on $\mathds{R}$, since each partial sum is convex.
Applying Jensen's inequality to $\psi_\alpha$ gives
the same variance bound for $\mathcal B_{\Omega,\alpha}$
used in that proof. The required integrability follows
from $t^2\leq 2\alpha^{-2}e^{\alpha|t|}$ and
$\int_\Omega J_{\Omega,\alpha}\,\mathrm d\mu
\leq S_\Omega(\alpha)$.
The remaining steps do not use the sign of $G_\Omega$.

We retain the assumption $G_\Omega\geq0$ in the
fixed-exponent stability argument because our proof of
the real analyticity of $J_{\Omega,\alpha}$ in
\hyperref[Jalpha is analytic]{Theorem \ref{Jalpha is analytic}} uses this assumption.
This analyticity permits the application of
\hyperref[Lojasiewicz]{Theorem \ref{Lojasiewicz}} to
$S_\Omega(\alpha)-J_{\Omega,\alpha}$ in
\hyperref[analytic deficit]{Lemma \ref{analytic deficit}}, yielding the lower bound
needed to control $\mathcal A_{\Omega,\alpha}$.
\end{remark}

The integral in
\hyperref[Jensendeficit]{Lemma~\ref{Jensendeficit}}
will be controlled through $\mathcal A_{\Omega,\alpha}$.
For this, we need a lower bound for
$S_\Omega(\alpha)-J_{\Omega,\alpha}(y)$
in terms of $\operatorname{dist}(y,K_{\Omega,\alpha})$.

By
\hyperref[Jalpha is analytic]
{Theorem~\ref{Jalpha is analytic}},
the function $S_\Omega(\alpha)-J_{\Omega,\alpha}$
is real analytic, and its zero set is precisely
$K_{\Omega,\alpha}$.
We can therefore apply
\hyperref[Lojasiewicz]{Theorem~\ref{Lojasiewicz}}.
Together with the boundary behavior
\eqref{review profile boundary limit},
this gives the following estimate throughout $\Omega$.

\begin{lemma}\label{analytic deficit}
There exist constants $c_{\alpha,\Omega},
q_{\alpha,\Omega}>0$
such that
\[
S_\Omega(\alpha)-J_{\Omega,\alpha}(y)
\geq
c_{\alpha,\Omega}\operatorname{dist}(y,K_{\Omega,\alpha})^{q_{\alpha,\Omega}}
\quad
\forall\,y\in\Omega.
\]
\end{lemma}
\begin{proof} Define
$V_\alpha(y):=S_\Omega(\alpha)-J_{\Omega,\alpha}(y)$.
Then $V_\alpha\geq0$ and
$Z(V_\alpha)=K_{\Omega,\alpha}$.
By
\hyperref[review profile properties]
{Proposition~\ref{review profile properties}},
the set $K_{\Omega,\alpha}$ is nonempty and compact
in $\Omega$. Choose $0<r<\operatorname{dist}(K_{\Omega,\alpha}, \partial \Omega)$ and consider the set $L_{r}\coloneq \{y \in \Omega: \operatorname{dist}(y,K_{\Omega,\alpha})\leq r\}.$ The choice of $r$ ensures that $L_r
=
\left\{
y\in\mathds{R}^{2m}:
\operatorname{dist}(y,K_{\Omega,\alpha})\leq r
\right\}
\subset\Omega.$ Thus, $L_r$ is closed and bounded in $\mathds{R}^{2m}$,
and hence $L_r\subset\subset\Omega$. By
\hyperref[Jalpha is analytic]
{Theorem~\ref{Jalpha is analytic}},
the function $V_\alpha$ is real analytic in $\Omega$.
Applying
\hyperref[Lojasiewicz]{Theorem~\ref{Lojasiewicz}}
on the compact set $L_r$, and using $V_\alpha\geq0$,
we obtain constants $c_1,q>0$ such that
\begin{equation}\label{analytic deficit 1}
    V_{\alpha}(y) \geq c_1\operatorname{dist}(y,K_{\Omega,\alpha})^{q} \quad \forall\, y \in L_{r}.
\end{equation}

We claim that there exists $m_r>0$ such that
$V_\alpha(y)\geq m_r$ for every
$y\in\Omega\setminus L_r$.
Otherwise, since $V_\alpha\geq0$, we could find
a sequence $(y_j)\subset\Omega\setminus L_r$ satisfying $0\leq V_\alpha(y_j)<1/j.$ Since $\Omega$ is bounded, the Bolzano--Weierstrass
theorem gives a convergent subsequence.
After passing to this subsequence, we may assume that
$y_j\to y_0\in\overline{\Omega}$.
There are two cases.

If $y_0\in\Omega$, the continuity of $V_\alpha$ gives
$V_\alpha(y_0)=0$, and hence $y_0\in K_{\Omega,\alpha}$.
However, the continuity of the distance function gives $0
=
\operatorname{dist}(y_0,K_{\Omega,\alpha})
=
\lim_{j\to\infty}
\operatorname{dist}(y_j,K_{\Omega,\alpha})
\geq r>0,$ a contradiction.

If $y_0\in\partial\Omega$, then
$\operatorname{dist}(y_j,\partial\Omega)
\leq|y_j-y_0|\to0$.
By \eqref{review profile boundary limit},
$J_{\Omega,\alpha}(y_j)\to|\Omega|$.
Therefore, $V_\alpha(y_j)
\rightarrow
S_\Omega(\alpha)-|\Omega|>0,$ where the strict positivity follows from
\hyperref[review profile properties]
{Proposition~\ref{review profile properties}}.
This contradicts $V_\alpha(y_j)\to0$
and proves the claim.

Finally, since $K_{\Omega,\alpha}\neq\varnothing$, $\operatorname{dist}(y,K_{\Omega,\alpha})^q
\leq
D_{\Omega}^q$ for every $y \in \Omega.$ Consequently,
\begin{equation}\label{analytic deficit 2}
V_\alpha(y)
\geq m_r
\geq
\frac{m_r}{D_{\Omega}^q}
\operatorname{dist}(y,K_{\Omega,\alpha})^q
\qquad
\text{for every }y\in\Omega\setminus L_r.
\end{equation}
The result follows from
\eqref{analytic deficit 1} and
\eqref{analytic deficit 2} by taking $c_{\alpha,\Omega}
:=
\min\left\{
c_1,\frac{m_r}{D_{\Omega}^q}
\right\}$ and $q_{\alpha,\Omega}:=q.$
\end{proof}

The proof below combines
\hyperref[Jensendeficit]{Lemma~\ref{Jensendeficit}}
and
\hyperref[analytic deficit]{Lemma~\ref{analytic deficit}}
to establish the fixed-parameter stability estimate.
We first verify that $q_{\alpha,\Omega}\geq2$.
We then integrate the inequality in
\hyperref[analytic deficit]{Lemma~\ref{analytic deficit}}
to bound
$\int_\Omega
\operatorname{dist}(y,K_{\Omega,\alpha})^{q_{\alpha,\Omega}}
\,\mathrm{d}\mu(y)$
in terms of $\mathcal A_{\Omega,\alpha}(\mu)$.
Finally, we apply
\hyperref[Jensendeficit]{Lemma~\ref{Jensendeficit}}
with $p=q_{\alpha,\Omega}$ and use
\eqref{BM deficit decomposition}
to obtain the claimed estimate.

\begin{proof}[Proof of Theorem~\ref{stability fixed alpha}]Let $\mu\in\mathcal P(\Omega)$.
Since $G_\Omega\geq0$, we have
$(G_\Omega\star\mu)(x)\geq0$ for almost every $x\in\Omega$.
Recalling \eqref{BM deficit decomposition}, we can write
\begin{equation}\label{stability 1}
    S_\Omega(\alpha)-\int_{\Omega} e^{\alpha (G_{\Omega}\star \mu)(x)}\,\mathrm{d}x= \mathcal D_{\Omega,\alpha}(\mu)= \int_{\Omega} (S_\Omega(\alpha)-J_{\Omega,\alpha}(y))\,\mathrm{d}\mu(y)+\mathcal B_{\Omega,\alpha}(\mu).
\end{equation}
By
\hyperref[analytic deficit]{Lemma~\ref{analytic deficit}},
there exist constants $c_{\alpha,\Omega},q_{\alpha,\Omega}>0$
such that
\begin{equation}\label{stability 2}
    S_\Omega(\alpha)-J_{\Omega,\alpha}(y)\geq c_{\alpha,\Omega} \operatorname{dist}(y,K_{\Omega,\alpha})^{q_{\alpha,\Omega}}\quad \forall\, y \in \Omega.
\end{equation}

We claim that $q_{\alpha,\Omega}\geq2$.
Define
$V_\alpha(y):=S_\Omega(\alpha)-J_{\Omega,\alpha}(y)$.
Since $V_\alpha\geq0$ and $V_\alpha=0$ on
$K_{\Omega,\alpha}$, every $a\in K_{\Omega,\alpha}$
is a minimum point of $V_\alpha$ in the open set $\Omega$.
Hence, $\nabla V_\alpha(a)=0$ for every $a \in K_{\Omega, \alpha}$. Choose
$0<r<\operatorname{dist}(K_{\Omega,\alpha},\partial\Omega)$
and set $L_r:=
\left\{
y\in\Omega:
\operatorname{dist}(y,K_{\Omega,\alpha})\leq r
\right\}.$ As shown in the proof of
\hyperref[analytic deficit]{Lemma~\ref{analytic deficit}},
we have $L_r\subset\subset\Omega$.
By
\hyperref[Jalpha is analytic]
{Theorem~\ref{Jalpha is analytic}},
the function $V_\alpha$ belongs to $C^2(\Omega)$.
Consequently, there exists $M>0$ such that
\[
\lVert D^2V_\alpha(z)\rVert\leq M
\qquad
\text{for every }z\in L_r\quad\text{where}\quad\lVert D^2V_\alpha(z)\rVert
:=
\sup_{|h|,|w|\leq1}
|D^2V_\alpha(z)[h,w]|
\]
denotes the norm of the bilinear map $D^2V_\alpha(z)$. Fix $y\in L_r$.
Since $K_{\Omega,\alpha}$ is compact, there exists
$a_y\in K_{\Omega,\alpha}$ such that
$
|y-a_y|=\operatorname{dist}(y,K_{\Omega,\alpha}).
$
Set $h_y:=y-a_y$.
By the choice of $r$,
$\overline{B(a_y,r)}\subset\Omega$.
Thus, $a_y+th_y\in\Omega$ for every $t\in[0,1]$.
Moreover,
\[
\operatorname{dist}(a_y+th_y,K_{\Omega,\alpha})
\leq t|h_y|
\leq r
\qquad
\text{for every }t\in[0,1].
\]
Hence, the segment joining $a_y$ to $y$ is contained
in $L_r$. Define $\varphi_y(t)\coloneq V_{\alpha}(a_y+th_y)$ for $t \in [0,1].$ Applying Taylor's formula with Lagrange remainder centered at $0$ and evaluated at $1,$ we have, for some $\theta_y \in (0,1),$
\begin{equation}\label{stability 3}
    \varphi_y(1)=\varphi_y(0)+\varphi_y'(0)+\frac{1}{2}\varphi_y''(\theta_y).
\end{equation}
Since $\varphi_y(0)=V_\alpha(a_y)=0$,
$\varphi_y'(0)=\langle\nabla V_\alpha(a_y),h_y\rangle=0$,
and $\varphi_y''(\theta_y)
=D^2V_\alpha(a_y+\theta_yh_y)[h_y,h_y]$,
equation \eqref{stability 3} yields
\begin{equation*}
    V_{\alpha}(y)=\frac{1}{2}D^{2}V_{\alpha}(a_y+\theta_yh_y)[h_y,h_y]
    \leq \frac12\lVert D^{2}V_\alpha(a_y+\theta_y h_y)\rVert|h_y|^{2}
    \leq \frac{M}{2}\operatorname{dist}(y,K_{\Omega,\alpha})^{2}.
\end{equation*}
Since $M>0$ is independent of the chosen point $y \in L_r$, we have
\begin{equation}\label{stability 4}
    V_{\alpha}(y)\leq \frac{M}{2}\operatorname{dist}(y,K_{\Omega,\alpha})^{2}\quad \forall\, y \in L_r.
\end{equation}
Combining \eqref{stability 2} and \eqref{stability 4} we arrive at
\begin{equation}\label{stability 5}
    c_{\alpha,\Omega}\operatorname{dist}(y,K_{\Omega,\alpha})^{q_{\alpha,\Omega}}\leq \frac{M}{2}\operatorname{dist}(y,K_{\Omega,\alpha})^{2}\quad \forall\, y \in L_r.
\end{equation}
Since $K_{\Omega,\alpha}$ is a nonempty compact proper
subset of $\mathds{R}^{2m}$, its boundary is nonempty.
Choose
$a\in\partial K_{\Omega,\alpha}
\subset K_{\Omega,\alpha}\subset\Omega$.
Since $a\in\Omega$, there exists a sequence
$(y_j)\subset\Omega\setminus K_{\Omega,\alpha}$
such that $y_j\to a$.
Consequently,
\[
0<
\operatorname{dist}(y_j,K_{\Omega,\alpha})
\leq|y_j-a|\longrightarrow0.
\]
For all sufficiently large $j$, we have $y_j\in L_r$.
Dividing \eqref{stability 5} by
$\operatorname{dist}(y_j,K_{\Omega,\alpha})^{q_{\alpha,\Omega}}$
gives
\[
c_{\alpha,\Omega}
\leq
\frac M2
\operatorname{dist}(y_j,K_{\Omega,\alpha})^{2-q_{\alpha,\Omega}}.
\]
If $q_{\alpha,\Omega}<2$, the right-hand side tends to zero,
giving $c_{\alpha,\Omega}\leq0$.
This contradicts $c_{\alpha,\Omega}>0$.
Therefore, $q_{\alpha,\Omega}\geq2$. In fact, any exponent for which an estimate of the form
\eqref{intro fixed stability estimate} holds must be
at least $2$. Indeed, testing such an estimate with
$\mu=\delta_y$ gives a lower bound for
$V_\alpha(y)=\mathcal D_{\Omega,\alpha}(\delta_y)$
in terms of the same power of
$\operatorname{dist}(y,K_{\Omega,\alpha})$.
Together with \eqref{stability 4}, this yields the
same contradiction if that power is below $2$.

Integrating \eqref{stability 2} with respect to $\mu$
and using \eqref{stability 1}, we obtain
\begin{equation}\label{stability 6}
    S_\Omega(\alpha)-\int_{\Omega} e^{\alpha (G_{\Omega}\star \mu)(x)}\,\mathrm{d}x \geq c_{\alpha,\Omega}\int_{\Omega}\operatorname{dist}(y,K_{\Omega,\alpha})^{q_{\alpha,\Omega}}\,\mathrm{d}\mu(y)+\mathcal B_{\Omega,\alpha}(\mu).
\end{equation}
Set $p:=p_{\alpha,\Omega}:=q_{\alpha,\Omega}$.
Since $p\geq2$,
\hyperref[Jensendeficit]{Lemma~\ref{Jensendeficit}}
provides constants $c_{\alpha,\Omega,p},C_{\alpha,\Omega,p}>0$
such that
\begin{equation}\label{stability 7}
\mathcal B_{\Omega,\alpha}(\mu)
+
C_{\alpha,\Omega,p}
\int_\Omega \operatorname{dist}(y,K_{\Omega,\alpha})^p\,\mathrm{d}\mu(y)
\geq
c_{\alpha,\Omega,p}
\inf_{a\in K_{\Omega,\alpha}}
W_p(\mu,\delta_a)^p.
\end{equation}
Set $v_{\alpha,\Omega}
:=
\min\left\{
1,\frac{c_{\alpha,\Omega}}{C_{\alpha,\Omega,p}}
\right\}.$ Then $0<v_{\alpha,\Omega}\leq1$ and
$v_{\alpha,\Omega}C_{\alpha,\Omega,p}\leq c_{\alpha,\Omega}$.
Since $\mathcal B_{\Omega,\alpha}(\mu)\geq0$, we obtain
\begin{equation*}
    (1-v_{\alpha,\Omega})\mathcal B_{\Omega,\alpha}(\mu)+(c_{\alpha,\Omega}-v_{\alpha,\Omega}C_{\alpha,\Omega,p})\int_{\Omega}\operatorname{dist}(y,K_{\Omega,\alpha})^{p}\,\mathrm{d}\mu(y)\geq0.
\end{equation*}
Combining \eqref{stability 6} and \eqref{stability 7} gives
\begin{align*}
    \mathcal D_{\Omega,\alpha}(\mu)&\geq \mathcal B_{\Omega,\alpha}(\mu)+c_{\alpha,\Omega}\int_{\Omega} \operatorname{dist}(y,K_{\Omega,\alpha})^{p}\,\mathrm{d}\mu(y)\\
    &\geq v_{\alpha,\Omega}\left[\mathcal B_{\Omega,\alpha}(\mu)+C_{\alpha,\Omega,p}\int_{\Omega}\operatorname{dist}(y,K_{\Omega,\alpha})^{p}\,\mathrm{d}\mu(y)\right]\\
    &\geq v_{\alpha,\Omega}c_{\alpha,\Omega,p} \inf_{a \in K_{\Omega,\alpha}} W_{p}(\mu,\delta_{a})^{p}.
\end{align*}
The claimed estimate follows by taking $C_{\alpha,\Omega}
:=
v_{\alpha,\Omega}c_{\alpha,\Omega,p}>0$
and recalling that $W_p(\mu,\delta_a)^p
=
\int_\Omega|y-a|^p\,\mathrm{d}\mu(y).$ Both $p_{\alpha,\Omega}$ and $C_{\alpha,\Omega}$
depend only on $\alpha$ and $\Omega$.
\end{proof}

The assumption $G_\Omega\geq0$ in
\hyperref[stability fixed alpha]
{Theorem~\ref*{stability fixed alpha}}
ensures the real analyticity of $J_{\Omega,\alpha}$,
which allows us to estimate $\mathcal A_{\Omega,\alpha}$
through \L{}ojasiewicz's inequality.
When $G_\Omega$ changes sign, the absolute value in
$e^{\alpha|G_\Omega(x,y)|}$ prevents us from applying
the same analyticity argument directly.
For the stability proof, however, analyticity is
needed only near $K_{\Omega,\alpha}$, as the proof of
\hyperref[analytic deficit]
{Lemma~\ref*{analytic deficit}}
shows.
This allows the global sign assumption to be
weakened as follows.

\begin{remark}
\label{rem:localized-positivity}
Fix $\alpha\in(0,\Lambda_m)$.
The conclusion of
\hyperref[stability fixed alpha]
{Theorem~\ref*{stability fixed alpha}}
remains valid if there exists an open set
$U\subseteq\Omega$ such that $K_{\Omega,\alpha}\subset U$
and
\[
G_\Omega(x,y)\geq0
\qquad
\text{for every }y\in U
\text{ and every }x\in\Omega\setminus\{y\}.
\]

Indeed, the proof of
\hyperref[Jalpha is analytic]
{Theorem~\ref*{Jalpha is analytic}}
applies at every $y_0\in U$, choosing $R>0$ so that
$B(y_0,2R)\subset\subset U$.
Thus $J_{\Omega,\alpha}$ is real analytic in $U$.
Since $K_{\Omega,\alpha}$ is compact, we may choose
$r>0$ such that
\[
L_r:=
\{y\in\mathds R^{2m}:
\operatorname{dist}(y,K_{\Omega,\alpha})\leq r\}
\subset\subset U.
\]
Applying \L{}ojasiewicz's inequality on $L_r$
and using continuity and the boundary limit
\eqref{review profile boundary limit}
outside $L_r$, the proof of
\hyperref[analytic deficit]
{Lemma~\ref*{analytic deficit}}
gives the same global power bound for
$S_\Omega(\alpha)-J_{\Omega,\alpha}$.

To complete the stability argument, we use
\hyperref[rem:jensen-without-sign]
{Remark~\ref*{rem:jensen-without-sign}},
which establishes the estimate for
$\mathcal B_{\Omega,\alpha}$ without a sign assumption.
The same combination of these two estimates therefore
proves the conclusion for every
$\mu\in\mathcal P(\Omega)$, retaining the absolute
values in the definitions of $J_{\Omega,\alpha}$
and $\mathcal F_{\Omega,\alpha}$ on the whole domain.

In particular, if the same open set $U$ contains
$K_{\Omega,\alpha}$ for every
$\alpha\in(\widetilde\alpha,\Lambda_m)$, with
$\widetilde\alpha\in(0,\Lambda_m)$, the conclusion
holds for each exponent in this interval.
The constants and the power of the distance may
still depend on $\alpha$.
\end{remark}

\subsection{Quadratic stability on the unit ball}\label{fixed alpha unit ball}

We now specialize
\hyperref[stability fixed alpha]
{Theorem~\ref{stability fixed alpha}}
to the unit ball $B=B_1\subset\mathds R^{2m}$.
By \eqref{review ball maximum set}, we have
$K_{B,\alpha}=\{0\}$ and $S_B(\alpha)=J_{B,\alpha}(0)$.
Thus, by
\hyperref[extremal characterization]
{Theorem~\ref{extremal characterization}},
the only extremal probability measure is $\delta_0$.

In this case, the exponent can be taken equal to $2$.
The proof below uses the layer-cake identity
\eqref{review ball layer cake}
and the volume formula
\eqref{review ball level measure}
to establish
\[
S_B(\alpha)-J_{B,\alpha}(y)
\geq C_{\alpha,m}|y|^2
\qquad
\text{for every }y\in B,
\]
with $C_{\alpha,m}>0$.
Integrating this inequality with respect to $\mu$
and using $\mathcal B_{B,\alpha}(\mu)\geq0$,
the decomposition \eqref{BM deficit decomposition}
yields the stability estimate.

\begin{proof}[Proof of Theorem~\ref{fixed alpha stability ball}] Fix $\alpha\in(0,\Lambda_m)$ and let $\mu\in\mathcal P(B)$.
By the layer-cake identity \eqref{review ball layer cake},
\begin{equation*}
    J_{B,\alpha}(y)=|B|+\int_{1}^{\infty} |E_{y,t_{\alpha,\tau}}|\,\mathrm{d}\tau,
\end{equation*}
where, by \eqref{review ball level measure},
\[
|E_{y,t}|
=
|B|\left(
\frac{t(1-|y|^2)}{1-t^2|y|^2}
\right)^{2m}.
\]
In particular,
\begin{equation*}
    J_{B,\alpha}(0)=|B|+|B|\int_{1}^{\infty}t_{\alpha,\tau}^{2m}\,\mathrm{d}\tau.
\end{equation*}
Since $\alpha<\Lambda_m$, we have $J_{B,\alpha}(0)<\infty$,
so the integrals above are finite.
Using $S_B(\alpha)=J_{B,\alpha}(0)$ from
\eqref{review ball maximum set}, we obtain
\[
S_B(\alpha)-J_{B,\alpha}(y)
=
|B|\int_1^\infty
t_{\alpha,\tau}^{2m}
\left[
1-
\left(
\frac{1-|y|^2}{1-t_{\alpha,\tau}^2|y|^2}
\right)^{2m}
\right]\,\mathrm{d}\tau.
\]
Since $y\in B$ and $t_{\alpha,\tau}\in(0,1)$
for every $\tau>1$, we have $0<
\frac{1-|y|^2}{1-t_{\alpha,\tau}^2|y|^2}
\leq1.$ Using $q^{2m}\leq q$ for $q\in(0,1]$ and
$0<1-t_{\alpha,\tau}^2|y|^2\leq1$, we obtain
\begin{align*}
S_B(\alpha)-J_{B,\alpha}(y)
\geq
|B|\int_1^\infty
t_{\alpha,\tau}^{2m}
\left[
1-\frac{1-|y|^2}{1-t_{\alpha,\tau}^2|y|^2}
\right]\,\mathrm{d}\tau
&=
|B||y|^2\int_1^\infty
\frac{t_{\alpha,\tau}^{2m}(1-t_{\alpha,\tau}^2)}
{1-t_{\alpha,\tau}^2|y|^2}\,\mathrm{d}\tau\\
&\geq
|B||y|^2\int_1^\infty
t_{\alpha,\tau}^{2m}(1-t_{\alpha,\tau}^2)
\,\mathrm{d}\tau.
\end{align*}
Define
\[
C_{\alpha,m}
:=
|B|\int_1^\infty
t_{\alpha,\tau}^{2m}(1-t_{\alpha,\tau}^2)
\,\mathrm{d}\tau.
\]
The integrand is positive for every $\tau>1$, and
\[
0<C_{\alpha,m}
\leq
|B|\int_1^\infty t_{\alpha,\tau}^{2m}\,\mathrm{d}\tau
=
J_{B,\alpha}(0)-|B|
<+\infty.
\]
Therefore,
\[
S_B(\alpha)-J_{B,\alpha}(y)
\geq C_{\alpha,m}|y|^2
\qquad
\text{for every }y\in B.
\]
Integrating this inequality with respect to $\mu$
and using $\mathcal B_{B,\alpha}(\mu)\geq0$
in \eqref{BM deficit decomposition}, we obtain
\begin{align*}
\mathcal D_{B,\alpha}(\mu)
&= S_B(\alpha)
   -\int_B e^{\alpha(G_B\star\mu)(x)}\,\mathrm{d}x
 = \mathcal A_{B,\alpha}(\mu)+\mathcal B_{B,\alpha}(\mu)\\
&\geq \mathcal A_{B,\alpha}(\mu)
 = \int_B \bigl(S_B(\alpha)-J_{B,\alpha}(y)\bigr)\,\mathrm{d}\mu(y)
 \geq C_{\alpha,m}\int_B |y|^2\,\mathrm{d}\mu(y).
\end{align*}
The above proves the claimed estimate. The exponent $2$ is optimal.
Indeed, an estimate with an exponent $0<p<2$,
applied to $\mu=\delta_y$, would give
\[
S_B(\alpha)-J_{B,\alpha}(y)
\geq c|y|^p
\qquad
\text{for every }y\in B,
\]
for some $c>0$.
Since $K_{B,\alpha}=\{0\}$, the argument in the proof of
\hyperref[stability fixed alpha]
{Theorem~\ref{stability fixed alpha}}
shows that such a bound requires $p\geq2$.
\end{proof}
\section{Near-critical stability without a sign condition}
\label{near critical section}

We now prove
\hyperref[cor:quantitative-near-critical-stability]
{Theorem~\ref{cor:quantitative-near-critical-stability}}
using the decomposition \eqref{BM deficit decomposition},
without any sign assumption on $G_\Omega$.
We first estimate $\mathcal A_{\Omega,\alpha}$ through
the Robin function, and then combine this estimate with
quantitative bounds for $\mathcal B_{\Omega,\alpha}$.
The unit ball case is treated separately in the final subsection.

\subsection{The profile deficit and the Robin function}
\label{eta error analysis}

The following proposition gives a quantitative form of
\eqref{review critical profile asymptotic}, uniform for
$y\in\Omega$.
Its proof uses the local Green-function expansion in
\hyperref[boundaryscaledexpansion]
{Lemma~\ref{boundaryscaledexpansion}} and the global
estimate \eqref{review global Green estimate}.

\begin{proposition}
\label{lem:quantitative-profile-estimate}
There exist $\alpha_0\in(0,\Lambda_m)$ and $C>0$,
depending only on $\Omega$, such that
\begin{equation}\label{eta estimate 6}
 \sup_{y\in\Omega}
 \left|
 (\Lambda_m-\alpha)J_{\Omega,\alpha}(y)
 -
 2^{2m}\pi^{2m}e^{\Lambda_mR_\Omega(y)}
 \right|
 \leq C(\Lambda_m-\alpha)
\end{equation}
for every $\alpha\in(\alpha_0,\Lambda_m)$.
\end{proposition}

\begin{proof}
   Throughout the proof, $C>0$ denotes a constant depending
only on $\Omega$, and independent of both
$\alpha$ and $y$. Its value may change from line to line.
The threshold $\alpha_0$ and the constant $\kappa$
used below are also chosen independently of $\alpha$
and $y$.

Choose $\alpha_0\in(0,\Lambda_m)$ such that
$\Lambda_m-\alpha_0\leq1$. For each
$\alpha\in(\alpha_0,\Lambda_m)$, write $\beta:=\Lambda_m-\alpha$ and observe that $0<\beta\leq1.$ Fix $\kappa\in(0,1/8)$ as provided by
\hyperref[boundaryscaledexpansion]
{Lemma~\ref{boundaryscaledexpansion}}.
Fix $y\in\Omega$ and decompose
\[
 J_{\Omega,\alpha}(y)=I_\alpha(y)+L_\alpha(y),
\]
where
\[
 I_\alpha(y)
 :=
 \int_{B(y,\kappa d(y))}
 e^{\alpha|G_\Omega(x,y)|}\,\mathrm{d}x\quad\text{and}\quad L_\alpha(y)
 :=
 \int_{\Omega\setminus B(y,\kappa d(y))}
 e^{\alpha|G_\Omega(x,y)|}\,\mathrm{d}x.
\]

We first estimate $L_\alpha(y)$. If $x\in\Omega\setminus B(y,\kappa d(y))$, then $|x-y|\geq\kappa d(y)$, and the Green-function estimate \eqref{review global Green estimate} gives
\[
 \begin{aligned}
 |G_\Omega(x,y)|
 \leq
 C\log\left(
 1+\frac{\min\{d(x),d(y)\}}{|x-y|}
 \right)
 \leq
 C\log\left(1+\frac{d(y)}{\kappa d(y)}\right)
 =
 C\log\left(1+\frac{1}{\kappa}\right).
 \end{aligned}
\]
Consequently,
\[
 L_\alpha(y)
 \leq
 |\Omega|
 \exp\left(
 \Lambda_m C\log\left(1+\frac{1}{\kappa}\right)
 \right)
 \leq C,
\]
uniformly in $y\in\Omega$ and $\alpha\in(\alpha_0,\Lambda_m)$. Therefore,
\begin{equation}\label{eta estimate 1}
 \beta L_\alpha(y)\leq C\beta.
\end{equation}
We now estimate $I_\alpha(y)$. By \hyperref[boundaryscaledexpansion]{Lemma \ref{boundaryscaledexpansion}}, $G_\Omega(x,y)>0$ for every $x\in B(y,\kappa d(y))\setminus\{y\}.$ For $x\in B(y,\kappa d(y))\setminus\{y\}$, define
\[
 E(x,y)
 :=
 G_\Omega(x,y)
 -
 c_m\log\frac{1}{|x-y|}
 -
 R_\Omega(y).
\]
The local positivity of $G_\Omega(\cdot,y)$ then gives
\[
 I_\alpha(y)
 =
 e^{\alpha R_\Omega(y)}
 \int_{B(y,\kappa d(y))}
 |x-y|^{-\alpha c_m}e^{\alpha E(x,y)}\,\mathrm{d}x.
\]
The same lemma also gives
\[
 |E(x,y)|
 \leq
 C\frac{|x-y|}{d(y)}
 \quad
 \forall\,x\in B(y,\kappa d(y))\setminus\{y\}.
\]
For such $x$, we have $|E(x,y)|\leq C\kappa$.
Using $\alpha<\Lambda_m$ and the identity $e^s-1=s\int_0^1e^{ts}\,\mathrm{d}t$ with $s=\alpha E(x,y)$, we obtain
\[
 \begin{aligned}
 \left|e^{\alpha E(x,y)}-1\right|
 \leq
 \alpha|E(x,y)|
 \int_0^1e^{t\alpha|E(x,y)|}\,\mathrm{d}t
 \leq
 \Lambda_m e^{\Lambda_mC\kappa}|E(x,y)|
 \leq
 C\frac{|x-y|}{d(y)}.
 \end{aligned}
\]
It follows from the above that
\[
 \begin{aligned}
 \left|
 \beta I_\alpha(y)
 -
 \beta e^{\alpha R_\Omega(y)}
 \int_{B(y,\kappa d(y))}
 |x-y|^{-\alpha c_m}\,\mathrm{d}x
 \right|
 &\leq
 C\frac{\beta e^{\alpha R_\Omega(y)}}{d(y)}
 \int_{B(y,\kappa d(y))}
 |x-y|^{1-\alpha c_m}\,\mathrm{d}x\\
 &=
C\frac{\beta e^{\alpha R_\Omega(y)}}{d(y)}
|\mathds{S}^{2m-1}|
\int_0^{\kappa d(y)}
r^{2m-\alpha c_m}\,\mathrm{d}r.
 \end{aligned}
\]
Since $\Lambda_mc_m=2m$, we have $2m-\alpha c_m
 =
 c_m(\Lambda_m-\alpha)
 =
 c_m\beta.$ Moreover, since $\kappa<1$ and $c_m\beta>0$,
\[
 \frac{1}{d(y)}
 \int_0^{\kappa d(y)}r^{c_m\beta}\,\mathrm{d}r
 =
 \frac{\kappa^{1+c_m\beta}}{1+c_m\beta}
 d(y)^{c_m\beta}
 \leq d(y)^{c_m\beta}.
\]
Absorbing $|\mathds{S}^{2m-1}|$ into $C$, we obtain

 \begin{equation}\label{eta estimate 2}
 \left|
 \beta I_\alpha(y)
 -
 \beta e^{\alpha R_\Omega(y)}
 \int_{B(y,\kappa d(y))}
 |x-y|^{-\alpha c_m}\,\mathrm{d}x
 \right|
 \leq
 C\beta e^{\alpha R_\Omega(y)}d(y)^{c_m\beta}.
\end{equation}

We claim that the last factor is uniformly bounded. Indeed,
\[
 e^{\alpha R_\Omega(y)}d(y)^{c_m\beta}
 =
 e^{\Lambda_mR_\Omega(y)}
 \exp\left(
 \beta[c_m\log d(y)-R_\Omega(y)]
 \right).
\]
Thus, by \hyperref[boundaryscaledexpansion]{Lemma \ref{boundaryscaledexpansion}}, $|R_\Omega(y)-c_m\log d(y)|\leq C.$ Moreover, by \eqref{review Robin boundary estimate},
using $\Lambda_mc_m=2m$ and $d(y)\leq D_\Omega$,
we have
\[
 e^{\Lambda_mR_\Omega(y)}
 \leq C d(y)^{2m}
 \leq C D_\Omega^{2m}
 \leq C.
\]
Combining this bound with
$|R_\Omega(y)-c_m\log d(y)|\leq C$
and $0<\beta\leq1$, we obtain $e^{\alpha R_\Omega(y)}d(y)^{c_m\beta}\leq C,$ uniformly in $y\in\Omega$ and
$\alpha\in(\alpha_0,\Lambda_m)$.
It follows from \eqref{eta estimate 2} that
\begin{equation}\label{eta estimate 3}
 \left|
 \beta I_\alpha(y)
 -
 \beta e^{\alpha R_\Omega(y)}
 \int_{B(y,\kappa d(y))}
 |x-y|^{-\alpha c_m}\,\mathrm{d}x
 \right|
 \leq C\beta.
\end{equation}

We now calculate the radial integral. Since $2m-\alpha c_m=c_m\beta,$ we have

 \begin{equation}\label{eta estimate 4}
 \begin{aligned}
 \beta
 \int_{B(y,\kappa d(y))}
 |x-y|^{-\alpha c_m}\,\mathrm{d}x
 =
 \beta|\mathds{S}^{2m-1}|
 \int_0^{\kappa d(y)}
 r^{2m-1-\alpha c_m}\,\mathrm{d}r
 =
 \frac{|\mathds{S}^{2m-1}|}{c_m}
 (\kappa d(y))^{c_m\beta}\\
 =
 2^{2m}\pi^{2m}(\kappa d(y))^{c_m\beta}.
 \end{aligned}
 \end{equation}

Therefore,
\[
 \beta e^{\alpha R_\Omega(y)}
 \int_{B(y,\kappa d(y))}
 |x-y|^{-\alpha c_m}\,\mathrm{d}x
 =
 2^{2m}\pi^{2m}
 e^{\alpha R_\Omega(y)}(\kappa d(y))^{c_m\beta}.
\]

It remains to compare the last expression with $2^{2m}\pi^{2m}e^{\Lambda_mR_\Omega(y)}$. We recall that
\[
 e^{\alpha R_\Omega(y)}(\kappa d(y))^{c_m\beta}
 =
 e^{\Lambda_mR_\Omega(y)}
 \exp\left(
 \beta[c_m\log(\kappa d(y))-R_\Omega(y)]
 \right).
\]
Furthermore,
\[
 c_m\log(\kappa d(y))-R_\Omega(y)
 =
 c_m\log\kappa-
 [R_\Omega(y)-c_m\log d(y)],
\]
which is uniformly bounded in absolute value, since
$\kappa$ is fixed and
\hyperref[boundaryscaledexpansion]
{Lemma~\ref{boundaryscaledexpansion}} gives
$|R_\Omega(y)-c_m\log d(y)|\leq C$. Since $0<\beta\leq1$, the mean value theorem gives
\[
 \left|
 \exp\left(
 \beta[c_m\log(\kappa d(y))-R_\Omega(y)]
 \right)-1
 \right|
 \leq C\beta.
\]
Since $e^{\Lambda_mR_\Omega(y)}\leq C$, we conclude that
\begin{equation}\label{eta estimate 5}
 \left|
 e^{\alpha R_\Omega(y)}(\kappa d(y))^{c_m\beta}
 -
 e^{\Lambda_mR_\Omega(y)}
 \right|
 \leq C\beta.
\end{equation}

Combining \eqref{eta estimate 3}, \eqref{eta estimate 4}
and \eqref{eta estimate 5}, and applying the triangle
inequality, we obtain
\[
 \left|
 \beta I_\alpha(y)
 -
 2^{2m}\pi^{2m}e^{\Lambda_mR_\Omega(y)}
 \right|
 \leq C\beta.
\]
Since $J_{\Omega,\alpha}(y)=I_\alpha(y)+L_\alpha(y)$
and $L_\alpha(y)\geq0$, estimate
\eqref{eta estimate 1} gives
\[
 \begin{aligned}
 \left|
 \beta J_{\Omega,\alpha}(y)
 -
 2^{2m}\pi^{2m}e^{\Lambda_mR_\Omega(y)}
 \right|
 \leq
 \left|
 \beta I_\alpha(y)
 -
 2^{2m}\pi^{2m}e^{\Lambda_mR_\Omega(y)}
 \right|
 +\beta L_\alpha(y)
 \leq C\beta.
 \end{aligned}
\]
Taking the supremum over $y\in\Omega$ and recalling
that $\beta=\Lambda_m-\alpha$ yields
\eqref{eta estimate 6}.
\end{proof}

To relate the profile approximation to
$\operatorname{dist}(y,K_{R,\Omega})$, we consider
the nonnegative function
\[
e^{\Lambda_m\max_\Omega R_\Omega}
-
e^{\Lambda_mR_\Omega(y)},
\]
whose zero set is $K_{R,\Omega}$.
The real analyticity of $R_\Omega$ follows from
\eqref{review Robin function} and
\hyperref[regular part is real analytic]
{Lemma~\ref{regular part is real analytic}}.
We can therefore apply
\hyperref[Lojasiewicz]
{Theorem~\ref{Lojasiewicz}}
to obtain the following estimate.

\begin{proposition}\label{Robin stability}
There exist constants $c_{\Omega}>0$ and $p_{R,\Omega}\geq2$ such that
\[
e^{\Lambda_m\max_{\Omega}R_\Omega}
-
e^{\Lambda_mR_\Omega(y)}
\geq
c_{\Omega}
\operatorname{dist}(y,K_{R,\Omega})^{p_{R,\Omega}}
\quad
\forall\,y\in\Omega.
\]
\end{proposition}

\begin{proof} Recall that
\begin{equation*}
    R_\Omega(y)=c_m\log D_{\Omega}- H_\Omega(y,y).
\end{equation*}
By \hyperref[regular part is real analytic]{Lemma \ref{regular part is real analytic}} we know that the regular part $H_\Omega$ is real analytic in $\Omega \times \Omega$. Since the map $y\mapsto(y,y)$ is also real analytic, it follows from \cite[Proposition~2.2.8]{Krantz}
that $y\mapsto H_\Omega(y,y)$ is real analytic.
Hence, $R_\Omega$ is real analytic in $\Omega$. By \eqref{review Robin boundary estimate} and
\eqref{review Robin maximum set}, the set
$K_{R,\Omega}$ is nonempty and compact,
$K_{R,\Omega}\subset\subset\Omega$, and
\begin{equation}\label{Robin analytical stability}
    R_\Omega(y)\to-\infty\quad \text{as}\quad \operatorname{dist}(y,\partial \Omega)\to 0.
\end{equation}

Define
$V_R(y)\coloneqq
e^{\Lambda_m\max_\Omega R_\Omega}
-
e^{\Lambda_mR_\Omega(y)}$.
Then $V_R$ is real analytic in $\Omega$,
$V_R\geq0$, and $Z(V_R)=K_{R,\Omega}$. Choose $0<r<\operatorname{dist}(K_{R,\Omega},\partial \Omega)$ and set $L_r\coloneqq \{y \in \Omega:\operatorname{dist}(y,K_{R,\Omega})\leq r\}\subseteq \Omega.$ The choice of $r$ ensures that $L_r=
\left\{
y\in\mathds R^{2m}:
\operatorname{dist}(y,K_{R,\Omega})\leq r
\right\}
\subseteq\Omega.$ Thus, $L_r$ is closed and bounded in $\mathds R^{2m}$,
and hence $L_r\subset\subset\Omega$. Applying \L{}ojasiewicz inequality
(see \hyperref[Lojasiewicz]
{Theorem~\ref{Lojasiewicz}})
to $V_R$ on the compact set $L_r$, and using
$V_R\geq0$, we obtain constants $c_1,q>0$ such that
\begin{equation}\label{Robin analytic stability 2}
    V_R(y) \geq c_1\operatorname{dist}(y,K_{R,\Omega})^{q},\quad \forall\, y \in L_r.
\end{equation}

We now extend \eqref{Robin analytic stability 2}
to all of $\Omega$, possibly after decreasing $c_1$.
By \eqref{Robin analytical stability},
\begin{equation}\label{Robin analytic stability 3}
    V_R(y) \to e^{\Lambda_m \max_{\Omega}R_\Omega}>0 \quad \text{as}\quad \operatorname{dist}(y,\partial \Omega) \to 0.
\end{equation}
We first claim that there exists a constant $m_r>0$ such that $V_R(y) \geq m_r$ for every $y \in \Omega \setminus L_r.$ Indeed, suppose by contradiction that this is not the case. Then there exists a sequence $(y_j) \subseteq \Omega \setminus L_{r}$ such that $V_{R}(y_j) \to 0.$ Since $\Omega$ is bounded, after passing to a subsequence, we may assume that $y_j\to y_0\in\overline{\Omega}$.
There are two cases. If $y_0\in\Omega$, then the continuity of $V_R$ gives $V_R(y_0)=0,$ and therefore $y_0 \in K_{R,\Omega}.$ On the other hand, since $y_j \not \in L_{r}$ for every $j \in \mathds{N},$ we have $\operatorname{dist}(y_j, K_{R,\Omega})>r$ for every $j \in \mathds{N},$ implying that $\operatorname{dist}(y_0,K_{R,\Omega}) \geq r,$ which is a contradiction. If $y_0 \in \partial \Omega$, then $\operatorname{dist}(y_j,\partial \Omega)\to 0$ and \eqref{Robin analytic stability 3} implies $V_R(y_j)\to e^{\Lambda_m\max_{\Omega}R_\Omega}>0$, which is again a contradiction. This establishes the claim.

Since $K_{R,\Omega}$ is nonempty, we have $\operatorname{dist}(y,K_{R,\Omega})
\leq D_{\Omega}$
for every $y \in \Omega.$ Therefore,
\begin{equation}\label{Robin analytic stability 4}
    V_{R}(y) \geq \frac{m_r}{D_{\Omega}^{q}}\operatorname{dist}(y,K_{R,\Omega})^{q}\quad \forall\, y \in \Omega \setminus L_{r}.
\end{equation}
Combining \eqref{Robin analytic stability 2}
and \eqref{Robin analytic stability 4},
we obtain the claimed estimate with $c_\Omega
=
\min\left\{
c_1,
\frac{m_r}{D_{\Omega}^q}
\right\}>0.$

Since $V_R\in C^2(\Omega)$, $V_R\geq0$, and
$Z(V_R)=K_{R,\Omega}$ is nonempty and compactly
contained in $\Omega$, the Taylor argument used
in the proof of
\hyperref[stability fixed alpha]
{Theorem~\ref{stability fixed alpha}}
applies to $V_R$ and gives $q\geq2$.
Setting $p_{R,\Omega}:=q$ completes the proof.
\end{proof}

We now combine
\hyperref[lem:quantitative-profile-estimate]
{Proposition~\ref{lem:quantitative-profile-estimate}}
and
\hyperref[Robin stability]
{Proposition~\ref{Robin stability}}
to estimate the profile deficit.

\begin{lemma}
\label{def of eta}
Let $\alpha_1\in(0,\Lambda_m)$ and $C>0$ be provided by
\hyperref[lem:quantitative-profile-estimate]
{Proposition~\ref{lem:quantitative-profile-estimate}},
and let $c_\Omega>0$ and $p_{R,\Omega}\geq2$ be provided by
\hyperref[Robin stability]
{Proposition~\ref{Robin stability}}.
Set $c_1:=2^{2m}\pi^{2m}c_\Omega$.
Then
\begin{equation}
\label{near critical stability 1}
(\Lambda_m-\alpha)
\bigl[S_\Omega(\alpha)-J_{\Omega,\alpha}(y)\bigr]
+2C(\Lambda_m-\alpha)
\geq
c_1\operatorname{dist}(y,K_{R,\Omega})^{p_{R,\Omega}}
\end{equation}
for every $y\in\Omega$ and every
$\alpha\in(\alpha_1,\Lambda_m)$.
\end{lemma}

\begin{proof}
Fix $\alpha\in(\alpha_1,\Lambda_m)$ and write
$\beta:=\Lambda_m-\alpha$.
Define
\begin{equation}
\label{uniform profile approximation error}
\varepsilon_0(\alpha)
:=
\sup_{y\in\Omega}
\left|
\beta J_{\Omega,\alpha}(y)
-
2^{2m}\pi^{2m}e^{\Lambda_mR_\Omega(y)}
\right|.
\end{equation}
By \eqref{eta estimate 6},
$0\leq\varepsilon_0(\alpha)\leq C\beta$.
Set $\eta_0(\alpha):=2\varepsilon_0(\alpha).$ For every $y\in\Omega$, the definition of
$\varepsilon_0$ gives
\begin{equation}
\label{eta0 7}
\beta J_{\Omega,\alpha}(y)
\leq
2^{2m}\pi^{2m}e^{\Lambda_mR_\Omega(y)}
+\varepsilon_0(\alpha).
\end{equation}
Choose $y_*\in K_{R,\Omega}$.
Since $S_\Omega(\alpha)\geq J_{\Omega,\alpha}(y_*)$,
we also obtain
\begin{equation}
\label{eta0 8}
\beta S_\Omega(\alpha)
\geq \beta J_{\Omega,\alpha}(y_*)
\geq
2^{2m}\pi^{2m}e^{\Lambda_m\max_\Omega R_\Omega}
-\varepsilon_0(\alpha).
\end{equation}
Subtracting \eqref{eta0 7} from \eqref{eta0 8} yields
\begin{equation}
\label{eta0 9}
\beta\bigl[S_\Omega(\alpha)-J_{\Omega,\alpha}(y)\bigr]
+\eta_0(\alpha)
\geq
2^{2m}\pi^{2m}
\left(
e^{\Lambda_m\max_\Omega R_\Omega}
-
e^{\Lambda_mR_\Omega(y)}
\right).
\end{equation}
Applying
\hyperref[Robin stability]
{Proposition~\ref{Robin stability}}
to the right-hand side, and using
$\eta_0(\alpha)\leq2C\beta$, gives
\eqref{near critical stability 1}.
\end{proof}

\subsection{The Jensen deficit and the stability estimate}

We now turn to the Jensen deficit
$\mathcal B_{\Omega,\alpha}$.
To estimate this term, we first introduce
a quantity depending on two poles.
For $\alpha\in(0,\Lambda_m)$ and $y,z\in\Omega$,
define

\begin{equation}\label{mathcal Q def}
\mathcal Q_{\Omega,\alpha}(y,z)
:=
\int_{\Omega}
\bigg[\frac{
e^{\alpha|G_{\Omega}(x,y)|}
+
e^{\alpha|G_{\Omega}(x,z)|}
}{2} -
e^{\alpha\left|
\frac{G_{\Omega}(x,y)+G_{\Omega}(x,z)}{2}
\right|}
\bigg]\mathrm{d}x.
\end{equation}

The following lemma bounds
$\mathcal B_{\Omega,\alpha}(\mu)$ from below
by the integral of $\mathcal Q_{\Omega,\alpha}$
with respect to $\mu\times\mu$.

\begin{lemma}\label{trivial lemma}
Let $\alpha\in(0,\Lambda_m)$. Then
$\mathcal Q_{\Omega,\alpha}(y,z)\geq0$ for every
$y,z\in\Omega$, and
\[
\mathcal B_{\Omega,\alpha}(\mu)
\geq
\int_{\Omega\times\Omega}
\mathcal Q_{\Omega,\alpha}(y,z)\,
\mathrm{d}(\mu\times\mu)(y,z)
\]
for every $\mu\in\mathcal P(\Omega)$.
\end{lemma}

\begin{proof}
Let $\mu\in\mathcal P(\Omega)$ and define
$\Phi(t):=e^{\alpha|t|}$, which is convex.
The nonnegativity of $\mathcal Q_{\Omega,\alpha}$
follows directly from this convexity.

Moreover, by Tonelli's theorem,
\[
\int_\Omega
\left[
\int_\Omega \Phi(G_\Omega(x,y))\,\mathrm{d}\mu(y)
\right]\,\mathrm{d}x
=
\int_\Omega J_{\Omega,\alpha}(y)\,\mathrm{d}\mu(y)
\leq S_\Omega(\alpha)<\infty.
\]
Thus, for a.e.\ $x\in\Omega$, both
$y\mapsto G_\Omega(x,y)$ and
$y\mapsto\Phi(G_\Omega(x,y))$
are $\mu$-integrable.

For such $x$, applying Jensen's inequality with respect
to the probability measure $\mu\times\mu$, we obtain
\begin{align*}
&\int_{\Omega\times\Omega}
\biggl[
\frac{\Phi(G_\Omega(x,y))+\Phi(G_\Omega(x,z))}{2}
-
\Phi\left(\frac{G_\Omega(x,y)+G_\Omega(x,z)}{2}\right)
\biggr]
\,\mathrm{d}(\mu\times\mu)(y,z)\\
&\quad=
\int_\Omega \Phi(G_\Omega(x,y))\,\mathrm{d}\mu(y)
-
\int_{\Omega\times\Omega}
\Phi\left(\frac{G_\Omega(x,y)+G_\Omega(x,z)}{2}\right)
\,\mathrm{d}(\mu\times\mu)(y,z)\\
&\quad\leq
\int_\Omega \Phi(G_\Omega(x,y))\,\mathrm{d}\mu(y)
-
\Phi\left(
\int_{\Omega\times\Omega}
\frac{G_\Omega(x,y)+G_\Omega(x,z)}{2}
\,\mathrm{d}(\mu\times\mu)(y,z)
\right)\\
&\quad=
\int_\Omega \Phi(G_\Omega(x,y))\,\mathrm{d}\mu(y)
-
\Phi\left(
\int_\Omega G_\Omega(x,y)\,\mathrm{d}\mu(y)
\right),
\end{align*}
where the first and last equalities use
$\mu(\Omega)=1$.

Substituting $\Phi(t)=e^{\alpha|t|}$, integrating in $x$,
and applying Tonelli's theorem, we conclude that
\begin{align*}
&\int_{\Omega\times\Omega}
\mathcal Q_{\Omega,\alpha}(y,z)
\,\mathrm{d}(\mu\times\mu)(y,z)
\leq
\int_\Omega
\biggl[
\int_\Omega
e^{\alpha|G_\Omega(x,y)|}\,\mathrm{d}\mu(y)
-
e^{\alpha|(G_\Omega\star\mu)(x)|}
\biggr]\,\mathrm{d}x
=
\mathcal B_{\Omega,\alpha}(\mu).
\end{align*}
\end{proof}

To use
\hyperref[trivial lemma]
{Lemma~\ref{trivial lemma}},
we need a lower bound for
$(\Lambda_m-\alpha)\mathcal Q_{\Omega,\alpha}(y,z)$
in terms of $|y-z|^p$, for $p\geq2$.
The next proposition establishes such a bound
for poles in a compact subset of $\Omega$.
Its proof uses the Green-function comparison in
\hyperref[review Green estimates]
{Proposition~\ref{review Green estimates}\textup{(v)}}.

\begin{proposition}\label{two poles analysis}
Let $K\subset\subset\Omega$ be compact and let $p\geq2$. There exist
$\alpha_0\in(0,\Lambda_m)$ and $c_{K,p}>0$ such that
\[
(\Lambda_m-\alpha)\mathcal Q_{\Omega,\alpha}(y,z)
\geq
c_{K,p}|y-z|^p
\]
for every $y,z\in K$ and every
$\alpha\in(\alpha_0,\Lambda_m)$, where
$\mathcal Q_{\Omega,\alpha}$ is defined in
\eqref{mathcal Q def}.
\end{proposition}
\begin{proof} Fix a compact set $K\subset\subset\Omega$ and $p\geq2$. Choose $\alpha_0 \in (0,\Lambda_m)$ such that 
$c_m(\Lambda_m-\alpha_0)\leq 2.$ Let $h_0>0$, $\theta\in(0,1)$, $\rho>0$
and $d_0>0$ be the constants provided by
\hyperref[review Green estimates]
{Proposition~\ref{review Green estimates}\textup{(v)}}
for the compact set $K$. Fix $\alpha\in[\alpha_0,\Lambda_m)$ and $y,z\in K$.
If $y=z$, then $\mathcal Q_{\Omega,\alpha}(y,z)=0$,
and the desired inequality is immediate.
We therefore assume $y\neq z$ and set
\[
r\coloneqq
\begin{cases}
\theta|y-z|, & 0<|y-z|<h_0,\\
\rho, & |y-z|\geq h_0.
\end{cases}
\]
The choice of the radii in the proof of
\hyperref[review Green estimates]{Proposition~\ref{review Green estimates}\textup{(v)}}
ensures that $B(y,r)\subset\subset\Omega$ and
$r<|y-z|$.
For every $x\in B(y,r)\setminus\{y\}$, we have $G_\Omega(x,y)\geq |G_\Omega(x,z)|+d_0.$ In particular, $G_\Omega(x,y)>0$ and
$G_\Omega(x,y)+G_\Omega(x,z)\geq d_0>0$.
Consequently,
\begin{align*}
    \frac{
e^{\alpha|G_{\Omega}(x,y)|}
+
e^{\alpha|G_{\Omega}(x,z)|}
}{2} -
e^{\alpha\left|
\frac{G_{\Omega}(x,y)+G_{\Omega}(x,z)}{2}
\right|}&=\frac{
e^{\alpha G_{\Omega}(x,y)}
+
e^{\alpha|G_{\Omega}(x,z)|}
}{2} -
e^{\alpha
\frac{G_{\Omega}(x,y)+G_{\Omega}(x,z)}{2}
}\\
&\geq \frac{
e^{\alpha G_{\Omega}(x,y)}
+
e^{\alpha G_{\Omega}(x,z)}
}{2} -
e^{\alpha
\frac{G_{\Omega}(x,y)+G_{\Omega}(x,z)}{2}
}\\
&=\frac{1}{2}\left(e^{\frac{\alpha G_{\Omega}(x,y)}{2}}-e^{\frac{\alpha G_{\Omega}(x,z)}{2}}\right)^{2}\\
&=\frac{1}{2}e^{\alpha G_{\Omega}(x,y)}\left(1-e^{\frac{-\alpha(G_{\Omega}(x,y)-G_{\Omega}(x,z))}{2}}\right)^{2}.
\end{align*}
Since $G_\Omega(x,y)-G_\Omega(x,z)\geq d_0$
and $\alpha\geq\alpha_0$, we obtain, for every
$x\in B(y,r)\setminus\{y\}$,
\begin{equation}\label{two poles analysis 1}
     \frac{
e^{\alpha|G_{\Omega}(x,y)|}
+
e^{\alpha|G_{\Omega}(x,z)|}
}{2} -
e^{\alpha\left|
\frac{G_{\Omega}(x,y)+G_{\Omega}(x,z)}{2}
\right|}\geq k_0e^{\alpha G_{\Omega}(x,y)}\quad \text{with}\quad k_0 \coloneq \frac{1}{2}\left(1-e^{-\frac{\alpha_0
d_0}{2}}\right)^{2}>0.
\end{equation}
Let $M_K>0$ be the constant in
\eqref{green stability lemma 1}, and define
\[
A_K\coloneqq
\min_{\beta\in[\alpha_0,\Lambda_m]}
\left(
e^{-\beta M_K}
D_{\Omega}^{\beta c_m}
\right).
\]
The function minimized here is continuous and strictly
positive on $[\alpha_0,\Lambda_m]$, so $A_K>0$.
By \eqref{green stability lemma 1}, for every
$x\in\Omega\setminus\{y\}$,
\begin{equation}\label{two poles analysis 2}
e^{\alpha G_\Omega(x,y)}
\geq
e^{-\alpha M_K}
D_{\Omega}^{\alpha c_m}
|x-y|^{-\alpha c_m}
\geq
A_K|x-y|^{-\alpha c_m}.
\end{equation}
By the convexity of $t\mapsto e^{\alpha|t|}$,
the integrand in \eqref{mathcal Q def} is nonnegative.
Moreover,
\[
0\leq\mathcal Q_{\Omega,\alpha}(y,z)
\leq
\frac{J_{\Omega,\alpha}(y)+J_{\Omega,\alpha}(z)}{2}
<\infty.
\]
Integrating \eqref{two poles analysis 1} over $B(y,r)$
and using \eqref{two poles analysis 2}, we obtain
\begin{align*}
    \mathcal Q_{\Omega,\alpha}(y,z)&\geq k_0A_K\int_{B(y,r)} |x-y|^{-\alpha c_m}\,\mathrm{d}x
    = k_0A_K|\mathds{S}^{2m-1}|\frac{r^{2m-\alpha c_m}}{2m-\alpha c_m}.
\end{align*}
Multiplying by $\Lambda_m-\alpha$ and using
$2m-\alpha c_m=c_m(\Lambda_m-\alpha)$, we obtain
\begin{equation}\label{two poles analysis 3}
    (\Lambda_m-\alpha)\mathcal Q_{\Omega,\alpha}(y,z) \geq C_K r^{2m-\alpha c_m}\quad \text{where}\quad C_K \coloneq \frac{k_0A_K|\mathds{S}^{2m-1}|}{c_m}>0.
\end{equation}
Here $C_K>0$ is independent of $\alpha,y,z$.

Finally, since $\alpha\in[\alpha_0,\Lambda_m)$, $0<2m-\alpha c_m
=
c_m(\Lambda_m-\alpha)
\leq2\leq p.$ If $0<|y-z|<h_0$, then $0<|y-z|/h_0<1$, and hence
\begin{align*}
    (\theta |y-z|)^{2m-\alpha c_m}=(\theta h_0)^{2m-\alpha c_m}(|y-z|/h_0)^{2m-\alpha c_m}
    &\geq \min\{1,(\theta h_0)^{2}\}(|y-z|/h_0)^{p}\\
    &=h_0^{-p}\min\{1,(\theta h_0)^{2}\}|y-z|^{p}.
\end{align*}
If $|y-z|\geq h_0$, then
\begin{equation*}
    \rho^{2m-\alpha c_m}\geq \min\{1,\rho^{2}\}\geq \frac{\min\{1,\rho^{2}\}}{D_{\Omega}^{p}}|y-z|^{p}.
\end{equation*}
Combining these estimates with
\eqref{two poles analysis 3}, we obtain
\[
(\Lambda_m-\alpha)\mathcal Q_{\Omega,\alpha}(y,z)
\geq c_{K,p}|y-z|^p,
\]
where
\[
c_{K,p}\coloneqq
C_K\min\left\{
\frac{\min\{1,(\theta h_0)^2\}}{h_0^p},
\frac{\min\{1,\rho^2\}}
{D_{\Omega}^p}
\right\}>0.
\]
The quantities $C_K$, $\theta$, $h_0$, $\rho$ and $D_\Omega$
are independent of $\alpha$. Hence the same positive
constant $c_{K,p}$ applies to every
$\alpha\in(\alpha_0,\Lambda_m)$, so the lower bound is
uniform throughout this interval.
This completes the proof.
\end{proof}

The next lemma combines
\hyperref[trivial lemma]{Lemma~\ref{trivial lemma}}
and
\hyperref[two poles analysis]
{Proposition~\ref{two poles analysis}}
to control the integral of $|y-z|^{p_{R,\Omega}}$
against $\mu\times\mu$.
Using also
\hyperref[def of eta]{Lemma~\ref{def of eta}}
and its proof, we obtain a joint bound for this
integral and the integral of
$\operatorname{dist}(y,K_{R,\Omega})^{p_{R,\Omega}}$
against $\mu$.

\begin{lemma}
\label{prop5.2 implication}
With $\alpha_1$, $C$, and $c_1$ as in
\hyperref[def of eta]{Lemma~\ref*{def of eta}},
there exist $\alpha_0\in[\alpha_1,\Lambda_m)$ and
constants $C_2,L_\Omega>0$, depending only on
$\Omega$, such that
\begin{equation}
\label{near critical pairwise moment estimate}
\int_{\Omega\times\Omega}|y-z|^{p_{R,\Omega}}
\,\mathrm d(\mu\times\mu)(y,z)
\leq
C_2\bigg[
(\Lambda_m-\alpha)\mathcal B_{\Omega,\alpha}(\mu)
+\int_\Omega
\operatorname{dist}(y,K_{R,\Omega})^{p_{R,\Omega}}
\,\mathrm d\mu(y)
\bigg]
\end{equation}
and
\begin{equation}
\label{joint near critical moment estimate}
\begin{aligned}
\int_{\Omega\times\Omega}|y-z|^{p_{R,\Omega}}
\,\mathrm d(\mu\times\mu)(y,z)
+\int_\Omega
\operatorname{dist}(y,K_{R,\Omega})^{p_{R,\Omega}}
\,\mathrm d\mu(y)
&\leq
L_\Omega(\Lambda_m-\alpha)
\bigl[\mathcal D_{\Omega,\alpha}(\mu)+2C\bigr],
\end{aligned}
\end{equation}
for every $\mu\in\mathcal P(\Omega)$ and every
$\alpha\in(\alpha_0,\Lambda_m)$.
\end{lemma}
\begin{proof}
Set $p\coloneqq p_{R,\Omega}$ and $r\coloneqq
\frac12\operatorname{dist}(K_{R,\Omega},\partial\Omega)>0.$ Consider $K\coloneqq
\left\{
y\in\Omega:
\operatorname{dist}(y,K_{R,\Omega})\leq r
\right\}.$ Since $K_{R,\Omega}$ is compact and
$r<\operatorname{dist}(K_{R,\Omega},\partial\Omega)$,
its closed $r$-neighborhood $K$ is compactly
contained in $\Omega$.
Since $p\geq2$,
\hyperref[two poles analysis]
{Proposition~\ref{two poles analysis}}
applied to $K$ gives $\alpha_2\in(0,\Lambda_m)$
and $c_{K,p}>0$ such that
\[
(\Lambda_m-\alpha)\mathcal Q_{\Omega,\alpha}(y,z)
\geq c_{K,p}|y-z|^p
\]
for every $y,z\in K$ and every
$\alpha\in(\alpha_2,\Lambda_m)$.
Set $\alpha_0:=\max\{\alpha_1,\alpha_2\}.$ Fix $\mu\in\mathcal P(\Omega)$ and
$\alpha\in(\alpha_0,\Lambda_m)$.
Since $\mathcal Q_{\Omega,\alpha}\geq0$,
\hyperref[two poles analysis]
{Proposition~\ref{two poles analysis}}
and
\hyperref[trivial lemma]
{Lemma~\ref{trivial lemma}}
yield
\begin{align*}
\int_{K\times K}|y-z|^p\,&\mathrm{d}(\mu\times\mu)(y,z)
\leq \frac{\Lambda_m-\alpha}{c_{K,p}}
\int_{K\times K}\mathcal Q_{\Omega,\alpha}(y,z)\,\mathrm{d}(\mu\times\mu)(y,z)\\
&\leq \frac{\Lambda_m-\alpha}{c_{K,p}}
\int_{\Omega\times\Omega}\mathcal Q_{\Omega,\alpha}(y,z)\,\mathrm{d}(\mu\times\mu)(y,z)\\
&\leq \frac{\Lambda_m-\alpha}{c_{K,p}}\mathcal B_{\Omega,\alpha}(\mu).
\end{align*}

We now estimate the integral outside $K\times K$. Since
\[
(\Omega\times\Omega)\setminus(K\times K)
=
\big((\Omega\setminus K)\times\Omega\big)
\cup
\big(\Omega\times(\Omega\setminus K)\big),
\]
and $|y-z|\leq D_{\Omega}$ for every $y,z\in\Omega$, we obtain
\begin{align*}
\int_{(\Omega\times\Omega)\setminus(K\times K)}
|y-z|^p\,\mathrm{d}(\mu\times\mu)(y,z)
&\leq
\int_{(\Omega\setminus K)\times\Omega}|y-z|^p\,\mathrm{d}(\mu\times\mu)(y,z)\\
&\quad+
\int_{\Omega\times(\Omega\setminus K)}|y-z|^p\,\mathrm{d}(\mu\times\mu)(y,z)\\
&\leq 2D_{\Omega}^p\mu(\Omega\setminus K),
\end{align*}
where we used $\mu(\Omega)=1$.

By the definition of $K$, for every
$y\in\Omega\setminus K$, we have
$\operatorname{dist}(y,K_{R,\Omega})>r$.
Consequently,
\[
\mu(\Omega\setminus K)
\leq \frac{1}{r^p}
\int_{\Omega\setminus K}\operatorname{dist}(y,K_{R,\Omega})^p\,\mathrm{d}\mu(y)
\leq \frac{1}{r^p}
\int_\Omega\operatorname{dist}(y,K_{R,\Omega})^p\,\mathrm{d}\mu(y).
\]
It follows that
\[
\int_{(\Omega\times\Omega)\setminus(K\times K)}
|y-z|^p\,\mathrm{d}(\mu\times\mu)(y,z)
\leq \frac{2D_{\Omega}^p}{r^p}
\int_\Omega\operatorname{dist}(y,K_{R,\Omega})^p\,\mathrm{d}\mu(y).
\]

Combining the estimates on $K\times K$ and its complement, we obtain
\[
\int_{\Omega\times\Omega}|y-z|^p\,\mathrm{d}(\mu\times\mu)(y,z)
\leq \frac{\Lambda_m-\alpha}{c_{K,p}}\mathcal B_{\Omega,\alpha}(\mu)
+\frac{2D_{\Omega}^p}{r^p}\int_\Omega\operatorname{dist}(y,K_{R,\Omega})^p\,\mathrm{d}\mu(y).
\]
Since $\mathcal B_{\Omega,\alpha}(\mu)\geq0$,
the choice $C_2:=
\max\left\{
\frac{1}{c_{K,p}},
\frac{2D_\Omega^p}{r^p}
\right\}>0
$
gives \eqref{near critical pairwise moment estimate}. Write $\beta:=\Lambda_m-\alpha$ and set
\[
I_\mu:=
\int_\Omega\operatorname{dist}(y,K_{R,\Omega})^p
\,\mathrm d\mu(y)\quad \text{and}\quad M_\mu:=
\int_{\Omega\times\Omega}|y-z|^p
\,\mathrm d(\mu\times\mu)(y,z) ,\\
\]
Recall from the proof of
\hyperref[def of eta]{Lemma~\ref*{def of eta}}
that $\eta_0(\alpha):=2\varepsilon_0(\alpha)$,
where $\varepsilon_0$ is defined in
\eqref{uniform profile approximation error}.
Applying
\hyperref[Robin stability]
{Proposition~\ref*{Robin stability}}
to the right-hand side of \eqref{eta0 9}
and integrating against $\mu$, we obtain
\[
c_1 I_\mu
\leq
\beta\mathcal A_{\Omega,\alpha}(\mu)+\eta_0(\alpha),
\]
where we used $\mu(\Omega)=1$. Adding $I_\mu$ to
\eqref{near critical pairwise moment estimate}
and using this bound, we obtain
\[
\begin{aligned}
M_\mu+I_\mu
\leq
C_2\beta\mathcal B_{\Omega,\alpha}(\mu)
+(C_2+1)I_\mu
\leq
C_2\beta\mathcal B_{\Omega,\alpha}(\mu)
+\frac{C_2+1}{c_1}
\bigl[
\beta\mathcal A_{\Omega,\alpha}(\mu)+\eta_0(\alpha)
\bigr].
\end{aligned}
\]
Set $L_\Omega:=
\max\left\{
C_2,\frac{C_2+1}{c_1}
\right\}>0.$ Since $\mathcal A_{\Omega,\alpha}(\mu)$,
$\mathcal B_{\Omega,\alpha}(\mu)$ and $\eta_0(\alpha)$
are nonnegative, \eqref{BM deficit decomposition}
yields
\begin{equation}
\label{joint near critical moment estimate with eta}
M_\mu+I_\mu
\leq
L_\Omega\bigl[
\beta\mathcal D_{\Omega,\alpha}(\mu)+\eta_0(\alpha)
\bigr].
\end{equation}
Finally, \eqref{eta estimate 6} and
$\eta_0=2\varepsilon_0$ give
$\eta_0(\alpha)\leq2C\beta$.
This proves \eqref{joint near critical moment estimate}.

The exponent $p=p_{R,\Omega}$, the set $K$, the radius
$r$ and the constants $\alpha_1$, $C$ and $c_1$
depend only on $\Omega$.
\hyperref[two poles analysis]
{Proposition~\ref{two poles analysis}}
provides $\alpha_2$ and $c_{K,p}$ independently of
$\alpha$ and $\mu$.
Consequently, $\alpha_0$, $C_2$ and $L_\Omega$
are independent of both $\alpha$ and $\mu$.
\end{proof}

Combining \eqref{joint near critical moment estimate}
with
\hyperref[wasserstein elementary]
{Lemma~\ref{wasserstein elementary}}
gives a direct proof of
\hyperref[cor:quantitative-near-critical-stability]
{Theorem~\ref{cor:quantitative-near-critical-stability}}.

\begin{proof}[Proof of
{\hyperref[cor:quantitative-near-critical-stability]
{Theorem~\ref*{cor:quantitative-near-critical-stability}}}]
\label{proof of theorem 1.4}
Set $p:=p_{R,\Omega}$.
Let $\alpha_0$ and $L_\Omega$ be as in
\hyperref[prop5.2 implication]
{Lemma~\ref{prop5.2 implication}},
and let $C$ be the constant fixed in that lemma.
For every $\mu\in\mathcal P(\Omega)$ and every
$\alpha\in(\alpha_0,\Lambda_m)$,
\hyperref[wasserstein elementary]
{Lemma~\ref{wasserstein elementary}}
and \eqref{joint near critical moment estimate} give
\[
\begin{aligned}
\inf_{a\in K_{R,\Omega}}
\int_\Omega |y-a|^p\,\mathrm d\mu(y)
&\leq
2^{p-1}\bigg[
\int_{\Omega\times\Omega}|y-z|^p
\,\mathrm d(\mu\times\mu)(y,z)
+\int_\Omega
\operatorname{dist}(y,K_{R,\Omega})^p\,\mathrm d\mu(y)
\bigg]\\
&\leq
2^{p-1}L_\Omega(\Lambda_m-\alpha)
\bigl[\mathcal D_{\Omega,\alpha}(\mu)+2C\bigr].
\end{aligned}
\]
The conclusion follows with
\[
A_\Omega:=2C,
\qquad
C_\Omega:=\frac{1}{2^{p-1}L_\Omega}>0.
\]
The constants, threshold and exponent depend only
on $\Omega$. 

It remains to show that the power cannot be below $2$.
Suppose that \eqref{intro near critical stability estimate}
holds with a power $q>0$ and constants $c>0$ and $A\geq0$
independent of $\alpha$ and $\mu$. Fix $y\in\Omega$ and take
$\mu=\delta_y$, so that
$\mathcal D_{\Omega,\alpha}(\delta_y)
=S_\Omega(\alpha)-J_{\Omega,\alpha}(y)$.
Since $S_\Omega(\alpha)=\sup_{z\in\Omega}J_{\Omega,\alpha}(z)$,
the uniform convergence in \eqref{eta estimate 6} gives the
limits of $(\Lambda_m-\alpha)S_\Omega(\alpha)$ and
$(\Lambda_m-\alpha)J_{\Omega,\alpha}(y)$. Thus, as
$\alpha\uparrow\Lambda_m$, the correction
$(\Lambda_m-\alpha)A$ vanishes and we obtain
\[
c\,\operatorname{dist}(y,K_{R,\Omega})^q
\leq
2^{2m}\pi^{2m}
\bigl(e^{\Lambda_m\max_\Omega R_\Omega}
      -e^{\Lambda_mR_\Omega(y)}\bigr).
\]
The Taylor argument in the proof of
\hyperref[Robin stability]{Proposition~\ref*{Robin stability}}
bounds the difference in parentheses by
$C\operatorname{dist}(y,K_{R,\Omega})^2$ near $K_{R,\Omega}$.
For $y\in\Omega\setminus K_{R,\Omega}$ sufficiently close to
$K_{R,\Omega}$, division by $\operatorname{dist}(y,K_{R,\Omega})^q$
gives $c\leq C'\operatorname{dist}(y,K_{R,\Omega})^{2-q}$.
Letting this distance tend to zero yields a contradiction
if $q<2$.
\end{proof}

\begin{remark}
\label{near critical stability}
Let $C_\Omega$ and $\alpha_0$ be those chosen in
\hyperref[proof of theorem 1.4]
{the proof of Theorem~\ref*{cor:quantitative-near-critical-stability}}.
Combining the sharper estimate
\eqref{joint near critical moment estimate with eta}
with
\hyperref[wasserstein elementary]
{Lemma~\ref{wasserstein elementary}}
also gives
\begin{equation}
\label{near critical stability with eta}
(\Lambda_m-\alpha)\mathcal D_{\Omega,\alpha}(\mu)
+\eta(\alpha)
\geq
C_\Omega\inf_{a\in K_{R,\Omega}}
\int_\Omega |y-a|^{p_{R,\Omega}}\,\mathrm d\mu(y),
\end{equation}
where $\eta(\alpha):=2\varepsilon_0(\alpha)$ for
$\alpha\in(\alpha_0,\Lambda_m)$, with $\varepsilon_0$
defined in \eqref{uniform profile approximation error}. For each fixed $\alpha$, \eqref{review profile boundary limit}
and \eqref{review Robin boundary estimate} give
\[
J_{\Omega,\alpha}(y)\longrightarrow|\Omega|,
\qquad
e^{\Lambda_mR_\Omega(y)}\longrightarrow0
\quad\text{as }d(y)\longrightarrow0.
\]
Hence the expression inside the supremum in
\eqref{uniform profile approximation error}
tends to $(\Lambda_m-\alpha)|\Omega|$.
Consequently,
\[
\varepsilon_0(\alpha)\geq
|\Omega|(\Lambda_m-\alpha).
\]
Combining this lower bound with \eqref{eta estimate 6},
we obtain
\[
2|\Omega|(\Lambda_m-\alpha)
\leq\eta(\alpha)
\leq A_\Omega(\Lambda_m-\alpha).
\]
Thus the linear order is optimal for this particular
choice of $\eta$.
This does not determine the smallest correction
admissible in the stability inequality.
On the unit ball,
\hyperref[near critical stability ball]
{Theorem~\ref{near critical stability ball}}
gives an estimate without any correction.
\end{remark}

\subsection{Uniform near-critical stability in the unit ball}

Recall that $G_B$ is positive. Moreover, $K_{B,\alpha}=K_{R,B}=\{0\}$ for every $\alpha \in (0,\Lambda_m),$ by \eqref{review ball maximum set} and
\hyperref[prop:robin-function-ball]
{Proposition~\ref{prop:robin-function-ball}}.

The following lemma gives a quadratic lower bound for
$(\Lambda_m-\alpha)[J_{B,\alpha}(0)-J_{B,\alpha}(y)]$
that is uniform for $\alpha$ sufficiently close to
$\Lambda_m$.

\begin{lemma}\label{near critical stability ball lemma}
There exist $\alpha_{0}\in(0,\Lambda_m)$ and $\gamma_m>0$
such that
\[
(\Lambda_m-\alpha)
\bigl[J_{B,\alpha}(0)-J_{B,\alpha}(y)\bigr]
\geq
\gamma_m|y|^2
\]
for every $y\in B$ and every
$\alpha\in(\alpha_{0},\Lambda_m)$.
\end{lemma}
\begin{proof}
Set $\alpha_0:=\Lambda_m/2$.
For every $\alpha\in(\alpha_0,\Lambda_m)$ and $y\in B$,
the proof of
\hyperref[fixed alpha stability ball]
{Theorem~\ref{fixed alpha stability ball}} gives
\begin{equation}\label{near critical stability ball lemma 1}
 J_{B,\alpha}(0)-J_{B,\alpha}(y)
 \geq
 |B||y|^2
 \int_1^\infty
 t_{\alpha,\tau}^{2m}(1-t_{\alpha,\tau}^2)
 \,\mathrm{d}\tau.
\end{equation} 
Consider the change of variables $\tau=\mathscr H_\alpha(t)=e^{\alpha\Psi(t)}.$ As $t\uparrow1$, we have $\tau\downarrow1$, whereas
$\tau\to+\infty$ as $t\downarrow0$.
By \eqref{review Boggio radial representation},
\[
 \Psi'(t)=-\frac{c_m}{t}(1-t^2)^{m-1},
\]
and therefore
\[
 \frac{\mathrm{d}\tau}{\mathrm{d}t}
 =
 \alpha\Psi'(t)e^{\alpha\Psi(t)}
 =
 -\frac{\alpha c_m}{t}
 (1-t^2)^{m-1}e^{\alpha\Psi(t)}.
\]
Consequently,
\[
 \int_1^\infty
 t_{\alpha,\tau}^{2m}(1-t_{\alpha,\tau}^2)
 \,\mathrm{d}\tau
 =
 \alpha c_m
 \int_0^1
 t^{2m-1}(1-t^2)^m e^{\alpha\Psi(t)}
 \,\mathrm{d}t.
\]
Multiplying \eqref{near critical stability ball lemma 1}
by $\Lambda_m-\alpha$ and using this identity yields
\begin{equation}\label{near critical stability ball lemma 2}
    (\Lambda_m-\alpha)[J_{B,\alpha}(0)-J_{B,\alpha}(y)]\geq(\Lambda_m-\alpha)\alpha c_m |B||y|^2\int_{0}^{1} t^{2m-1}(1-t^{2})^{m}e^{\alpha \Psi(t)}\,\mathrm{d}t.
\end{equation}
Define
\[
 Q_m(t)
 :=
 \sum_{k=1}^{m-1}
 \frac{(-1)^k}{2k}\binom{m-1}{k}(1-t^{2k}),
 \qquad t\in[0,1],
\]
with the convention $Q_1\equiv0$.
Since $Q_m$ is continuous on $[0,1]$, the quantity $M_m:=\max_{t\in[0,1]}|Q_m(t)|$ is finite and depends only on $m$.
By \eqref{review Boggio profile},
\[
 \Psi(t)
 =
 c_m\left[\log\frac1t+Q_m(t)\right],
 \qquad 0<t<1.
\]
Since $Q_m(t)\geq-M_m$ and $0<\alpha<\Lambda_m$,
\[
 e^{\alpha c_mQ_m(t)}
 \geq
 e^{-\alpha c_mM_m}
 \geq
 e^{-\Lambda_mc_mM_m}
 =
 e^{-2mM_m}.
\]
For $0<t<1/2$, we have $(1-t^2)^m\geq\left(3/4\right)^m.$ Moreover, using $\Lambda_mc_m=2m$,
\[
 t^{2m-1}e^{\alpha\Psi(t)}
 =
 t^{2m-1-\alpha c_m}e^{\alpha c_mQ_m(t)}
 =
 t^{c_m(\Lambda_m-\alpha)-1}
 e^{\alpha c_mQ_m(t)}.
\]
Our choice of $\alpha_0$ gives $\alpha>\frac{\Lambda_m}{2}$ and $0<c_m(\Lambda_m-\alpha)<m.$ In particular,
\[
 \int_0^{1/2}
 t^{c_m(\Lambda_m-\alpha)-1}\,\mathrm{d}t
 =
 \frac{2^{c_m(\alpha-\Lambda_m)}}
 {c_m(\Lambda_m-\alpha)},
\]
and $2^{c_m(\alpha-\Lambda_m)}
 =
 2^{-c_m(\Lambda_m-\alpha)}
 \geq2^{-m}.$
Restricting the integral in
\eqref{near critical stability ball lemma 2}
to $(0,1/2)$ and using the preceding bounds, we obtain
\begin{align*}
    (\Lambda_m-\alpha)[J_{B,\alpha}(0)-J_{B,\alpha}(y)]&\geq(\Lambda_m-\alpha)\alpha c_m |B||y|^2\int_{0}^{1/2} t^{2m-1}(1-t^{2})^{m}e^{\alpha \Psi(t)}\,\mathrm{d}t\\
    &\geq (\Lambda_m-\alpha)\alpha c_m |B| |y|^2\left(\frac{3}{4}\right)^{m}e^{-2m M_m}\int_{0}^{1/2} t^{c_m(\Lambda_m-\alpha)-1}\,\mathrm{d}t\\
    &= \alpha |B| |y|^{2}\left(\frac{3}{4}\right)^{m}e^{-2m M_m}2^{c_m(\alpha-\Lambda_m)}\\
    &\geq \frac{\Lambda_m}{2} |B| \left(\frac{3}{4}\right)^{m}e^{-2m M_m}2^{-m}|y|^{2}.
\end{align*}
Set
\[
 \gamma_m
 :=
 \frac{\Lambda_m}{2}|B|
 \left(\frac34\right)^m
 e^{-2mM_m}2^{-m}
 >0.
\]
Since $B$ is the unit ball in $\mathds R^{2m}$,
this constant depends only on $m$.
The preceding estimate proves the claim for every
$y\in B$ and every $\alpha\in(\alpha_0,\Lambda_m)$.
\end{proof}

The pointwise estimate in
\hyperref[near critical stability ball lemma]
{Lemma~\ref{near critical stability ball lemma}}
yields a stability bound for probability measures
by integration and Jensen's inequality.
Together with the identity $S_B(\alpha)=J_{B,\alpha}(0)$,
it gives
\hyperref[near critical stability ball]
{Theorem~\ref{near critical stability ball}}.

\begin{proof}[Proof of Theorem~\ref{near critical stability ball}] Let $\alpha_0$ and $\gamma_m$ be the constants provided by
\hyperref[near critical stability ball lemma]
{Lemma~\ref{near critical stability ball lemma}}.
Fix $\alpha\in(\alpha_0,\Lambda_m)$ and
$\mu\in\mathcal P(B)$.
Since $G_B\geq0$, Jensen's inequality gives,
for almost every $x\in B$,
    \begin{equation*}
        e^{\alpha (G_B \star \mu)(x)}\leq \int_{B} e^{\alpha G_B(x,y)}\,\mathrm{d}\mu(y).
    \end{equation*}
Integrating with respect to $x$ and applying Tonelli's
theorem, we obtain

 \begin{equation*}
 \int_B e^{\alpha(G_B\star\mu)(x)}\,\mathrm{d}x
 \leq
 \int_B\int_B e^{\alpha G_B(x,y)}
 \,\mathrm{d}\mu(y)\,\mathrm{d}x
 =
 \int_B J_{B,\alpha}(y)\,\mathrm{d}\mu(y)
 \leq S_B(\alpha)<+\infty.
 \end{equation*}
Since $S_B(\alpha)=J_{B,\alpha}(0)$ by
\eqref{review ball maximum set} and $\mu(B)=1$,
the preceding estimate and
\hyperref[near critical stability ball lemma]
{Lemma~\ref{near critical stability ball lemma}} yield
\[
(\Lambda_m-\alpha)\mathcal D_{B,\alpha}(\mu)
\geq
(\Lambda_m-\alpha)\int_B
\bigl(J_{B,\alpha}(0)-J_{B,\alpha}(y)\bigr)\,\mathrm{d}\mu(y)
\geq
\gamma_m\int_B |y|^2\,\mathrm{d}\mu(y).
\]
The conclusion follows with $C_m:=\gamma_m$. The power $2$ is optimal. Indeed, fixing any
$\alpha\in(\alpha_0,\Lambda_m)$ and testing an estimate
with a power $q<2$ on $\mu=\delta_y$ would contradict
the quadratic upper bound \eqref{stability 4}
as $y\to0$.
\end{proof}
\section{Further research directions}\label{limitations and open questions}

The results established above suggest the following
directions for further research.

\begin{enumerate}

\item \textbf{Can stability at a fixed subcritical exponent
be established without a sign condition on the Green
function?}

The characterization of extremal measures in
\hyperref[extremal characterization]
{Theorem~\ref*{extremal characterization}}
holds without any sign condition on $G_\Omega$:
for every fixed $\alpha\in(0,\Lambda_m)$, the extremal
measures are precisely the Dirac measures $\delta_a$
with $a\in K_{\Omega,\alpha}$.
The quantitative stability result in
\hyperref[stability fixed alpha]
{Theorem~\ref*{stability fixed alpha}},
however, is proved under the assumption $G_\Omega\geq0$.

The remaining question is whether the localized
sign condition in
\hyperref[rem:localized-positivity]
{Remark~\ref*{rem:localized-positivity}}
can be removed altogether.
More precisely, can a bound of the form
\[
S_\Omega(\alpha)-J_{\Omega,\alpha}(y)
\geq
c_{\alpha,\Omega}
\operatorname{dist}(y,K_{\Omega,\alpha})^{q_{\alpha,\Omega}},
\qquad y\in\Omega,
\]
be established on arbitrary smooth bounded domains,
possibly by an argument that does not rely on
real analyticity?
Combined with the sign-independent Jensen estimate
in
\hyperref[rem:jensen-without-sign]
{Remark~\ref*{rem:jensen-without-sign}},
such a bound would yield quantitative stability
for probability measures.
For $m=1$, the Dirichlet Green function is positive,
so this question concerns higher-order operators.

\item \textbf{What are the optimal stability exponents
on general domains?}

The exponents $p_{\alpha,\Omega}$ and $p_{R,\Omega}$
appear in
\hyperref[stability fixed alpha]
{Theorem~\ref{stability fixed alpha}}
and
\hyperref[cor:quantitative-near-critical-stability]
{Theorem~\ref{cor:quantitative-near-critical-stability}},
respectively.
Their construction uses the pointwise power bounds
for $S_\Omega(\alpha)-J_{\Omega,\alpha}$ and
$e^{\Lambda_m\max_\Omega R_\Omega}-e^{\Lambda_mR_\Omega}$,
established through \L{}ojasiewicz inequality in
\hyperref[analytic deficit]
{Lemma~\ref{analytic deficit}}
and
\hyperref[Robin stability]
{Proposition~\ref{Robin stability}}.
These arguments provide admissible values of
$p_{\alpha,\Omega}$ and $p_{R,\Omega}$ but do not
determine the smallest possible ones.

In
\hyperref[stability fixed alpha]
{Theorem~\ref{stability fixed alpha}},
the exponent $p_{\alpha,\Omega}$ appears in
\[
 \inf_{a\in K_{\Omega,\alpha}}
 \int_\Omega |y-a|^{p_{\alpha,\Omega}}\,\mathrm{d}\mu(y).
\]
This quantity measures concentration near the actual
extremal family $\{\delta_a:a\in K_{\Omega,\alpha}\}$,
identified in
\hyperref[extremal characterization]
{Theorem~\ref{extremal characterization}}.
In
\hyperref[cor:quantitative-near-critical-stability]
{Theorem~\ref{cor:quantitative-near-critical-stability}},
the exponent $p_{R,\Omega}$ appears in
\[
 \inf_{a\in K_{R,\Omega}}
 \int_\Omega |y-a|^{p_{R,\Omega}}\,\mathrm{d}\mu(y).
\]
This quantity measures concentration near Dirac measures
supported at global maximizers of the Robin function.
The family $\{\delta_a:a\in K_{R,\Omega}\}$ need not
coincide with the actual extremal family
$\{\delta_a:a\in K_{\Omega,\alpha}\}$ for fixed $\alpha$.

The problem is to determine the smallest admissible
powers of $|y-a|$ for which
\hyperref[stability fixed alpha]
{Theorem~\ref{stability fixed alpha}}
and
\hyperref[cor:quantitative-near-critical-stability]
{Theorem~\ref{cor:quantitative-near-critical-stability}}
hold.
For
\hyperref[cor:quantitative-near-critical-stability]
{Theorem~\ref{cor:quantitative-near-critical-stability}},
the constants $C_\Omega$ and $A_\Omega$ must remain
independent of $\alpha$ sufficiently close to $\Lambda_m$.

On the unit ball,
\hyperref[fixed alpha stability ball]
{Theorem~\ref{fixed alpha stability ball}}
gives the optimal exponent $2$, and
\hyperref[near critical stability ball]
{Theorem~\ref{near critical stability ball}}
gives the same exponent with a constant uniform
as $\alpha\uparrow\Lambda_m$.
Under which conditions on a general domain can
\hyperref[stability fixed alpha]
{Theorem~\ref{stability fixed alpha}}
and
\hyperref[cor:quantitative-near-critical-stability]
{Theorem~\ref{cor:quantitative-near-critical-stability}}
hold with $p_{\alpha,\Omega}=p_{R,\Omega}=2$?
More specifically, how does the local behavior of
$J_{\Omega,\alpha}$ near $K_{\Omega,\alpha}$ and of
$R_\Omega$ near $K_{R,\Omega}$ determine the admissible
powers?
Conversely, are there domains for which degeneracy
of the maxima of $J_{\Omega,\alpha}$ or $R_\Omega$
makes an exponent strictly larger than $2$ necessary?

\item \textbf{Can the correction term in
\hyperref[cor:quantitative-near-critical-stability]
{Theorem~\ref{cor:quantitative-near-critical-stability}}
be improved or removed?}

The correction $A_\Omega(\Lambda_m-\alpha)$ is
obtained from the uniform profile approximation in
\hyperref[lem:quantitative-profile-estimate]
{Proposition~\ref{lem:quantitative-profile-estimate}}.
As shown in
\hyperref[near critical stability]
{Remark~\ref{near critical stability}},
the specific choice
$\eta(\alpha)=2\varepsilon_0(\alpha)$ has exactly
linear order.
A correction of smaller order in the stability
inequality would therefore require a different
construction.

Keeping the exponent $p_{R,\Omega}$ provided by
\hyperref[Robin stability]
{Proposition~\ref{Robin stability}},
a natural question is whether, possibly under
additional geometric assumptions, there exist
$\alpha_0\in(0,\Lambda_m)$, $c>0$ and a function
\[
\rho_\Omega:(\alpha_0,\Lambda_m)\longrightarrow[0,\infty)
\]
satisfying
$\rho_\Omega(\alpha)=o(\Lambda_m-\alpha)$
as $\alpha\uparrow\Lambda_m$, such that
\begin{equation}
\label{future improved correction}
(\Lambda_m-\alpha)\mathcal D_{\Omega,\alpha}(\mu)
+\rho_\Omega(\alpha)
\geq
c\inf_{a\in K_{R,\Omega}}
\int_\Omega |y-a|^{p_{R,\Omega}}\,\mathrm d\mu(y)
\end{equation}
for every $\mu\in\mathcal P(\Omega)$ and every
$\alpha\in(\alpha_0,\Lambda_m)$.
The constant $c$ must be independent of
$\alpha$ and $\mu$.

The distinction between $K_{\Omega,\alpha}$ and
$K_{R,\Omega}$ imposes a necessary condition on
any such correction.
By
\hyperref[extremal characterization]
{Theorem~\ref{extremal characterization}},
we have
$\mathcal D_{\Omega,\alpha}(\delta_a)=0$
for every $a\in K_{\Omega,\alpha}$.
Testing \eqref{future improved correction}
with these measures gives
\[
\rho_\Omega(\alpha)
\geq
c\sup_{a\in K_{\Omega,\alpha}}
\operatorname{dist}(a,K_{R,\Omega})^{p_{R,\Omega}}.
\]
Thus the approach of the maximizing points of
$J_{\Omega,\alpha}$ to $K_{R,\Omega}$ constrains
the possible decay rate of the correction.

In particular, an estimate without a correction
would require
\[
K_{\Omega,\alpha}\subseteq K_{R,\Omega}
\]
for every $\alpha$ sufficiently close to
$\Lambda_m$.
This is only a necessary condition for a uniform
stability estimate without a correction.

On the unit ball,
\eqref{review ball maximum set} and
\hyperref[prop:robin-function-ball]
{Proposition~\ref{prop:robin-function-ball}}
give $K_{B,\alpha}=K_{R,B}=\{0\}$, and
\hyperref[near critical stability ball]
{Theorem~\ref{near critical stability ball}}
provides a uniform quadratic estimate without
any correction.

For which other domains can one take
$\rho_\Omega\equiv0$?
When $K_{\Omega,\alpha}\not\subseteq K_{R,\Omega}$,
how does the rate at which the maximizers of
$J_{\Omega,\alpha}$ approach $K_{R,\Omega}$
constrain the smallest possible correction?

\end{enumerate}

\subsection*{Statements and Declarations}

\noindent\textbf{Funding.}
This study was financed in part by the Coordena\c c\~ao de Aperfei\c coamento de Pessoal de N\'ivel Superior - Brasil (CAPES) - Finance Code 001, and by the MATH-AmSud grant 88887.878894/2023-00.
J. M. do \'O acknowledges partial support from CNPq
through grants 312435/2026-6, 409764/2023-0, and 443594/2023-6 and from the
Para\'iba State Research Foundation (FAPESQ), grant no. 3034/2021.
F. Sani was partially supported by INdAM-GNAMPA.
V. R. Silva acknowledges partial support from CAPES through Grants 88887.824231/2023-00 and 88881.980555/2024-01.

\medskip

\noindent\textbf{Conflict of interest.}
The authors declare that they have no conflict of interest.

\medskip

\noindent\textbf{Authors' contributions.}
All authors contributed to the conception of the work, the development of the
mathematical arguments, and the writing and revision of the manuscript. All
authors read and approved the final manuscript.

\medskip

\noindent\textbf{Data availability.}
Data sharing does not apply to this article, as no datasets were generated or
analyzed during the current study.

\bigskip

\bigskip


\bibliographystyle{plainnat}
\bibliography{References}

\end{document}